\documentclass{article}
\usepackage{t1enc}
\usepackage[latin1]{inputenc}
\usepackage{graphicx}
\usepackage{amsthm}
\usepackage{amsmath}
\usepackage{amssymb}
\usepackage{amsfonts}
\usepackage{bbm}
\usepackage{mathtools}
\usepackage{sseq}
\usepackage[pagebackref,linktoc=all, hidelinks = true]{hyperref}
\usepackage[curve]{xypic}
\usepackage[left=3.2cm,right=3.2cm,top=3cm,bottom=3cm]{geometry} 
\usepackage{pdfpages}
\usepackage{stmaryrd}
\usepackage{marvosym}
\usepackage{mathrsfs}
\usepackage{tikz}
\usetikzlibrary{cd}
\usepackage{wrapfig}
\usepackage{pigpen}
\usepackage[capitalise]{cleveref}
\usepackage{todonotes}
\usepackage[mathscr]{eucal}
\usepackage{comment}
\usepackage{enumerate}
\usepackage{xcolor}
\usetikzlibrary{patterns}
\usepackage[normalem]{ulem}

\newcommand{\RU}{\mathrm{RU}}
\newcommand{\loc}{\mathrm{loc}}
\newcommand{\ku}{\mathrm{ku}}
\newcommand{\mv}{\mathbf{v}}

\DeclareMathOperator{\type}{type}

\numberwithin{equation}{section}
\newtheorem{thm}[equation]{Theorem}

\newtheorem*{thm*}{Theorem}
\newtheorem*{mthm*}{Main Theorem}

\newtheorem{theorem}[equation]{Theorem}

\newtheorem{lemma}[equation]{Lemma}

\newtheorem{cor}[equation]{Corollary}

\newtheorem{prop}[equation]{Proposition}

\newtheorem*{conjecture*}{Conjecture}

\newtheorem*{question*}{Question}

\theoremstyle{definition}
\newtheorem{defi}[equation]{Definition}

\newtheorem{definition}[equation]{Definition}
\newtheorem{notation}[equation]{Notation}

 \newtheorem{example}[equation]{Example}
  \newtheorem{subexample}[equation]{Subexample}
  \newtheorem*{example*}{Example}
 
 \newtheorem{remark}[equation]{Remark}

\newtheorem{rmk}[equation]{Remark}

\theoremstyle{remark}

\newcommand{\C}{\mathbb{C}}
\newcommand{\E}{\mathbb{E}}
\newcommand{\F}{\mathbb{F}}

\newcommand{\N}{\mathbb{N}}
\newcommand{\Q}{\mathbb{Q}}

\newcommand{\R}{\mathbb{R}}

\renewcommand{\S}{\mathbb{S}}
\newcommand{\T}{\mathbf{T}}

\newcommand{\Z}{\mathbb{Z}}
\newcommand{\one}{\mathbbm{1}}

\def\Alg{\mathrm{Alg}}

\def\Ind{\mathrm{Ind}}
\def\Pro{\mathrm{Pro}}
\def\pic{\mathrm{pic}}
\def\Spac{\mathrm{Spc}}

\def\Rig{\mathcal{R}ig}

\newcommand{\CC}{\mathcal{C}}
\newcommand{\DD}{\mathcal{D}}
\newcommand{\EE}{\mathbb{E}}
\newcommand{\FF}{\mathcal{F}}

\newcommand{\Spc}{\mathcal{S}}
\newcommand{\OO}{\mathcal{O}}

\newcommand{\MM}{\mathcal{M}}

\newcommand{\tensor}{\otimes}

\DeclareMathOperator{\rank}{rank}

\DeclareMathOperator{\op}{op}

\DeclareMathOperator{\Sp}{Sp}
\DeclareMathOperator{\Cat}{Cat}

\DeclareMathOperator{\Sub}{Sub}

\DeclareMathOperator{\id}{id}

\DeclareMathOperator{\pr}{pr}

\DeclareMathOperator*{\colim}{colim}

\DeclareMathOperator{\Cone}{Cone}

\DeclareMathOperator{\Spec}{Spec}

\DeclareMathOperator{\Pic}{Pic}

\DeclareMathOperator{\Mod}{Mod}

\DeclareMathOperator{\rk}{rk}
\DeclareMathOperator{\res}{res}

\DeclareMathOperator{\End}{End}

\DeclareMathOperator{\Map}{Map}

\DeclareMathOperator{\CAlg}{CAlg}

\DeclareMathOperator{\supp}{supp}

\DeclareMathOperator{\Coind}{Coind}
\DeclareMathOperator{\Perfp}{Perf_p}

\DeclareMathOperator{\inv}{inv}
\DeclareMathOperator{\Inv}{Inv}
\DeclareMathOperator{\InvA}{Inv_A}
\DeclareMathOperator{\oInvA}{\overline{Inv_A}}
\DeclareMathOperator{\KU}{KU}

\def\MU{\mathrm{MU}}
\def\MUP{\mathrm{MUP}}
\def\BUP{\mathrm{BUP}}
\def\BU{\mathrm{BU}}

\newcommand{\mdef}[1]{\emph{#1}}

\title{Periodicity in $G$-spectra}
\author{Robert Burklund, Markus Hausmann, Ishan Levy, Lennart Meier}
\date{}

\begin{document}

\maketitle

\abstract{We prove analogs of the periodicity and thick subcategory theorems for the category of $G$-spectra for a finite group $G$. More precisely, we  exhibit central self maps on compact $G$-spectra
by completely computing the periodicity sheaf, which is a sheaf on the Hochster dual of the Balmer spectrum capturing suitably central self maps on each tensor ideal. As a corollary, we compute the Balmer spectrum of compact $G$-spectra, giving the answer predicted by Kuhn and Lloyd. }

\setcounter{tocdepth}{1}
\tableofcontents

\section{Introduction}

A fundamental organizing principle in stable homotopy theory is that its structure is mirrored by the theory of formal groups. Based on previous work of Quillen, Morava, Miller, Ravenel and Wilson, 
this was beautifully laid out in the results and conjectures of \cite{Rav84}. Most of 
these conjectures were resolved in \cite{DHS88} and \cite{HopkinsSmith}. In 
particular, Hopkins and Smith showed two theorems about the category 
$\Sp^{\omega}_{(p)}$ of compact $p$-local spectra and its subcategory\footnote{By convention, all finite $p$-local spectra are type $\geq 0$.} 
$\Sp_{(p)}^{\omega,\geq n}:=\{X\in \Sp^{\omega}_{(p)}\, |\, K(n-1)_*(X) =0\}$ of spectra of type $\geq n$.

\begin{thm}[Hopkins--Smith, Thick subcategory theorem] 
    Each non-zero thick tensor ideal of $\Sp^{\omega}_{(p)}$ coincides with the category of type $\geq n$ finite spectra for some $n\geq 0$.
\end{thm}

The thick subcategory theorem can be interpreted as saying that the classification of finite spectra is controlled up to thick subcategory by the functor associating to a spectrum $X$ the coherent sheaf over the moduli of $p$-local formal groups $\MM_{\mathrm{fg}, (p)}$ coming from $\MU_*X$ with $\MU_*\MU$-coaction. In particular, this classification matches Lazard's classification of formal groups over separably closed fields in terms of characteristic and height, as mediated by the formal groups associated to $K(n)$. It also matches Landweber's classification of invariant prime ideals of the $p$-local Lazard ring $L_{(p)} \cong \pi_*\MU_{(p)}$ given by $I_n = (v_0=p, v_1, \dots, v_{n-1})$ for $0 \leq n \leq \infty$. 

Another way to interpret the thick subcategory theorem is via the \emph{Balmer spectrum} \cite{BalmerSpectrum} of a small rigid symmetric monoidal stable category $C$: this is a spectral topological space $\Spec^{\Delta}(C)$ whose quasi-compact open sets correspond to thick tensor ideals generated by a single object. In this language, the thick subcategory theorem identifies $\Spec^{\Delta}(\Sp^{\omega}_{(p)})$ with the spectrum of invariant prime ideals in $L_{(p)}$, which is the underlying space of the $p$-local moduli of formal groups $\MM_{\mathrm{fg}, (p)}$.

The periodicity theorem is an analog of the thick subcategory theorem for maps between finite spectra: it identifies central self-maps up to a colimit perfection with those of the associated coherent sheaf over the moduli of formal groups. In the below theorem, let $Z$ be the center of a ring and let $(-)^{\mathrm{red}}$ denote the reduction modulo the nilradical.

\begin{thm}[Hopkins--Smith, Periodicity theorem]Let $X\in \Sp^{\omega}_{(p)}$ be of type $n\geq 1$. 

Taking $K(n)$-homology defines an embedding $Z(\pi_*(\End(X)))^{\mathrm{red}} \subset \mathbb{F}_p[v_n]$ onto a subring containing $v_n^{p^i}$ for $i\gg0$.
\end{thm}
We note that $\mathbb{F}_p[v_n]$ is the ring of invariant elements of $L_{(p)}/I_n$ or, in other words, the ring of functions of the height-$\geq n$ locus in $\MM_{\mathrm{fg}, (p)}$. To make the map $Z(\pi_*(\End(X)))^{\mathrm{red}} \subset \mathbb{F}_p[v_n]$ into an isomorphism, one may pass to the colimit perfection. \\

The thick subcategory theorem and the periodicity theorem are fundamental in understanding the large-scale structure of both objects and maps in the stable homotopy category and are essential for constructions such as telescopic localizations and the Bousfield--Kuhn functor. 

The goal of this paper is to prove $G$-equivariant analogs of these two theorems for all finite groups $G$. We compute the Balmer spectrum of the category of compact $G$-spectra, together with its \emph{periodicity sheaf}, described in \cref{def:perfp} below. This sheaf controls suitably central self maps and its computation provides a wealth of self maps.  

While our results will be stated precisely below, they can informally be summarized in the following two principles: The Balmer spectrum and periodicity sheaf of compact $p$-local $G$-spectra can be understood 
\begin{enumerate}
    \item for \emph{general} $G$ as a (co)limit along the \emph{internal abelian $p$-groups}, i.e.\ normal inclusions $H\lhd K$ of subgroups of $G$ such that $K/H$ is an abelian $p$-group;
    \item for \emph{abelian} $G$ by the moduli of $G$-equivariant formal groups. 
\end{enumerate}
Algebraic computations in the $G$-equivariant Lazard ring result in an explicit albeit complicated form of the equivariant periodicity theorem; see \cref{thm:selfmapsintro}. 

As a simple example, consider a compact $p$-local $C_p$-spectrum $X$ whose underlying spectrum has type $n\geq 1$ and whose geometric fixed points $\Phi^{C_p}X$ have type $n-1$. Denoting the complex regular representation of $C_p$ by $\rho_{C_p}$, there is then a self map of the form 
 \[S^{k(p^{n-1}\rho_{C_p}-\C)}\otimes X \to X\]
 for some $k>0$, that is a $v_n$-self map on underlying and a $v_{n-1}$-self map on geometric fixed points; see \cref{exa:cp}. This is new for $n > 1$ (with explicit examples for $n=1$ in \cite{behrenscarlisle,BalderramaHouZhang-selfmaps}). Many more examples could be named (see \cref{sec:examples,sec:balmer}). In particular, our periodicity theorem also applies to non-abelian groups, which is crucial for our approach to the equivariant thick subcategory theorem since we can produce new compact $G$-spectra by iteratively coning off periodic self maps.

 In the following, we will give a more detailed and precise account of our results and also try to do more justice to the wealth of previous results about these questions than here.

\subsection{The Balmer spectrum of compact $G$-spectra}
Balmer and Sanders \cite{BalmerSanders} computed the Balmer spectrum of the category $\Sp_G^{\omega}$ of compact $G$-spectra as a set: For each conjugacy class of subgroups $H \subset G$ there is a map \[\Spec^{\Delta}(\Sp^\omega) \to \Spec^{\Delta}(\Sp_G^\omega)\]
induced from the $H$-geometric fixed points functor $\Sp_G \xrightarrow{\Phi^H} \Sp$, and \cite{BalmerSanders} shows that the resulting map
\[\coprod_{(H)}\Spec^{\Delta}(\Sp^\omega) \to \Spec^{\Delta}(\Sp_G^\omega)\]
is a bijection.

Computing the topology of $\Spec^{\Delta}(\Sp_G^\omega)$, however, remained an open problem in general. Balmer and Sanders reduced this question to the case when $G$ is a $p$-group, where they further reduced it to computing the numbers measuring the height shift in the blueshift phenomenon of Greenlees--Hovey--Sadofsky \cite{greenlees1996tate,hovey1996tate}. Shortly after, \cite{BarthelHausmannNaumannNikolausNoelStapleton} completed the computation of the Balmer spectrum for finite abelian groups (see also \cite{BalderramaKuhnChromatic}), which was extended further in \cite{KuhnLloydChromatic} to certain $2$-groups, including extraspecial $2$-groups.

We compute the topology of the Balmer spectrum for all finite groups $G$. We formulate this as a description of realizable type functions of compact $G$-spectra, using the notation $\Sub(G)/G$ for the set of subgroups of $G$ up to conjugacy.

\begin{thm}[Balmer spectrum of compact $p$-local $G$-spectra, \Cref{thm:balmer}]
    \label[theorem]{thm:balmerintro} Let $G$ be a finite group, and $f\colon \Sub(G)/G\to \mathbb{N}\cup \{\infty\}$ a function. Then there exists a compact $p$-local $G$-spectrum $X$ with
\[ \type(\Phi^HX)=f([H]) \]
for all subgroups $H$ if and only if for every normal inclusion $H\lhd K$ with $K/H$ a cyclic $p$-group we have
\[ f(H)\leq f(K)+1.\] Moreover, this type function determines the thick tensor ideal generated by $X$.
\end{thm}
This means that all restrictions on type functions, or equivalently all inclusions between Balmer primes, are determined by the ones from cyclic $p$-groups. In other words, we show that every type function satisfying the constraints from the known abelian case is indeed realized by a compact $G$-spectrum. This gives a positive answer to the question in \cite[Section 3]{KuhnOberwolfach}.

\subsection{The periodicity sheaf of compact $G$-spectra}
For periodicity in $G$-spectra, much less was previously known. \cite{BhattacharyaGuillouLi} and \cite{bhattacharya2022realizations} produced examples of self maps on certain finite $C_2$-spectra which on underlying are $v_i$ self maps for $i\leq 2$, and on geometric fixed points are nilpotent, and in \cite{BalderramaHouZhang-selfmaps}, examples of self maps which are $v_1$-self maps on certain geometric fixed points and $v_0$-self maps on others were exhibited. In \cite{behrenscarlisle}, general properties and examples of equivariant $v_n$-self maps were studied, and we refer to op.cit.\ for a more comprehensive overview of what was known.\\

In our approach to periodic self maps, we follow the forthcoming paper \cite{Burklundperiodicity} and take the viewpoint of tensor 
triangulated geometry. The key definition is that of the \emph{periodicity sheaf} $\mathcal{O}_\star^\sharp$ for a rigid symmetric monoidal stable category $C$. For a thick tensor ideal $D \subset C$, the value $\mathcal{O}_\star^\sharp(D)$ records the analog of the periodicity theorem in $D$. In general, $\mathcal{O}_\star^\sharp(D)$ is a graded pro-space (see \Cref{dfn:f-center}), but in the case of $G$-spectra, it is discrete and pro-constant. We describe here its $\pi_0$ (with $\Gamma = \RU(G)$ the relevant choice for $G$-spectra):

\begin{definition}\label[definition]{def:perfp}
    Let $C$ be a rigid symmetric monoidal stable category and $D$ a 
    thick tensor ideal generated by a single object. Fix a prime $p$. Let 
    $\Gamma \to \pi_0\Pic(C)$ be a map of abelian groups such that the 
    swap map on the tensor square of each Picard element is the identity (see \Cref{def:prepolarization} and \Cref{rmk:trivpi0}) allowing us to index homotopy groups over $\Gamma$, and let $R_D$ be the pro-system\footnote{That this is a pro-system is not immediately clear, but can be extracted from \cite{burklund2022multiplicative}.} of $\mathbb{E}_2$-algebras in $C$ whose underlying objects lie in $D$.
   
    We define $\pi_0\mathcal{O}_\star^\sharp(D)$ to be the pro-system of $\Gamma[\frac{1}{p}]$-graded monoids $(\pi_{\star}R_D)^\sharp$ obtained by taking the $p$-perfection of the $\Gamma$-graded homotopy sets at each stage of $R_D$, where $(-)^\sharp$ denotes the colimit along the $p$th power map.
\end{definition}

Given the definition above, the original periodicity theorem can be interpreted as the computation $\pi_0\mathcal{O}_\star^\sharp(\Sp_{(p)}^{\omega,\geq n}) \cong \mathbb{F}_p[v_n]^{\sharp}$ for $n\geq 1$. Equivalently, this says that $\pi_0\mathcal{O}_\star^\sharp(\Sp_{(p)}^{\omega,\geq n})$ is the colimit perfection of the invariant subring of the quotient of the Lazard ring $L/(p,v_1,\dots,v_{n-1})$, or the perfected graded ring of functions on the moduli of formal groups of height $\geq n$.

We show after \cref{dfn:f-center} that each element in $\pi_0\mathcal{O}_\star^\sharp(D)$ acts on every $X\in D$ in a central way, giving rise to an (asymptotically defined) central self-map of every $X\in D$.\\

Our goal is to determine the periodicity sheaf of equivariant spectra. We first focus on the case of an abelian $p$-group $A$, where we recall from work of the second author \cite{Hausmann} that there is an isomorphism between the $A$-equivariant Lazard ring $L_A$ and the equivariant homotopy groups of the homotopical bordism spectrum $\MU_A$, which can be extended to $\RU(A)$-graded homotopy groups. In work of the second and fourth authors \cite{HausmannMeierInvariant}, 
it was shown that this further gives rise to a homeomorphism between the spectrum of invariant prime ideals $\Spec^{\inv}(L_{A,(p)})$ in the $p$-local equivariant Lazard ring $L_{A,(p)}$ and the Balmer spectrum $\Spec^{\Delta}(\Sp_{A,(p)}^\omega)$ of compact $p$-local $A$-spectra.

This identification implies that the support of a tensor ideal $D\subseteq \Sp_{A,(p)}^{\omega}$ generated by an object can be viewed as a basic closed subset of $\Spec^{\inv}(L_{A,(p)})$, or equivalently, a quasi-compact open subset of its Hochster dual. We then define a second sheaf $\mathcal{O}^{\inv}_A$ on $\Spec^{\Delta}(\Sp_{A,(p)}^{\omega})$ (or rather its Hochster dual) via the $p$-perfection of the rings of invariant elements of the quotient by the associated ideal of elements acting nilpotently on a thick tensor ideal $D$, i.e., 
\[ \mathcal{O}^{\inv}_A(D)=((L_{A,(p)}/I_D)^{\inv})^{\sharp},\]
where $I_D\subseteq L_{A,(p)}$ is an invariant ideal whose support agrees with that of $D$. The definition does not depend on the choice of such an $I_D$. \Cref{thm:periodicityintro} below shows that these two sheaves are isomorphic, meaning that the periodicity sheaf is fully encoded in the equivariant Lazard Hopf algebroid.\\

For a general group $G$ the analogs of the results from \cite{Hausmann,HausmannMeierInvariant} are unknown and hence the above construction of $\mathcal{O}^{\inv}$ does not extend. Instead, given a thick tensor ideal $D\subseteq \Sp_{G,(p)}^{\omega}$, we define $\mathcal{O}^{\inv}_G(D)$ in terms of 
$\mathcal{O}^{\inv}_A(D_A)$ for abelian $p$-subquotients $A$ as follows: Consider the category $SQ_p(G)$ of internal abelian $p$-groups of $G$, i.e., objects are given by a pair $(H_0\subset H_1)$ of subgroups of $G$ with $H_0$ normal in $H_1$, and the quotient $H_1/H_0$ an abelian $p$-group, and the maps $(H_0\subset H_1) \to (H_0' \subset H_1')$ are given by the subset of all $g\in G$ such that
\[ H_0' \subset g^{-1} H_0g \subset g^{-1} H_1 g \subset H_1'.\]
We claim that Balmer spectra, as well as the sheaves $\mathcal{O}_\star^\sharp$ and $\mathcal{O}^{\inv}$, form functors on $SQ_p(G)$. To see this, given a conjugate inclusion $(H_0\subset H_1) \to (H_0' \subset H_1')$ of (not necessarily abelian) subquotients of $G$, there is a functor 
\[ \Sp^{\omega}_{H'_1/H'_0,(p)} \to \Sp^{\omega}_{H_1/H_0,(p)} \]
given by first restricting to $\Sp^{\omega}_{g^{-1} H_1 g/H'_0,(p)}$, then taking $g^{-1}H_0g/H_0'$-geometric fixed points (in the sense which remembers the residual $g^{-1}H_1g/g^{-1}H_0g$-action) and conjugating to $\Sp^{\omega}_{H_1/H_0,(p)}$. This functor induces a map of Balmer spectra and a map at the level of $\mathcal{O}_\star^\sharp$. Restricted to abelian subquotients it yields functors $\Spec^{\Delta}$, $\mathcal{O}_\star^\sharp$ and $\mathcal{O}^{\inv}$ on $SQ_p(G)$, as well as comparison maps
\begin{equation} \label{eq:balmercolim} \colim_{A\in SQ_p(G)}\Spec^{\Delta}(\Sp_{A,(p)}^\omega)\to \Spec^{\Delta}(\Sp_{G,(p)}^\omega)\end{equation}
and
\begin{equation} \label{eq:olim} \mathcal{O}_\star^\sharp(D) \to \lim_{A \in SQ_p(G)^{\mathrm{op}}}\mathcal{O}_\star^\sharp(D_A),\end{equation}
where $D_A$ is the thick tensor ideal in $\Sp_{A,(p)}^{\omega}$ obtained from $D$ via restriction and geometric fixed points, as above. We use this to extend $\mathcal{O}^{\inv}$ to all groups:

\begin{definition} \label[definition]{def:sheavesGeneralGintro} 
Let $G$ be a finite group, and let $D$ be a thick tensor ideal of $\Sp_{G, (p)}^{\omega}$ generated by an object $X$. We define 
\[ \mathcal{O}_G^{\inv}(D) = \lim_{A \in SQ_p(G)^{\mathrm{op}}}\mathcal{O}^{\inv}_A(D_A). \]
Here $\mathcal{O}^{\inv}_A(D_A)$ is viewed as a constant $\RU(G)[\frac{1}{p}]$-graded pro-monoid as described in \Cref{subsec:redpgroups}.
\end{definition}

For a thick tensor ideal $D$ generated by an object $X \in \Sp_{G,(p)}^{\omega}$, the comparison Hurewicz map is constructed in \Cref{sec:hurewicz}.

\begin{theorem}\label[theorem]{thm:periodicityintro}
    Let $G$ be a finite group and $D \subset \Sp_{G,(p)}^{\omega}$ the thick tensor ideal generated by an object $X$. Then $\mathcal{O}_\star^\sharp(D)$ is discrete in each degree, and the comparison Hurewicz map
    \[ h\colon \mathcal{O}_G^{\inv}(D) \to \mathcal{O}_\star^\sharp(D) \]
    is an isomorphism of $\RU(G)[\frac 1 p]$-graded pro-monoids.
\end{theorem}

\begin{remark} An equivalent formulation of \Cref{thm:balmer} is that the map \eqref{eq:balmercolim} is a homeomorphism. \Cref{thm:periodicityintro} implies that \eqref{eq:olim} is an isomorphism as well, since the analogous map for $\mathcal{O}^{\inv}$ is an isomorphism by definition.
\end{remark}

\subsection{Periodic equivariant self maps}
\Cref{thm:periodicityintro} reduces the periodicity theorem for a general finite group to the purely algebraic object $\mathcal{O}_G^{\inv}(D)$. In \Cref{section:invariantelements} we compute $\mathcal{O}_G^{\inv}(D)$ explicitly. Through the action of the periodicity sheaf on the category of compact $G$-spectra, this leads to the generic existence of large classes of periodic self maps, which we now make explicit.

Let $X$ be a compact $p$-local $G$-spectrum, and $V\in \RU(G)$. We write $\Sub_X(G)$ for the set of subgroups $H$ for which the geometric fixed points $\Phi^H X$ are non-trivial, and set $c$ to be the type function of $X$ defined on $\Sub_X(G)$, i.e., $c(H)=\type(\Phi^H X)$. We are interested in self maps of the form 
\[ f\colon S^V\otimes X\to X\]
such that each $\Phi^Hf$ is either multiplication with a $p$-local unit, or a $v_{c(H)}$-self map, or a nilpotent map.
To encode this we assume given a conjugation-invariant decomposition
\[ \Sub_X(G)=e\cup v\cup n,\]
which is compatible with the dimension function of $V$ in the sense that 
\begin{itemize}
    \item  $\dim V^H=0$ if $H\in e$ or $H \in v$ with $c(H) =0$, and
    \item  $\dim V^H$ is a positive multiple of $p^{c(H)}-1$ if $H\in v$ and $c(H) >0$.
\end{itemize}
Moreover, we assume given $p$-local integers $m(H)$ for all $H$ such that $\type(\Phi^HX)=0$ and $H\in e\cup v$, with the property  that $m(H^g)=m(H)$ for all $g\in G$. We require $m(H)$ to be a unit if $H\in e$ and a nonzero multiple of $p$ if $H\in v$. The integers $m(H)$ are needed because at height $0$ the exponent is not determined by the dimension of $V^H$.

Given these data, for all $H\in v$ we set 
\[k_H=\frac{\dim(V^H)}{p^{c(H)}-1} \]
if $c(H)>0$ and $k_H=\nu_p(m(H))$ if $c(H)=0$. For $H\in e$, we set $k_H=0$. We further define integers $\kappa_H(H')$ and $l_H(H')$ for all normal subgroups $H'\lhd H$ with $H/H'$ a cyclic $p$-group, inductively on the order of $H/H'$ via
\[ \kappa_{H}(H')=k_H+\sum_{H'\subsetneq \tilde{H}\subsetneq H}l_{H}(\tilde H) \]
and 
\[ l_H(H')=\kappa_H(H')\cdot (p^{c(H)+1}-1)-\dim(V^{H'}). \]
With these definitions, we obtain the following concrete criterion for the existence of self maps:

\begin{theorem}[Asymptotic existence of self maps, \Cref{thm:selfmaps}] \label[theorem]{thm:selfmapsintro} Let $G$ be a finite group, $X$ a compact $p$-local $G$-spectrum with type function $c$, $V\in \RU(G)$ and assume given a conjugation-invariant decomposition $\Sub_X(G)=e\cup v\cup n$ and $m(H)\in \mathbb{Z}_{(p)}$ for all $H \in e \cup v$ with $c(H)=0$, as above.

Assume that the following conditions hold:
\begin{itemize}
    \item[(i)] For every $H\in e\cup v$ and every normal inclusion $H'\lhd  H$ with $H/H'$ a cyclic $p$-group we have $l_H(H')\geq 0$. Moreover:
    \begin{itemize}
        \item[(a)] If $l_H(H')=0$ and $\kappa_H(H')=0$, then $H'\in e$.
        \item[(b)] If $l_H(H')=0$ and $\kappa_H(H')>0$, then $c(H')=c(H)+1$, $H'\in v$ and $k_{H'}=\kappa_H(H')$. 
    \end{itemize}
    
    \item[(ii)] For every normal inclusion $H\lhd H''\in \Sub_X(G)$ with $H''/H$ a cyclic $p$-group we have:
  \begin{itemize}
        \item[(a)] If $H\in e$, then $H''\in e$.
        \item[(b)] If $H\in v$ and $c(H)=c(H'')+1$, then $H''\in e\cup v$ and $k_H=\kappa_{H''}(H)$.
    \end{itemize} 
\end{itemize}
Then there exist a natural number $k\geq 1$ and a central selfmap 
\[f\colon S^{kV}\otimes  X\to X \]
such that
\begin{itemize}
    \item $\Phi^Hf$  equals multiplication by $m(H)^k$ for all $H\in e$ with $c(H)=0$ and $\Phi^H f\simeq \id_{\Phi^HX}$ for all $H\in e$ with $c(H)>0$,
    \item $\Phi^H f$ is a $v_{c(H)}$-self map of exponent $k\cdot k_H$ for all $H\in v$, and
    \item $\Phi^Hf\simeq 0$ if $H\in n$.
\end{itemize}
The map $f$ is induced by a section of $\mathcal O_\star^\sharp(\langle X\rangle)$ of which a suitable power acts on each finite diagram in $\langle X\rangle$.
\end{theorem}
\begin{example}
    To illustrate our theorem, we explain a key example of interest in the case $A$ is an elementary abelian $p$-group. Let $X$ be a compact $p$-local $A$-spectrum where the type of $\Phi^{A'}X$ is $\rk(A/A')$, for all subgroups $A'\subseteq A$. Restricting the class $\mv_{\rk(A)}$ of \cite[Definition 5.21]{HausmannMeierInvariant} along the standard inclusion $A\cong C_p^{\rk(A)}\hookrightarrow C_p^{\rk(A)}\times \T$ gives the invariant element $z_{A,0}\in (L_{A,(p)}/I^A_{A,0})^{\inv}$. Our theorem implies that some power of this element is realizable as a self map of the form
    \[ f\colon S^{k \overline{\rho}_A}\otimes X\to X\]
    such that $\Phi^{A'}f$ is a $v_{\rk(A/A')}$-self map of exponent $k$ for every subgroup $A'\subseteq A$. We note that the only case in which this was known was when $A = C_p$, from \cite{behrenscarlisle,BalderramaHouZhang-selfmaps}.
\end{example}
Further examples are given in \Cref{sec:examples}.

We make a few comments on the conditions in \Cref{thm:selfmapsintro}. Item (ii)(a) is closely related to P.A. Smith theory: If $\Phi^H f$ is an equivalence, then $\Phi^{H''}f$ also needs to be an equivalence since otherwise the $H$-geometric fixed points of the cofiber of $f$, with residual $C_{p^l}=H''/H$-action, would be a compact $C_{p^l}$-spectrum whose underlying spectrum is contractible but whose $C_{p^l}$-geometric fixed points have non-trivial mod $p$ homology, which is impossible. Similarly for (ii)(b): if $c(H)=c(H'')+1$ and $\Phi^H f$ is a $v_{c(H)}$-self map, then $\Phi^{H''}f$ cannot be nilpotent since otherwise the cofiber of $f$ would have a height shift of $2$, violating the conditions on type functions arising from cyclic $p$-groups. The requirement that $k_H=\kappa_{H''}(H)$ is a strengthening of these Balmer spectrum conditions, which connects the maps $\Phi^Hf$ and $\Phi^{H''}f$ more directly. For example, if $H''/H$ is of order $p$, (ii)(b) implies that if $\Phi^Hf$ is a $v_{c(H)}$-self map and $c(H)=c(H'')+1$, then $\Phi^{H''}f$ is a $v_{c(H'')}$-self map of the same exponent as $\Phi^H f$.

The condition $l_H(H')\geq 0$ is an upper bound on the dimension of $V^{H'}$ for there to exist a map $S^V\otimes X\to X$ realizing an equivalence or a $v_{c(H)}$-self map of exponent $k_H$ on $\Phi^HX$. Conditions like these also have a long history in the subject. For example, applying (i) to $p=2,G=C_2, X=S^0, V=2\sigma$ means that if a map 
\[f\colon S^{2k\sigma}\to S^0 \]
as above induces an equivalence on $\Phi^{C_2}$, then $k$ must be non-positive, which is the Borsuk-Ulam theorem. Moreover, if $k=0$, i.e., $f\colon S^0\to S^0$ and $\Phi^{C_2}f$ is an equivalence, then $f$ must also be an equivalence on underlying spectra, which corresponds to the standard congruence for the table of marks of the $2$-local Burnside ring of $C_2$. The question for which $k$ and $m>0$ there exists a map $S^{k\sigma}\to S^0$ inducing multiplication by $2^m$ on $\Phi^{C_2}$ was posed by Bredon \cite{Bredon-Equivariant} and answered by Landweber \cite{Landweber-equivariant}. Asymptotically, the answer agrees with the condition $l_{C_2}(\{1\})>0$ above (note that in this case $l_{C_2}(\{1\})=0$ is ruled out by (i)(b), since $c(\{1\})=0\neq 0+1=c(C_2)+1$). For general cyclic $p$-groups, a version of Bredon's question was studied in \cite{BalderramaHouZhang-Mahowaldinvariants} and the bounds obtained there again coincide with ours asymptotically.

A remarkable feature of \Cref{thm:selfmapsintro} is that it suffices to check conditions of this kind only for every cyclic $p$-subquotient of $G$.

\begin{remark} Conditions (i) and (ii) describe precisely all asymptotic self maps which arise from the action of the periodicity sheaf, i.e., in this sense the conditions are also necessary. Whether a given self map is induced through this action is determined by a stronger centrality hypothesis, which we plan to include in a future version of this paper.
\end{remark}
\begin{remark} Instead of fixing a direction $V\in \RU(G)$ one might ask for a finite presentation of the whole $\RU(G)[\frac{1}{p}]$-graded monoid (or ring if the type function of $D$ does not contain $0$) $\mathcal{O}_G^{\inv}(D)$ similar to the non-equivariant $\mathcal{O}^{\inv}(\Sp^{\omega,\geq n}_{(p)})\cong ((L/I_n)^{\inv})^\sharp \cong (\F_p[v_n])^{\sharp}$ (for $n>0$). Such a finite presentation generally only exists when the support of $D$ is irreducible, at least when $G$ is abelian (\Cref{prop:invgeneral}). By the sheaf property, a general $\mathcal{O}_G^{\inv}(D)$ can be computed by covering the support of $D$ with irreducibles and forming the corresponding limit, which generally does not have a simple global description.
\end{remark}

\subsection{Sketch of the proofs and organization of the paper}
We quickly outline the ideas in the proof of \Cref{thm:balmerintro} and \Cref{thm:periodicityintro}. 
For the periodicity theorem, one of the key ingredients we use is \Cref{prop:prodsheaf} from \cite{Burklundperiodicity}, which shows that $\mathcal{O}_\star^\sharp$ is a sheaf in the topology generated by maps which are pro-descendable and rationally descendable. This shows that to compute $\mathcal{O}_\star^\sharp$, it is sufficient to provide such a cover of the equivariant sphere for which the descent can be understood at the level of homotopy groups. \cite{Burklundcovering} shows that the non-equivariant map $\mathbb{S} \to \MU$ is such a map, and we use this in \Cref{section:coveringMU} to show for an abelian group $A$ that $\mathbb{S} \to \MU_A$ is too. For general $G$, we use the variant  \[ M_G=\prod_{\stackrel{H\lhd K\subseteq G \text{ s.t.}}{A=K/H \text{ abelian $p$-group}}} \Coind_K^G(\psi_q\MU_A),\]
where $\psi_q$ is the equivalence from $A$-spectra to the subcategory of $K$-spectra whose isotropy is concentrated at subgroups containing $H$ that is inverse to geometric fixed points. In addition to Burklund's theorem \cite{Burklundcovering}, the key ingredient to showing that $\mathbb{S}\to M_G$ is pro-descendable is the identification of the derived defect base of $\MU$ with the family of finite abelian $p$-groups from \cite[Theorem 5.14]{MNN19}, building on earlier work of Quillen and Hopkins--Kuhn--Ravenel.

In \Cref{sec:sheaf_abelian}, comparison with rationalization shows that $\OO_\star^\sharp$ is discrete in each degree. For $A$ abelian, let $R$ be the pro-system representing a thick tensor ideal $D$. Base change to $\MU_A$ gives the equalizer of \Cref{prop:components-MG-descent}
\[
 \OO_\star^\sharp(D)\longrightarrow
 \pi_0\OO_{\star,\MU_A}^\sharp(R\otimes\MU_A)
 \mathrel{\substack{\xrightarrow{\eta_L}\\[-.4ex]\xrightarrow[\eta_R]{}}}
 \pi_0\OO_{\star,\MU_A^{\otimes 2}}^\sharp(R\otimes\MU_A^{\otimes 2}).
\]
For general $G$, \Cref{prop:sheafgeneralG} identifies $\OO_\star^\sharp(D)$ with $\lim_{A\in SQ_p(G)^{\mathrm{op}}}\OO_\star^\sharp(D_A)$.

In \Cref{sec:invsheaf} we define the sheaf of invariant elements $\mathcal{O}^{\inv}$ and construct the comparison map $h\colon \mathcal{O}^{\inv}_G\to\mathcal{O}_\star^\sharp$, which is injective by construction. By descent, it suffices to show that $h$ is an isomorphism when $G=A$ is abelian.

In \Cref{sec:invariant} we determine $\mathcal{O}_A^{\inv}$ on irreducible closed subsets, showing that all invariant elements can be constructed from Euler classes and the equivariant refinements $\mv_n$ from \cite[Sec. 5]{HausmannMeierInvariant}, which refine the classical classes $v_n$.

This explicit description allows us to show in \Cref{sec:iso} that, for $A$ an abelian $p$-group, the comparison $h$ is an isomorphism whenever the support is irreducible. For this we use the topology of the Balmer spectrum and the equivariant nilpotence theorem to show that $B$-geometric fixed points detect equality of invariant classes after $p$-perfection. Taking geometric fixed points at kernels of characters then rules out Euler class denominators in the reduced expression for $\Phi^B(x)$ coming from \Cref{sec:invariant}, so every element of $\mathcal{O}_\star^\sharp(D)$ lies in the image of $h$.

In \Cref{section:invariantelements} we compute $\OO_\star^\sharp$ on basic closed subsets by gluing its values on irreducible closed subsets. This leads to a refined form of Conditions (i) and (ii) in \Cref{thm:selfmapsintro}, since the colimit $(-)^\sharp$ only identifies classes that become equal after some $p$ power, rather than allowing arbitrary powers as we did in the theorem above. This necessitates additionally keeping track of certain units in $\mathbb{F}_p$.

In \Cref{sec:periodic-self-maps} we use this computation to give the existence criterion for central periodic self maps described in \Cref{thm:selfmapsintro}.

Finally, in \Cref{sec:balmer} we show that every type function satisfying the constraints from abelian subquotients can be realized by a compact $G$-spectrum, by iteratively forming cones of a suitable choice of self maps constructed in the previous section. This computes the Balmer spectrum.

\begin{remark} A "proof" of \Cref{thm:balmerintro} was also given in OpenAI's October 6 slop drop. 
That write-up does not discuss periodicity and is hence very different from ours.

We had originally planned to wait for \cite{Burklundperiodicity,Burklundcovering} to appear, but in light of the above event have decided to release our paper now.
\end{remark}

\subsection*{Conventions and notation}
\begin{itemize}
    \item We fix a prime $p$ throughout this paper and except in the introduction, we localize everything implicitly at $p$.  
    \item We use the term \emph{category} for an $\infty$-category in the sense of Joyal and Lurie \cite{HTT,kerodon}.
    \item We let $\mathcal{R}ig$ denote the category of rigid categories in the sense of \cite[Dfn. 9.1.2]{gaitsgory2019study}.
    \item We write $\Phi^H X$ for the $H$-geometric fixed points of a $G$-spectrum $X$ and $\Phi^H(x)\in\pi_{V^H}(\Phi^H X)$ for the image of a class $x\in\pi_V^G X$.
    \item The notation $\rho_G$ denotes the \emph{complex} regular representation of the finite group $G$. 
\end{itemize}

\subsection*{Acknowledgements}
We thank William Balderrama, Piotr Pstragowski and Allen Yuan for helpful conversations.

During the course of this work RWB and IL were supported by the Danish National Research Foundation through the Copenhagen Center for Geometry and Topology (DNRF151). RWB was additionally supported by the Villum foundation through the Villum
Young Investigator grant: Computational Frameworks in Homotopy Theory.
MH was supported by the Hausdorff Center for Mathematics at the University of Bonn (DFG GZ 2047/1, project ID 390685813) and by the European Research Council (ERC) under Horizon Europe (Starting Grant BorSym, ID: 101163408).
IL was supported by the Clay Research Fellowship and NSF Grant No.~DMS-2424441. LM was supported by NWO Vidi grant VI.Vidi.193.111. 

LM and MH would like to thank the Isaac Newton Institute for Mathematical Sciences, Cambridge, for support and hospitality during the programme Equivariant Homotopy theory in Context where work on this paper was undertaken. This work was supported by EPSRC grant no EP/R014604/1.

\subsection*{AI disclosure}
LLMs were only used in the very final stages of this project to check for errors.

\section{Review of Periodicity}
The goal of this section is to introduce some of the relevant definitions and results related to periodicity in a  symmetric monoidal stable category that we use in studying periodicity in the category of $G$-spectra for $G$ finite. We will treat these results here as black boxes and refer to the forthcoming \cite{Burklundcovering} and \cite{Burklundperiodicity} for proofs and details. 

The setup we work in is that of a prepolarized presentably symmetric monoidal category, our main example being $\Sp_G$. The key definition is that of the periodicity sheaf $\mathcal{O}_\star^\sharp$, which in particular assigns to a thick tensor ideal an (appropriately graded) commutative monoid recording periodicity in this tensor ideal. An important fact we use in this paper is \Cref{prop:prodsheaf}, which states that this is a sheaf in a topology generated by pro-descendable maps that are rationally descendable, and the result of \cite{Burklundcovering} that $\mathbb{S} \to \MU$ is pro-descendable.

To begin with, we start with the notion of a prepolarized presentably symmetric monoidal stable category $\CC$, which is a structure that we use to make sense of homotopy groups graded by a group of invertible objects.
\begin{defi} \label[definition]{def:prepolarization}
    A \mdef{prepolarization} on $\CC \in \CAlg(\Pr^L_{\mathrm{st}})$ is 
    a map of grouplike commutative monoids $J : L \to \pic(\CC)$.
    Equivalently, a prepolarization is a map $J^* : \Sp^{L} \to \CC$
    in $\CAlg(\Pr^L_{\mathrm{st}})$
    where the source has its Day convolution symmetric monoidal structure.
\end{defi}

\begin{rmk}
    If $\CC$ is prepolarized, we obtain 
    a lax symmetric monoidal $L$-graded homotopy groups functor
    $\pi_\star \coloneqq \pi_0 \circ J_* $ 
    from $\CC$ to $L$-graded abelian groups that acts by
    \[ c \mapsto \left( \ell \mapsto \pi_0\Map_{\CC}^{\Sp}(J(\ell), c) \right). \]
\end{rmk}

\begin{rmk}  \label[remark]{rmk:trivpi0}
    Under the additional hypothesis that $\pi_1L = 0$
    truncation induces a symmetric monoidal isomorphism between
    $L$-graded abelian groups and 
    $\pi_0L$-graded abelian groups.
    
    Suppose we are given an abelian group $\Gamma$ and a map $\Gamma \to \pi_0\Pic(\CC)$ such that for each element of $\pi_0\Pic(C)$ in the image, 
    the swap map on its tensor square is equivalent to the identity. Then we claim that there is a grouplike commutative monoid $\tilde{\Gamma}$ with $\pi_0\tilde{\Gamma} = \Gamma$, $\pi_1\tilde{\Gamma} = 0$, and a map $\tilde{\Gamma} \to \Pic(\CC)$ refining the original map on $\pi_0$.
    Indeed, this follows from the observation that in a free grouplike commutative monoid on a class, the image of $\pi_1$ is represented by the swap map on tensor squares of elements.
\end{rmk}

\begin{example}\label[example]{example:gspectra}
    Let $G$ be a finite group and consider the map $ku_G \to \pic(\Sp_G)$ given by the $J$-homomorphism. We use this to equip $\Sp_G$ with a prepolarization. Since $\pi_1ku_G=0$, $\pi_\star$ in this case lands in $\RU(G)$-graded abelian groups, which we denote $\pi_\star^G$. The symmetric monoidal structure has no Koszul sign rule, since the swap map on $S^V\otimes S^V$ for a complex representation $V$ is homotopic to the identity as $\mathrm{GL}_2(\mathbb{C})$ is connected.
\end{example}

Let $\CC \in \CAlg(\Cat_{\mathrm{st}})$. Given a map $f\colon R \to S$ of $\mathbb{E}_1$-algebras in $\CC$, we say that $f$ is \emph{descendable} if $S$ generates the category of $R$-bimodules as a thick tensor ideal (see \cite[Definition 4.30]{levy2025c}). In the case $R$ is the unit, this is equivalent to some tensor power of the inclusion of the fiber of the unit map being null, and in this case, we say $S$ is descendable.  This is a generalization of the notion of descendable introduced by Mathew in \cite[Definition 3.18]{MathewGalois}.

Below, we interpret the notion of descendable in terms of pro-algebras in $\CC$, and consider a weakening called pro-descendability. To do this, we define some spaces that are similar to the Balmer spectrum in that they capture support for algebras in the topology coming from descendable covers and pro-descendable covers. 

We recall that a spectral space is a topological space that is an inverse limit of finite $T_0$-spaces. Such spaces are exactly those arising as $\Spec(R)$ for $R$ a commutative ring, and have a basis of quasi-compact open sets. Priestley duality gives a contravariant equivalence between spectral spaces and bounded distributive lattices, where the equivalence sends a spectral space to its lattice of quasi-compact opens. The spectral space can also be recovered from its lattice of all opens, which forms a locale, by passing to the quasi-compact objects inside it. Reversing the order on bounded distributive lattices induces a duality on spectral spaces called Hochster duality.

For $\CC$ a small rigid symmetric monoidal stable category, we write $\Spac_{\otimes}(\CC)$ for the Hochster dual of its Balmer spectrum $\Spec^{\Delta}(\CC)$. Concretely, the opens of $\Spac_{\otimes}(\CC)$ correspond to the support of thick tensor ideals of $\CC$, ordered by inclusion. The quasi-compact opens correspond to thick tensor ideals generated by a single object.

\begin{defi} \label[definition]{dfn:d-space}
The \emph{$d$-space} of $\CC \in \CAlg(\Cat_{\mathrm{st}})$ is the spectral space, $\Spac_d(\CC)$,
with underlying locale the category of $\otimes$-idempotents in $\Ind(\Alg(\CC)^{\op})$.

For an algebra $A \in \Alg(\CC)$, we can consider the descent data pro-algebras:
\[ \delta A \coloneqq \lim\limits_k y \left( \lim\limits_{\Delta_{\mathrm{inj}}^{\leq k}} A^{\otimes \bullet+1} \right) \]

Then the quasi-compact opens in the d-space are given by $\delta A$, and $\delta$ is the universal right exact, monoidal map 
from $\Alg(\CC)^{\op}$ to a lattice.

The $d$-space enjoys the following properties:
\begin{enumerate}
\item $\delta A$ covers $\Spac_d(\CC)$ if and only if $A$ is 
    descendable.
\item The locale of $\otimes$-idempotents in $\Ind(\Alg_{\E_n}(\CC)^{\op})$ is independent of $0 < n < \infty$.
\item Given a $\otimes$-idempotent pro-$\E_n$-algebra $R_\bullet$ we have  
$ \langle R_\alpha \rangle^{\loc} \cong \colim_{\alpha} \Mod_{R_\alpha}(\CC) $ where $\langle R_\alpha \rangle^{\loc}$ is the localizing ideal generated by $R_{\alpha}$ in $\CC$.
\item For $\CC$ small-rigid (3) induces an isomorphism between 
    $\Spac_d(\CC)$ and $\Spac_\otimes(\CC)$.
\end{enumerate}
\end{defi}

\begin{defi}
The pro${}_\kappa$-$d$-space of $\DD \in \CAlg(\Pr^L_{\mathrm{st}})$ 
is the spectral space, $\Spac_d^\kappa(\DD)$, 
whose lattice of qc opens is the target of the universal 
right exact, $\kappa$-cofiltered limit preserving, monoidal map 
$\delta_\kappa$ from $\Alg(\DD)^{\op}$ to a lattice.
Allowing $\kappa$ to vary we obtain a diagram of spectral spaces
\[ \Spac_d^\omega(\DD) \hookrightarrow \Spac_d^{\omega_1}(\DD) \hookrightarrow \cdots \hookrightarrow \Spac_d^\lambda(\DD) \hookrightarrow \Spac_d^\kappa(\DD) \hookrightarrow \cdots \]
along which $\delta_\kappa A$ restricts to $\delta_\lambda A$.
\end{defi}

\begin{defi}
Let $\DD \in \CAlg(\Pr^L_{\mathrm{st}})$.
An $A \in \Alg(\DD)$ is \mdef{pro-descendable} 
if $\delta_\omega A$ covers $\Spac_d^\omega(\DD)$.
\end{defi}

A key fact that we use is the following strengthening of the nilpotence theorem of Hopkins--Smith \cite{HopkinsSmith}:
\begin{thm}[\cite{Burklundcovering}]\label[theorem]{thm:S to MU is pro-d}
    $\MU$ is pro-descendable in $\Sp$.
\end{thm}

\begin{defi} \label[definition]{dfn:f-center}
    Fix an $L \in \mathrm{CMon}(\Spc)^{\mathrm{grp}}$ 
    with $\eta=0$ on $\pi_0L$ and
    a multiplicative subset $\sharp \subseteq \N$. We use $L_\sharp$ to denote $L$ with the action of elements of $\sharp$ invertible.
    Given a prepolarized rigid category $J : L \to \CC$
    we let $\mathcal{O}_\star^\sharp$ denote the limit preserving functor 
    \begin{align*}
       \mathcal{O}_\star^\sharp\ \  \colon\ \  \Pro(\Alg_{\E_2}(\CC))\quad &\longrightarrow \quad\Pro(\mathrm{Mon}(\Spc))_{/L_\sharp} \\
        R_\bullet\qquad\quad &\longmapsto\ \  \lim_{\alpha} \colim_{\substack{x \mapsto x^s, \\ s \in \sharp}} \Omega^\infty J_*(R_\alpha).
    \end{align*}
    The \mdef{periodicity sheaf} is the restriction of 
    $\mathcal{O}_\star^\sharp$ to the $d$-space of $\CC^\omega$.
    The raison d'etre of the periodicity sheaf 
    being that through \Cref{dfn:d-space}(3) elements of $\mathcal{O}_\star^\sharp$  
    act centrally and act uniquely up to raising to $\sharp$-powers  
    on every finite diagram in $\langle S \rangle$.
    
    Given an open $S \subseteq \Spac_d(\CC^\omega)$ and an 
    $x \in \mathcal{O}_{\star}^\sharp(S)$
    we let $V(S;x) \subseteq S$ denote the vanishing locus of $x$.
    Making this concrete, given an $A \in \Alg_{\E_{n}}(\CC)$
    with $A \in \langle S \rangle$ we have an isomorphism
    \[ {}\hspace{3.5cm} V(S;x) \otimes A \cong \varprojlim\nolimits_k y(A/x^{k}) \qquad\in\quad \Pro(\Alg_{\E_{n-1}}(\CC)) \]
    where the right hand side is formed using \cite{burklund2022multiplicative}.
\end{defi}      
 

\begin{lemma}\label[lemma]{lem:periodicity-component}
    Let $y \in L_\sharp$ and let $x$ be a point in the fiber of $\mathcal{O}^{\sharp}_\star(R)$ at $y$.
    Then the component of $x$ in the fiber of $\mathcal{O}^{\sharp}_\star(R)$ at $y$ is isomorphic to
    $\mathrm{SL}_1(R_{\sharp}[x^{-1}])$.
\end{lemma}

\begin{prop}\label[proposition]{prop:prodsheaf}
    Fix $J : L \to \CC$, $\sharp$ and $R$ as in \Cref{dfn:f-center}.
    The induced functor 
    \[ \mathcal{O}_\star^\sharp((-)^*(R)) \colon \Rig_{\CC/} \to \Pro(\mathrm{Mon}(\Spc))_{/L_\sharp} \]        
    is a sheaf for the finitary superextensive pretopology on $\Rig_{\CC/}^{\op}$ with singleton covers those maps 
    $ g : \DD \to \mathcal{E} $ with 
    $g_*\one$ pro-descendable in $\DD$ and 
    $g_*\one_{\sharp}$ descendable in $\DD_{\sharp}$.
\end{prop}




The following theorem describes $\mathcal{O}_\star^\sharp$ in terms of $\sharp$-perfected invariant elements.


\begin{thm}
    Fix $J : L \to \CC$ and $\sharp$ as in \Cref{dfn:f-center}.
    Given an $A \in \Alg(\CC)$ with $A_\sharp = 0$ we have 
    \[ 
    \mathcal{O}_\star^\sharp( \delta A ) \cong 
    \colim_{\substack{ x \mapsto x^s \\ s \in \sharp }} 
    \mathrm{Eq} \left( \pi_\star(A) \rightrightarrows \pi_\star(A \otimes A) \right).
    \]   
\end{thm}

\section{Covering the $G$-sphere via complex bordism}
\label{section:coveringMU}

The goal of this section is to extend \Cref{thm:S to MU is pro-d}, which shows $\mathbb{S} \to \MU$ is pro-descendable to the equivariant context. Fix a finite group $G$ and let $p^*$ denote inflation from the trivial group. Since this is a symmetric monoidal colimit preserving functor, we immediately obtain: 
\begin{cor}
    The map $\mathbb{S}_G = p^*\mathbb{S}\to p^*\MU$ is pro-descendable.
\end{cor}

 The goal of this section is to show that the inflation $p^*\MU$ can be replaced by more genuine equivariant forms of complex bordism whose associated homology theories relate to equivariant formal groups and equivariant Lazard rings. Recalling the necessary notation, we will first state our results and then prove them towards the end of this section.

We recall that the global structure of complex bordism gives rise to an inflation map $p_G^*\MU\to \MU_G$. 
\begin{prop} \label[proposition]{prop:descent1} The map $p_G^* \MU\to \MU_G$ is descendable.
\end{prop}
This proposition will be the main tool to analyze periodicity for finite abelian groups. For general finite groups we do not have an algebraic interpretation of $\pi_*^G \MU_G$. Instead we consider a variant $M_G$ built from all $\MU_{A}$ for $H\lhd K \subseteq G$ with $A = K/H$ an abelian $p$-group (the ``internal abelian $p$-groups''). To promote $\MU_{A}$ to a $G$-spectrum, consider first the full subcategory $Sp_{K,\geq H}$ of those $K$-spectra with isotropy concentrated at subgroups containing $H$. Denote by $\underline{\Phi}^{H\lhd K}$ the $H$-geometric fixed points viewed as an $A = K/H$-spectrum. They define a symmetric monoidal equivalence
\[  \underline{\Phi}^{H\lhd K}\colon Sp_{K,\geq H} \to Sp_A,\]
whose inverse we denote by $\psi_q$ for $q\colon K \to A$ the projection. (This was denoted by $\phi_H$ in \cite[Definition 4.1]{HillPrimer}.) Explicitly, $\psi_q$ is given by the composite of inflation along $q$ and smashing with the universal space $\tilde{E}\mathcal{F}_{K,H}$ for the family $\mathcal{F}_{K,H}$ of subgroups of $K$ not containing $H$. The map $S^0 \to \tilde{E}\mathcal{F}_{K,H}$ induces a natural transformation $q^* \Rightarrow \psi_q$, which becomes an equivalence under $\underline{\Phi}^{H\lhd K}$. We further denote by $\Coind^G_K$ the right adjoint to the restriction functor from $G$-spectra to $K$-spectra. 

We set
\[ M_G=\prod_{\stackrel{H\lhd K\subseteq G \text{ s.t.}}{A=K/H \text{ abelian $p$-group}}} \Coind_K^G(\psi_q\MU_A).\]
 We have a map
\[ p_G^* \MU\to M_G\]
given in component $A=K/H$ by the adjoint of the map 
\begin{equation} \label{eq:MGMap} \kappa_{K/H}\colon \res_K^Gp_G^* \MU \simeq p_K^*\MU \simeq q^*p_A^* \MU\to  q^*\MU_A\to \psi_q \MU_A. \end{equation}
Note that since $\Phi^Hq^*= \res_{e}^A$, the morphism $q^*p_A^*\MU \to q^*\MU_A$ and hence $\kappa_{K/H}$ becomes an equivalence upon taking $\Phi^H$. 

After showing \Cref{prop:descent1}, we will show: 
\begin{prop} \label[proposition]{prop:descent2} The map $p_G^* \MU\to M_G$ is descendable.
\end{prop}
Since a pro-descendable map followed by a descendable map has pro-descendable composite, we obtain the main take-away from this section.
\begin{theorem}\label[theorem]{thm:G-equivariant pro-d-covers}
    For every finite group $G$, the maps $\mathbb{S}_G\to \MU_G$ and $\mathbb{S}_G\to M_G$ are pro-descendable. 
\end{theorem} 

The starting point for the proof of \Cref{prop:descent1,prop:descent2} is the following lemma which shows that descendability can be checked on geometric fixed points. We write here and in the following $\beta\colon \Sp_G \to \Sp^{BG}$ for the Borelification functor to Borel-equivariant spectra. We routinely view $\Sp^{BG}$ as a subcategory of $\Sp_G$ via the fully faithful right adjoint to $\beta$. (We also write $\beta X$ or $\beta_G X$ for a non-equivariant spectrum $X$ equipped with the trivial Borel $G$-action.)
 \begin{lemma} \label[lemma]{lem:descent1}
    Let $G$ be a finite group. A map of commutative algebras $R\to S$ in $G$-spectra is descendable
    iff for every subgroup $H$ of $G$ the induced map
    \[ \beta \underline{\Phi}^{H\lhd N_G(H)} R\to \beta  \underline{\Phi}^{H\lhd N_G(H)} S  \]
    is descendable in Borel-$W_GH$-spectra.
\end{lemma}
\begin{proof} The `only if' direction follows from the fact that the functor 
\[ \beta \underline{\Phi}^{H\lhd N_G(H)}\colon Sp_G \to Sp^{BW_GH} \]
is exact and symmetric monoidal and hence preserves descendable maps.

For the other direction, we assume that $\beta \underline{\Phi}^{H\lhd N_G(H)} R\to \beta  \underline{\Phi}^{H\lhd N_G(H)} S$ is descendable for all $H$. We  choose an ascending chain
\[ \mathcal{F}_{-1}\subseteq \mathcal{F}_0 \subseteq \hdots \subseteq \mathcal{F}_m \]
of families of subgroups of $G$, such that $\mathcal{F}_{-1}=\varnothing$, $\mathcal{F}_m=All$, and such that each $\mathcal{F}_i$ only contains one conjugacy class $\langle H_i\rangle$ not contained in $\mathcal{F}_{i-1}$. We get an associated chain of universal $G$-spaces
\[ \varnothing = E\mathcal{F}_{-1} \subseteq EG=E\mathcal{F}_0\subseteq E\mathcal{F}_1 \subseteq \hdots \subseteq E\mathcal{F}_m\simeq *. \]
Then $E\mathcal{F}_i/E\mathcal{F}_{i-1}$ has contractible $H$-fixed points for all subgroups $H$ except at the conjugacy class of $H_i$, where the fixed points are homotopy equivalent to $S^0$. By closure of tt-ideals under extensions, it suffices to see that the $R$-module $(E\mathcal{F}_i/E\mathcal{F}_{i-1})\otimes R$ lies in the tt-ideal generated by $S$, for all $i=0,\hdots,m$. 

For a family $\FF$ of subgroups of $G$, denote by $\Sp_G^{\FF}$ and $\Mod_R^{\FF}$ the full subcategories of $G$-spectra and $R$-modules respectively whose geometric fixed points are concentrated at subgroups in $\FF$. 
Since $(E\FF_i)_+ \to \mathbb{S}$ is idempotent in $\Sp_G^{\op}$, \cite[Section 4.8.2]{HA} shows that 
\[\xymatrix{ \Sp_G \ar@/_/[r] & \ar@/_/[l] \Sp_G^{\FF_i} }\]
is a colocalization and $\Sp_G^{\FF_i}$ obtains a symmetric monoidal structure with tensor unit $(E\FF_i)_+$. Since $(E\FF_i)_+ \to E\FF_i/E\FF_{i-1}$ is idempotent in $\Sp_G^{\FF_i}$, we obtain likewise $\Sp_G^{\langle H_i\rangle}$ as a symmetric monoidal localization of $\Sp_G^{\FF_i}$ with tensor unit $E\FF_i/E\FF_{i-1}$. The same argument identifies $\Mod_R^{\langle H_i\rangle}$ with $\Mod_{E\FF_i/E\FF_{i-1}\tensor R}(\Sp_G^{\langle H_i\rangle})$.
The functor 
\[\beta \underline{\Phi}^{H_i\lhd N_G(H_i)}\colon \Sp_G^{\langle H_i\rangle} \to \Sp^{BW_GH_i}\]
is a symmetric monoidal equivalence by \cite[Theorem 6.1.27]{AyalaMazel-GeeRozenblyumStratified}.  
Thus, 
\begin{equation}\label{eq:BorelEquivalence}\beta \underline{\Phi}^{H_i\lhd N_G(H_i)}\colon \Mod_R^{\langle H_i\rangle} \to \Mod_{\beta\underline{\Phi}^{H_i\lhd N_G(H_i)} R}(\Sp^{BW_GH_i})\end{equation}
is also a symmetric monoidal equivalence, using $\beta \underline{\Phi}^{H_i\lhd N_G(H_i)} (E\mathcal{F}_i/E\mathcal{F}_{i-1} \tensor R) \simeq \beta \underline{\Phi}^{H_i\lhd N_G(H_i)} R$.

By construction, $(E\mathcal{F}_i/E\mathcal{F}_{i-1})\otimes R$ lies in $\Mod_R^{\langle H_i\rangle}$.
Since $(E\mathcal{F}_i/E\mathcal{F}_{i-1})\otimes S$ corresponds to $\beta \underline{\Phi}^{H_i\lhd N_G(H_i)} S$ under the equivalence \eqref{eq:BorelEquivalence}, our assumption implies that $(E\mathcal{F}_i/E\mathcal{F}_{i-1})\otimes R$ lies in the tt-ideal generated by $(E\mathcal{F}_i/E\mathcal{F}_{i-1})\otimes S$. Since the latter lies in the tt-ideal generated by $S$, this finishes the proof. 
\end{proof}

To prove \Cref{prop:descent1}, we need the existence of extra deflation maps not present in $\MU_G$ but only in $\MUP_G$, i.e.\ in the Thom spectrum over the universal virtual $G$-equivariant complex vector bundle over $\BUP_G\simeq \Omega^{\infty} \KU_G$. Like for $\BU$, there is an \emph{inflation} map 
\[ \BUP_{G/H}\to  \BUP_G^{H\lhd G}, \]
which can e.g.\ be induced from the inclusion maps \[\BU(n)_{G/H} = \mathrm{Gr}_n(\mathcal{U}_{G/H})\subseteq \BU(n)^H_G = \mathrm{Gr}_n(\mathcal{U}_G)^H,\]
where $\mathcal{U}_G$ is a complete $G$-universe and we choose $\mathcal{U}_{G/H} = \mathcal{U}_G^H$. 
Thomification yields an \emph{inflation} map
\[ \MUP_{G/H}\to \underline{\Phi}^{H\lhd G}\MUP_G. \]
\begin{lemma}\label[lemma]{MUPRetract}
    Let $H\lhd G$ be a normal subgroup. Then the inflation map $\MUP_{G/H} \to \underline{\Phi}^{H\lhd G} \MUP_G$ admits a retraction in $\CAlg(\Sp_{G/H})$.  
\end{lemma}
\begin{proof}
    Let $\varphi\colon G\to G/H$ be the projection. Since Thom spectra send fixed points to geometric fixed points, 
\begin{equation} \label{eq:PhiMUP}\underline{\Phi}^{H\lhd G} \MUP_G \simeq Th((\BUP_G)^{H\lhd G} \to \BUP_{G/H}).\end{equation}
Here,
\begin{itemize}
    \item $(\BUP_G)^{H\lhd G}$ denotes the $H$-fixed points viewed as a genuine $G/H$-space, and
    \item the map to $\BUP_{G/H}$ classifies the virtual $G/H$-bundle over $(\BUP_G)^{H\lhd G}$ obtained from the universal virtual $G$-bundle over $\BUP_G$ by passing to $H$-fixed points on fibers.
\end{itemize} 
Since the Thom spectrum over $\BUP_{G/H}$ itself agrees with $\MUP_{G/H}$, we in particular obtain a ``deflation'' map of commutative algebras
\[ \underline{\Phi}^{H\lhd G}\MUP_G\to \MUP_{G/H}.\]

Since the composite $\BUP_{G/H}\to  \BUP_G^{H\lhd G}\to \BUP_{G/H}$ is homotopic to the identity map as a commutative algebra map, it follows that likewise
\[ \MUP_{G/H}\to  \underline{\Phi}^{H\lhd G}\MUP_G\to \MUP_{G/H}\]
is homotopic to the identity map. Thus, $\MUP_{G/H}$ is a retract of $\underline{\Phi}^{H\lhd G}\MUP_G$.
\end{proof}
\begin{remark}
    The map $(\BUP_G)^{H\lhd G} \to \BUP_{G/H}$ from \Cref{eq:PhiMUP} does \emph{not} restrict to a map $\BU_G^{H\lhd G} \to \BU_{G/H}$: for a virtual representation $V$ of dimension $0$, the fixed points $V^H$ need not be of virtual dimension $0$ again. 
\end{remark}

\begin{proof}[Proof of \Cref{prop:descent1}] By \Cref{lem:descent1} we need to show that the inflation map
\[ \beta_{W_GH} \MU\simeq \beta \underline{\Phi}^{H\lhd N_G(H)} p^*\MU\to \beta \underline{\Phi}^{H\lhd N_G(H)} \MU_G\]
is descendable in $Sp^{BW_GH}$, for every subgroup $H$ of $G$. Note that the restriction of $\MU_G$ to the normalizer $N_G(H)$ is equivalent to $\MU_{N_G(H)}$. Therefore it suffices to consider the case where $H$ is normal in $G$, and hence $W_G(H)=G/H$. 

By \Cref{MUPRetract}, the map $\MUP_{G/H}\to  \underline{\Phi}^{H\lhd G}\MUP_G$ admits a retraction and is thus descendable in $G/H$-spectra. Hence so is its Borelification 
\[ \beta \MUP\simeq \beta \MUP_{G/H}\to \beta \underline{\Phi}^{H\lhd G} \MUP_G. \]
\Cref{lem:descent1} implies that $p_G^* \MUP\to \MUP_G$ is descendable.
The map $p_G^*\MU\to p^*\MUP$ is descendable, too, since $\MUP$ is a wedge of shifted copies of $\MU$. Hence, $p_G^* \MU$ lies in the tt-ideal of $p_G^*\MU$-modules generated by $\MUP_G$, which agrees with the tt-ideal generated by $\MU_G$. This finishes the proof.
\end{proof}

For the proof of \Cref{prop:descent2} we need another preparatory lemma:
\begin{lemma} \label[lemma]{lem:descent2} Let $R\to S$ be a map of commutative $G$-ring spectra and $\mathcal{F}$ a family of subgroups of $G$, such that $\Phi^K R=0$ for all $K\notin \mathcal{F}$. Then $R\to S$ is descendable iff the restriction $\res^G_H R\to \res^G_H S$ is descendable for all $H\in \mathcal{F}$.
\end{lemma}
\begin{proof} The only if direction is clear, since the restriction functor is symmetric monoidal. 

For the other direction we assume that $\res^G_H R\to \res^G_H S$ is descendable for all $H\in \mathcal{F}$. Hence $\res^G_H R$ lies in the tt-ideal in $\res^G_H R$-modules generated by $\res^G_H S$. It follows that \[G/H_+\otimes R\simeq \Coind^G_H \res^G_H R\] 
lies in the tt-ideal in $R$-modules generated by $G/H_+\otimes S$ for all $H\in \mathcal{F}$ and hence in the tt-ideal generated by $S$. 

It therefore suffices to see that $R$ lies in the tt-ideal generated by all $G/H_+\otimes R$ with $H\in \mathcal{F}$, given the assumption that $\Phi^K R=0$ for all $K\notin \mathcal{F}$. By \cite[Theorem 6.41]{MNN17}, $R$ lies in the tt-ideal in $Sp_G$ generated by all orbits $G/H_+\otimes \mathbb{S}_G$ with $H\in \mathcal{F}$. Basechanging to $R$-modules and using that $R$ is a retract of $R\otimes R$ (with $R$-module structure through the first copy of $R$), the claim follows.
\end{proof}
We want to apply the previous lemma to $R=\beta \MU$ the Borel theory for $\MU$. In \cite[Theorem 5.14]{MNN19}, building on earlier work of Quillen and Hopkins--Kuhn--Ravenel, it is shown that the derived defect base of integral Borel $\MU$ is the family of abelian groups which are a $q$-group for some prime $q$, i.e., its $K$-geometric fixed points vanish whenever $K$ is not of this form. Since we are working $p$-locally, Tate cohomology of $q$-groups for $q \neq p$ vanishes, so the derived defect base of $\beta \MU$ simplifies to the family of abelian $p$-groups.

\begin{proof}[Proof of \Cref{prop:descent2}] By \Cref{lem:descent1}, $p^*\MU \to M_G$ is descendable if and only if 
\[ \beta_{W_GH}\MU\to \beta \underline{\Phi}^{H\lhd N_G(H)} M_G\]
is descendable for all $H\subseteq G$, using that $\Phi^H p^*\MU \simeq \MU$. 

Using that $\Phi^K \beta \MU=0$ when $K$ is not an abelian $p$-group and \Cref{lem:descent2}, we further reduce to showing that 
\[ \beta_A \MU\to \beta \underline{\Phi}^{H\lhd K} M_G\]
is descendable in Borel-$A$-spectra for every subgroup $H$ of $G$ and abelian $p$-subgroup $A=K/H$ of $W_GH$. We will do so by showing that the morphism
\[\MU 
\to 
 \Phi^H M_G=\Phi^H\res_K^GM_G\] 
 we obtain by taking underlying spectra 
has a Borel $A$-equivariant $\MU$-module retraction. By construction, $M_G$ has a factor $\Coind_K^G(\psi_q \MU_A)$ and the counit $\res_K^G\Coind_K^G (\psi_q \MU_A)\to \psi_q\MU_A$ defines a further $K$-equivariant retraction of $\res_K^GM_G$. 
The resulting Borel $A$-equivariant map 
\[\MU \simeq \Phi^Hp^*_G\MU \to \Phi^HM_G \to \Phi^H\Coind_K^G(\psi_q \MU_A) \to \Phi^H\psi_q\MU_A \simeq \MU\] 
is given by applying $\Phi^H$ to $\kappa_{K/H}\colon \res^G_Kp^*_G\MU \to \psi_q\MU_A$ from \Cref{eq:MGMap} and is thus indeed an equivalence, as noted right after loc.cit. 
\end{proof}

The relationship between $\mathbb{S}_G$ and $\MU_G$ (as well as $M_G$) simplifies rationally, where we have the following:

\begin{prop}\label[proposition]{prop:rationaldcover} For every finite group $G$, the maps $(\mathbb{S}_G)_{\Q}\to (\MU_G)_{\Q}$ and $(\mathbb{S}_G)_{\Q}\to (M_G)_{\Q}$ are descendable.
\end{prop}
\begin{proof}
    Using \Cref{prop:descent1,prop:descent2}, it suffices to replace \Cref{thm:S to MU is pro-d} by the statement that $\mathbb{S}_{\Q} \to \MU_{\Q}$ is descendable. This is true since the map admits a retraction.
\end{proof}

\section{Reduction to abelian $p$-groups and to $\pi_0$}\label{sec:sheaf_abelian}

Recall as in \Cref{example:gspectra} that we consider $\Sp_G$ with the $\ku_G$-graded prepolarization coming from complex representation spheres. One main goal in this paper will be to understand the periodicity sheaf $\mathcal{O}_{\star}^{\sharp}$ on $\Spac_{\otimes}(\Sp_G^\omega)$.

For $E\in\CAlg(\Sp_G)$, write $\mathcal{O}_{\star,E}^{\sharp}$ for the periodicity sheaf of $\Mod_E(\Sp_G)$ with the prepolarization induced by base change. When $E=\mathbb{S}_G$, we omit $E$ and write $\mathcal{O}_\star^\sharp$. Using the identification $\Spac_d(\Sp_G^\omega)\cong\Spac_{\otimes}(\Sp_G^\omega)$ from \Cref{dfn:d-space}, we evaluate $\mathcal{O}_\star^\sharp$ on quasi-compact opens $U$ of $\Spac_{\otimes}(\Sp_G^\omega)$. For a compact $G$-spectrum $X$, we write $\mathcal{O}_\star^\sharp(\langle X\rangle)$ for $\mathcal{O}_\star^\sharp(U)$ when $U$ is the Balmer support of $X$ and $\langle X\rangle$ is the thick tensor ideal generated by $X$. For $\sharp=\{p^j\mid j\geq 0\}$ and a virtual complex $G$-representation $V$, we write $\mathcal{O}_V^\sharp$ for the fiber of the underlying pro-space of $\mathcal{O}_\star^\sharp$ over the point of $\ku_G[1/p]$ corresponding to $V$.

The goal of this section is to reduce the computation of this to the case where $G$ is an abelian $p$-group, and to reduce it to a discrete question. 

We recall from \cite{BalmerSanders} that the map
\begin{eqnarray*} \Spec^{\Delta}(Sp^{\omega})\times \Sub(G)/G& \to & \Spec^{\Delta}(Sp_G^{\omega}) \\
                    (\mathfrak{p},[H])&\mapsto & (\Phi^H)^* \mathfrak{p}
\end{eqnarray*}
is a bijection. The spectrum $\Spac_{\otimes}(Sp^{\omega})$ is given by the ideals $P_n$, for all $n\in \N\cup\{\infty\}$, consisting of finite spectra with vanishing $n$th Morava $K$-theory. Given a subgroup $H$ of $G$ and $n\in \N\cup\{\infty\}$, we write $P^G_{H,n}$ for the corresponding prime ideal in $Sp_G^{\omega}$. The support of a finite $G$-spectrum $X$ is then given by all $P^G_{H,n}$ such that $K(n)_* \Phi^H X\neq 0$. In other words, the support of $X$ is encoded in its type function
\begin{eqnarray*} \type_X(-)\colon \Sub(G)/G & \to & \N\cup\{\infty\} \\
                               H & \mapsto & \type (\Phi^H X)
\end{eqnarray*}
via
\[ \supp(X)=\{ P^G_{H,n} \ | \ \type_X(H) < n+1\}. \]
When $R$ is a compact $E_2$-ring, its homotopy ring $\pi_*^G R$ is $p$-nilpotent if and only if the type of $\Phi^H R$ is at least $1$ for every subgroup $H$. Hence, $\pi_0\mathcal{O}_\star^\sharp(C)$ forms a graded commutative ring if and only if $C$ corresponds to a height function whose image does not contain $0$.

\subsection{Reduction to $\pi_0$}

We now show that the computation of the periodicity sheaf essentially reduces to that of its $\pi_0$.

\begin{lemma}\label[lemma]{lem:periodicity-higher-homotopy}
Let $R\in\Pro(\Alg_{\EE_2}(\Sp_G))$, $E\in\CAlg(\Sp_G)$, and $V\in \RU(G)$. The square
\[
\xymatrix{
 \OO_{V,E}^\sharp(R\otimes E) \ar[r] \ar[d] &
 \OO_{V,E_{\Q}}^\sharp((R\otimes E)_{\Q}) \ar[d] \\
 \pi_0\OO_{V,E}^\sharp(R\otimes E) \ar[r] &
 \pi_0\OO_{V,E_{\Q}}^\sharp((R\otimes E)_{\Q})
}
\]
is a pullback of pro-spaces. For $x\in\lim\OO_{V,E}^\sharp(R\otimes E)$ there is a natural equivalence of pointed pro-spaces
\[
 \bigl(\OO_{V,E}^\sharp(R\otimes E)\bigr)_{[x]}
 \simeq \prod_{[H]\in\Sub(G)/G}
 \mathrm{SL}_1\!\left((\Phi^H\bigl((R\otimes E)_{\Q}[x^{-1}]\bigr))^{hW_GH}\right).
\]
\end{lemma}
\begin{proof}
By \Cref{lem:periodicity-component}, the component at $x$ identifies with the identity component of the units of $(R\otimes E)_{\Q}[x^{-1}]$ before and after rationalization. This holds for every component at each stage, so the map on each fiber of the vertical maps is an equivalence. Thus the square is a pullback at each stage and hence in pro-spaces. Under the rational splitting
\[
 (\Sp_G)_{\Q}\simeq\prod_{[H]\in\Sub(G)/G}\Sp_{\Q}^{BW_GH},
\]
maps from the unit into $(R\otimes E)_{\Q}[x^{-1}]$ are computed by taking homotopy fixed points on each factor. Taking the identity component of the units gives the desired natural equivalence at each stage.
\end{proof}

\begin{cor}\label[corollary]{cor:compact-periodicity-higher-homotopy}
Let $X$ be a compact $G$-spectrum and $V\in \RU(G)$. Then $\OO_V^\sharp(\langle X\rangle)$ is a discrete pro-space.

Let $M$ be $M_G$ or $\MU_G$, where we allow the latter only when $G$ is abelian. For $E=M^{\otimes n}$, $n\geq1$, and $x\in\lim\OO_{V,E}^\sharp(\langle X\otimes E\rangle)$, the positive homotopy pro-groups at $x$ are pro-constant and vanish in odd degrees.
\end{cor}
\begin{proof}
Apply \Cref{lem:periodicity-higher-homotopy} to the pro-algebra for $\langle X\rangle$. In each $\Sp_{\Q}^{BW_GH}$ factor, $\langle(\Phi^H X)_{\Q}\rangle=0$ or $\langle(\Phi^H X)_{\Q}\rangle=\langle\S_{\Q}\rangle$. For $E=\S_G$, localizing the second factor at the image of $x$ gives $0$ or $\S_{\Q}$, since every nonzero homogeneous element of $\pi_*\S_{\Q}$ is a unit. Thus $\OO_{V,\S_{\Q}}^\sharp(\langle X_{\Q}\rangle)$ is discrete. The pullback in \Cref{lem:periodicity-higher-homotopy} now gives $\OO_V^\sharp(\langle X\rangle)\simeq\pi_0\OO_V^\sharp(\langle X\rangle)$. 

For $E=M^{\otimes n}$ the same two ideals give pro-constant factors. The rational K\"{u}nneth formula reduces the calculation to the geometric fixed points of $\MU_A$ for abelian $A$. These are even integrally by \cite{tomDieckBordism} (see also \cite[Section~5.7]{Hausmann}), and localization at $x$ preserves evenness since $V^H$ has even dimension.
\end{proof}

Combined with results from previous sections we obtain the following descent statement on the level of $\pi_0$:
\begin{prop}\label[proposition]{prop:components-MG-descent}
Let $R$ be an $\EE_2$-ring in $G$-spectra. Let $M$ be $M_G$ or $\MU_G$, where we allow the latter only when $G$ is abelian. The unit of $M$ induces an equalizer of $\RU(G)[\frac{1}{p}]$-graded monoids
\[
\pi_0\OO_{\star}^\sharp(R)
\longrightarrow \pi_0\OO_{\star,M}^\sharp(R\otimes M)
\mathrel{\substack{\xrightarrow{\eta_L}\\[-.4ex]\xrightarrow[\eta_R]{}}} \pi_0\OO_{\star,M^{\otimes 2}}^\sharp(R\otimes M^{\otimes 2}).
\]
For a compact $G$-spectrum $X$, applying this equalizer to the rings in the pro-object corresponding to $\langle X\rangle$ gives an equalizer of $\RU(G)[\frac{1}{p}]$-graded pro-monoids. For each of the three resulting pro-spaces $Y$ in a fixed degree, the map $\pi_0(\lim Y)\to\lim\pi_0(Y)$ is a bijection.
\end{prop}
\begin{proof}
By \Cref{thm:G-equivariant pro-d-covers,prop:rationaldcover}, $\S_G\to M$ is pro-descendable and rationally descendable. Thus by \Cref{prop:prodsheaf} applied to the constant pro-algebra $R$, $\OO_{\star}^\sharp(R)$ is the totalization of the descent diagram with $q$th term $\OO_{\star,E_q}^\sharp(R\otimes E_q)$, where $E_q=M^{\otimes(q+1)}$.

We first show that the map to the $M$-term is injective. Suppose two classes in the $p$-perfection of $R$ have the same image after base change to $M$. After taking a common $p$ power, we may represent them as $a,b\in\pi_W^G R$ with the same image in $\pi_W^G(M\otimes R)$. By the equivariant nilpotence theorem \cite[Section 3]{BarthelGreenleesHausmann}, $d=a-b$ is nilpotent. The splitting of $\S_{G,\Q}\to M_{\Q}$ shows that $p^r d=0$ for some $r$.

Choose $m$ with $d^m=0$. For $k$ sufficiently large, $p^r$ divides $\binom{p^k}{j}$ for $1\leq j<m$, so $(b+d)^{p^k}=b^{p^k}$. Thus $a$ and $b$ agree in the $p$-perfection of $\pi_\star^G R$. This proves injectivity.

It remains to lift a class in the equalizer. Choose a representative $b\in\pi_W^G(R\otimes M)$. After raising $b$ to a $p$ power, we may assume that $\eta_L b=\eta_R b$. Rationally $b$ lifts to the totalization, since the retraction $r\colon M_{\Q}\to\S_{\Q}$ of the unit contracts the augmented Amitsur complex on homotopy.

Restrict the descent diagram to the components of the images of $b$. By \Cref{lem:periodicity-higher-homotopy}, rationalization induces an equivalence on these components in each cosimplicial degree, hence on their totalizations. The rational lift therefore gives a class lifting $[b]$ for $R$.

Applying the equalizer levelwise gives the claim for $\langle X\rangle$. Let $Y$ be any of the three terms of the diagram for $\langle X\rangle$ before taking $\pi_0$. There is a surjection $\pi_0(\lim Y)\to\lim\pi_0(Y)$. At each $x\in\lim Y$, the pro-group $\pi_1(Y,x)$ is zero by \Cref{cor:compact-periodicity-higher-homotopy}, so by the Milnor sequence the fiber at the image of $x$ is a point. This proves the last assertion.
\end{proof}

\subsection{Reduction to abelian $p$-groups}\label{subsec:redpgroups}
Next we explain that  \Cref{prop:components-MG-descent} implies that the periodicity sheaf on $\Spec^{\Delta}(Sp_G^\omega)$ can be expressed in terms of the periodicity sheaves for all its abelian $p$-subquotients (\Cref{prop:sheafgeneralG}).

Recall that
\[ M_G=\prod_{H\lhd K\subseteq G, A=K/H \text{ abelian $p$-group}} \Coind_K^G(\psi_q\MU_A)\]
where $q_{K,H}\colon K\to K/H=A$ is the projection, and
\[ \psi_q\colon \Sp_A\to \Sp_{K,\geq H} \]
is the inverse of the equivalence $\underline{\Phi}^{H\lhd K}$ identifying the subcategory of those $K$-spectra with isotropy above $H$ with $A=K/H$-spectra.
In the homotopy groups below, the coinduction adjunction sends a degree $V\in \RU(G)$ to $\res^G_K V$, and the geometric fixed point equivalence sends this restricted degree to $(\res^G_K V)^H\in \RU(A)$.

Now let $X$ be a compact $G$-ring spectrum. Then an element $x\in \pi_{\star}^G (M_G\otimes X)$ decomposes into a tuple of elements 
\[ x_A\in \pi_{\star}^G(\Coind_K^G(\psi_q \MU_A)\otimes X)\cong \pi_{\star}^K (\psi_q\MU_A\otimes \res^G_K X)\cong \pi_{\star}^A(\MU_A\otimes \underline{\Phi}^{H\lhd K} X) \]for every internal abelian group $A=K/H$ of $G$. Recall that $x$ is invariant if $s(x)=t(x)$, where $s$ and $t$ are the source and target maps
\[ \pi_{\star}^G (M_G\otimes X)\overset{s,t}\rightrightarrows \pi_{\star}^G (M_G\otimes M_G\otimes X)\]
induced by the two canonical maps $M_G\to M_G\otimes M_G$.

Invariance of $x$ can be expressed in terms of the elements $x_A$ as follows. Given an inclusion of internal abelian groups $H_1\lhd H_2 \lhd K_2\lhd K_1$, we define a restriction map
\[ \res^{A_1}_{A_2}\colon \pi_{\star}^{A_1}(\MU_{A_1}\otimes \underline{\Phi}^{H_1\lhd K_1} X)^{\inv} \to \pi_{\star}^{A_2}(\MU_{A_2}\otimes \underline{\Phi}^{H_2\lhd K_2} X)^{\inv}\]
as the composite of the ordinary restriction
\[ \pi_{\star}^{A_1}(\MU_{A_1}\otimes \underline{\Phi}^{H_1\lhd K_1} X)^{\inv}\to \pi_{\star}^{K_2/H_1}(\MU_{A_1}\otimes \underline{\Phi}^{H_1\lhd K_2} X)^{\inv}, \]
the geometric fixed point map
\[ \pi_{\star}^{K_2/H_1}(\MU_{A_1}\otimes \underline{\Phi}^{H_1\lhd K_2} X)^{\inv}\to \pi^{A_2}_{\star} ((\underline{\Phi}^{H_2/H_1\lhd K_2/H_1} \MU_{A_1})\otimes (\underline{\Phi}^{H_2\lhd K_2} X))^{\inv} \]
and finally the inverse of the isomorphism
\begin{equation} \label{eq:morita} \pi_{\star}^{A_2}(\MU_{A_2}\otimes \underline{\Phi}^{H_2\lhd K_2} X)^{\inv}\xrightarrow{\cong} \pi^{A_2}_{\star} ((\underline{\Phi}^{H_2/H_1\lhd K_2/H_1} \MU_{A_1})\otimes (\underline{\Phi}^{H_2\lhd K_2} X))^{\inv}.\end{equation}
The latter isomorphism is induced by the inflation Morita equivalence of Hopf algebroids
\[ (q^{K_2/H_1}_{A_2})^*\colon \pi_{\star}^{A_2}\MU_{A_2}\to \underline{\Phi}_{\star}^{H_2/H_1\lhd K_2/H_1} \MU_{A_1}.\]
Under the identification of $\pi_{\star}^{A}\MU_{A}$ with the Lazard ring $L_A$, this Morita equivalence is proved in \cite[Proposition 3.12]{HausmannMeierInvariant}: Given a subgroup $B$ of an abelian compact Lie group $A$, the inflation map
\[ L_{A/B}\to L_A[e_V^{-1}\ |\ V\in A^*,\res^A_B V\neq \epsilon]\]
induces an equivalence on associated stacks. Moreover, flatness of the map $(q^{K_2/H_1}_{A_2})^*$ implies that the $(\pi_{\star}^{A_2}\MU_{A_2},\pi_{\star}^{A_2}(\MU_{A_2}\otimes \MU_{A_2}))$-comodule 
\[ \pi^{A_2}_{\star} ((\underline{\Phi}^{H_2/H_1\lhd K_2/H_1} \MU_{A_1})\otimes (\underline{\Phi}^{H_2\lhd K_2} X)) \] is isomorphic to the pushforward of $\pi_{\star}^{A_2}(\MU_{A_2}\otimes \underline{\Phi}^{H_2\lhd K_2} X)$, hence the induced map on invariant elements \eqref{eq:morita} is an isomorphism, as claimed.

\begin{lemma}\label[lemma]{lem:MG-tensor-square}
For each internal abelian $p$-subquotient $A_i=K_i/H_i$, let $q_i\colon K_i\to A_i$ be the quotient map. For $[g]\in K_1\backslash G/K_2$, let $c_g\colon K_1\cap gK_2g^{-1}\to K_2$ send $h$ to $g^{-1}hg$. There is an equivalence in $\CAlg(\Sp_G)$
\[
 M_G\otimes M_G\simeq
 \prod_{A_1,A_2}\prod_{[g]\in K_1\backslash G/K_2}
 \Coind_{K_1\cap gK_2g^{-1}}^G\bigl(\res^{K_1}_{K_1\cap gK_2g^{-1}} (\psi_{q_1}\MU_{A_1})\otimes c_g^*(\psi_{q_2}\MU_{A_2})\bigr).
\]
Under restriction--coinduction adjunction, the component of $\eta_L$ at $(A_1,A_2,[g])$ is evaluation at $K_1\in G/K_1$ on the $A_1$-factor followed by inclusion into the left tensor factor. The component of $\eta_R$ at $(A_1,A_2,[g])$ is evaluation at $gK_2\in G/K_2$ on the $A_2$-factor followed by inclusion into the right tensor factor.
\end{lemma}
\begin{proof}
Distributing the tensor product over each factor of $M_G$ reduces the calculation to a pair $(A_1,A_2)$. By the double coset formula,
\[
\begin{aligned}
 &\Coind_{K_1}^G(\psi_{q_1}\MU_{A_1})\otimes\Coind_{K_2}^G(\psi_{q_2}\MU_{A_2})\\
 &\qquad\simeq\prod_{[g]\in K_1\backslash G/K_2}
 \Coind_{K_1\cap gK_2g^{-1}}^G
 \bigl(\res^{K_1}_{K_1\cap gK_2g^{-1}}(\psi_{q_1}\MU_{A_1})
 \otimes c_g^*(\psi_{q_2}\MU_{A_2})\bigr).
\end{aligned}
\]
In the factor indexed by $K_1gK_2$, the two coordinate projections evaluate at $K_1$ and $gK_2$, respectively, giving the stated components of $\eta_L$ and $\eta_R$.
\end{proof}

We then have the following:

\begin{prop}\label[proposition]{prop:subquotient-invariance} Let $X$ be a compact $G$-ring spectrum. Then an element $x\in \pi_{\star}^G (M_G\otimes X)$ is invariant if and only if
\begin{enumerate}
    \item $x_A\in \pi_{\star}^A(\MU_A\otimes \underline{\Phi}^{H\lhd K} X)$ is invariant, for all internal abelian groups $A$,
    \item for every $g\in G$ and internal abelian group $A=K/H$, the conjugation map
    \[ \pi_{\star}^A(\MU_{A}\otimes \underline{\Phi}^{H\lhd K} X)\to \pi_{\star}^{A^g}(\MU_{A^g}\otimes \underline{\Phi}^{H^g\lhd K^g} X) \]
    takes $x_A$ to $x_{A^g}$, and
    \item $\res^{A_1}_{A_2}(x_{A_1})=x_{A_2}$ for every inclusion of internal abelian groups $H_1\lhd H_2 \lhd K_2\lhd K_1$.
\end{enumerate}
\end{prop}
\begin{remark} Note that the existence of the restriction homomorphism $\res^{A_1}_{A_2}$ used in Item 3 already requires $x_{A_1}$ to be invariant, i.e., Item 1 to be satisfied.
\end{remark}
\begin{remark}
The conjugation property in particular implies that if $K^g=K,H^g=H$, the element $x_A$ is invariant under the conjugation automorphism of $\pi_{\star}^A (\MU_A\otimes \underline{\Phi}^H X)$, which on the $\MU_A$ part is induced by the automorphism of $A=K/H$ given by conjugation with $g$.
\end{remark}
\begin{proof}Since maps of ring spectra preserve invariant elements, the projections 
\[ M_G\to \Coind_K^G(\psi_q \MU_A) \]
imply that if $x$ is invariant then so is each $x_A$. We can hence from now on assume that each $x_A$ is invariant, and show that $x$ is invariant if and only if Conditions $2$ and $3$ are also satisfied.

Tensor the decomposition of \Cref{lem:MG-tensor-square} with $X$. In the $(A_1,A_2,[g])$-factor, the source map uses the $A_1$-component of $x$ and the target map uses the $A_2$-component conjugated by $g$.
The geometric fixed points of $c^*_g\res^{K_2}_{(K_1)^g\cap K_2}\psi_q \MU_{A_2}$ are concentrated at subgroups $H\subseteq K_1\cap {^gK_2}$ such that ${^gH_2}\subseteq  H$. Similarly, $\res^{K_1}_{K_1\cap {^gK_2}}\psi_q \MU_{A_1}$ is concentrated at subgroups $H$ containing $H_1$. It follows that the factor corresponding to $[g]$ vanishes unless $(H_1,{^gH_2})\subseteq K_1\cap {^g K_2}$, in which case its geometric fixed points are concentrated at subgroups between $(H_1,{^gH_2})$ and $K_1\cap {^gK_2}$.

In summary, the $(A_1,A_2)$-factor of $s(x)$ depends only on $x_{A_1}$, and decomposes into components indexed over double cosets $[g]\in K_1\backslash G / K_2$. The component corresponding to such a pair is trivial unless $H'=(H_1,{^gH_2})\subseteq K_1\cap {^g K_2}$, in which case it is given by the element 
\[ s(\res^{A_1}_{(K_1\cap {^gK_2})/H'}x_{A_1})\in  \pi_{\star}^{(K_1\cap {^g K_2})/H'} (\MU_{(K_1\cap {^g K_2})/H'} \otimes \MU_{(K_1\cap {^g K_2})/H'}\otimes \underline{\Phi}^{H'\lhd (K_1\cap {^gK_2})} X).\]
Similarly, the $(A_1,A_2)$-factor of $t(x)$ depends only on $x_{A_2}$, and decomposes into components indexed over double cosets $[g]\in K_1\backslash G/K_2$. These are again trivial unless $H'=(H_1,{^gH_2})\subseteq K_1\cap {^g K_2}$, in which case they are given by the element 
\[ c_g^*t(\res^{A_2}_{(K_1^g\cap K_2)/(H')^g}x_{A_2})=t(c_g^*\res^{A_2}_{(K_1^g\cap K_2)/(H')^g}x_{A_2}), \]
where $c_g$ equals the conjugation equivalence between the fixed points  $(-)^{(K_1\cap {^g K_2})/H'}$ and $(-)^{(K_1^g\cap K_2)/(H')^g}$ which commutes with source and target maps. The conjugation is necessary to pass between the two double coset decompositions, resulting in the asymmetric formulae.

We are now ready to finish the proof, and first assume that Conditions $2$ and $3$ are also satisfied. We then obtain
\begin{eqnarray*} t(c_g^*\res^{A_2}_{(K_1^g\cap K_2)/(H')^g}x_{A_2}) & = & t(c_g^* x_{(K_1^g\cap K_2)/(H')^g}) \\
& = & t(x_{(K_1\cap {^gK_2})/H'}) \\
& = & s(x_{(K_1\cap {^gK_2})/H'}) \\
& = & s(\res^{A_1}_{(K_1\cap {^gK_2})/H'}x_{A_1}),\end{eqnarray*}
meaning $s(x)$ and $t(x)$ agree componentwise, and hence $x$ is an invariant element.

Conversely, assume that $x$ is invariant. We already know that each $x_A$ is invariant, 
and need to show that Conditions $2$ and $3$ also hold. Let $A=K/H$ be an internal abelian 
group and $g\in G$. Setting $A_1= {^gA}$ and $A_2=A$, our above analysis implies that the 
component of $s(x)$ at the triple $(A_1,A_2,[g])$ is given by $s(x_{^gA})$, while the 
component of $t(x)$ at the same triple is given by $c_g^*(t(x_A))$. Since $x_A$ is 
invariant, we have $t(x_A)=s(x_A)$ and hence $c_g^*(t(x_A))=c_g^*(s(x_A))=s(c_g^* x_A)$. 
By assumption we therefore have $s(x_{{^gA}})=s(c_g^*x_A)$, which implies 
$x_{{^gA}}=c_g^* x_A$ since $s$ has a section. Finally, let 
$H_1\lhd H_2 \lhd K_2\lhd K_1$ with $A_1=K_1/H_1$ and $A_2=K_2/H_2$. Then the 
$(A_1,A_2)$-component of $s(x)$ at the double coset $[1]$ equals 
$s(\res^{A_1}_{A_2}x_{A_1})$, while the $(A_1,A_2)$-component of $t(x)$ at $[1]$ equals 
$t(x_{A_2})$. Multiplying the two $\MU_{A_2}$ factors gives equality of the 
images of $\res^{A_1}_{A_2}x_{A_1}$ and $x_{A_2}$ under \eqref{eq:morita}, so the classes 
agree by injectivity on invariants. This finishes the proof.
\end{proof}

Now let $C$ be a quasi-compact open subset of $\Spac_{\otimes}(Sp_G^{\omega})$. Given an internal abelian $p$-group $A$, let $C_A\subseteq \Spac_{\otimes}(Sp_A^{\omega})$ be the quasi-compact open subset obtained by taking the preimage of $C$ under the spectral map $\Spac_{\otimes}(Sp_A^{\omega})\to \Spac_{\otimes}(Sp_G^{\omega})$ induced by the relative geometric fixed point functor
\[ \underline{\Phi}^{H\lhd K}\colon Sp_G^{\omega}\to Sp_A^{\omega}.\]
Said differently, if $C$ is the support of a compact $G$-spectrum $R$, then $C_A$ is the support of its geometric fixed points $\underline{\Phi}^{H\lhd K}R$. Then we have:
\begin{prop} \label[proposition]{prop:sheafgeneralG} Let $G$ be a finite group and let $C\subseteq\Spac_{\otimes}(\Sp_G^\omega)$ be a quasi-compact open. Then $\OO_\star^\sharp(C)$ is given by the equalizer of $\RU(G)[\frac{1}{p}]$-graded pro-monoids
\[ \OO_\star^\sharp(C)\to \prod_{A}\OO_\star^\sharp(C_A)\rightrightarrows \prod_{G\times \{ A_2\subseteq A_1\}} \OO_\star^\sharp(C_{A_2^g}), \]
where the $(g,A_2\subseteq A_1)$-component of the first arrow is given by the projection to $\OO_\star^\sharp(C_{A_2^g})$, and that of the second arrow is given by the composite
\[ \prod_{A}\OO_\star^\sharp(C_A)\xrightarrow{\pr_{A_1}}\OO_\star^\sharp(C_{A_1}) \xrightarrow{\res^{A_1}_{A_2}} \OO_\star^\sharp(C_{A_2})\xrightarrow{c_g^*} \OO_\star^\sharp(C_{A_2^g}). \]
Moreover, suppose $G$ is abelian and $\delta R=\{R_k\}_k$ represents $C$ as in \Cref{dfn:d-space}. Then
\[
 \OO_\star^\sharp(C)\cong
 \lim_k \left(\pi_\star^G(\MU_G\otimes R_k)^{\inv}\right)^{\sharp}
\]
in $\RU(G)[\frac{1}{p}]$-graded pro-monoids, where the invariants are the equalizer of the two unit maps.
\end{prop}
\begin{proof}
By \Cref{cor:compact-periodicity-higher-homotopy}, the values of $\OO_\star^\sharp$ on $C$ and its pullbacks are discrete in each degree, so it suffices to compute their components. By \Cref{prop:components-MG-descent}, it suffices at each stage to compute the invariant classes after base change to $M_G$. Since $G$ is finite and $p$-perfection commutes with finite limits, \Cref{prop:subquotient-invariance} identifies these with families of $\MU_A$-invariant classes compatible under restriction and conjugation.

For each $A$, \Cref{prop:components-MG-descent} with $M=\MU_A$ identifies the perfected $\MU_A$-invariants with $\OO_\star^\sharp(C_A)$ stage by stage. The two arrows record precisely the restriction and conjugation compatibilities above. For abelian $G$, applying the same descent argument along $\S_G\to\MU_G$ to each $R_k$ and taking the limit in graded pro-monoids gives the last assertion.
\end{proof}

\section{The sheaf of $p$-perfections of invariant elements} \label{sec:invsheaf}

In this section we define another sheaf, denoted $\mathcal{O}^{\inv}_G$, on $\Spac_{\otimes}(\Sp_G^{\omega})$, via $p$-perfections of invariant elements in equivariant Lazard rings. We will later see that 
\begin{enumerate}
    \item  The Hurewicz map induces an isomorphism $\mathcal{O}^{\inv}_G\xrightarrow{\cong} \mathcal{O}_\star^\sharp$, and that
    \item  $\mathcal{O}^{\inv}_G$ can be computed explicitly.
\end{enumerate}
Combining these gives our computation of $\mathcal{O}_\star^\sharp$, the main result of the paper.

\subsection{The abelian $p$-group case}
We start with the case where $G=A$ is an abelian $p$-group. Recall from \cite{HausmannMeierInvariant} that $\MU_A$-homology defines a homeomorphism $\Spec^{\inv}(L_A)\cong \Spec^{\Delta}(Sp_A^{\omega})$ between the Zariski spectrum of invariant prime ideals of the $A$-equivariant Lazard ring $L_A$ and the Balmer spectrum of compact $A$-spectra. Explicitly, the homeomorphism sends an invariant prime ideal $I^A_{B,n}\subseteq L_A$ to the tt-ideal $P^A_{B,n}$ of $A$-spectra whose $B$-geometric fixed points are of type $\geq n+1$. We recall further that $I^A_{B,n}$ is defined as the kernel of the composite
\[ L_A\to L_B\to L_B[e_V^{-1}\ |\ B^*\ni V\neq \epsilon]\to  (L_B[e_V^{-1}\ |\ B^*\ni V\neq \epsilon])/I_n\]
In line with \cite{HausmannMeierInvariant} we will also write $\Phi^BL$ for the ring $L_B[e_V^{-1}\ |\ B^*\ni V\neq \epsilon]$, which is isomorphic to the homotopy ring of the geometric fixed points $\Phi^B \MU_B$. The spectral topology on $\Spec^{\inv}(L_A)$ is determined by the inclusions between the primes, meaning that all unions of closed subsets are again closed (this relies on working $p$-locally, which we do throughout the paper). By \cite[Theorem 5.1]{HausmannMeierInvariant} there is an inclusion $I^A_{B,n}\subseteq I^A_{B',n'}$ if and only if $B'$ is a subgroup of $B$ and $n'\geq n + \rank_p(B/B')$.

Recall that $\Spac_{\otimes}(\Sp_A^\omega)$ is the Hochster dual of $\Spec^{\Delta}(\Sp_A^\omega)$. Its open subsets are the Thomason subsets of $\Spec^{\Delta}(\Sp_A^\omega)$, i.e., unions of closed subsets with quasi-compact open complement \cite[Proposition 8]{HochsterPrimeIdeals}. We now consider the functor
\[ \InvA\colon \{\text{open subsets of $\Spac_{\otimes}(\Sp_A^\omega)$}\}^{\op}\to \text{$\RU(A)$-graded commutative rings} \]
defined via
\[ \InvA(C)=(L_A/(\bigcap_{I^A_{B,m}\in C} I^A_{B,m}))^{\inv}.\]
Here, the intersection $I=\bigcap_{I^A_{B,m}\in C} I^A_{B,m}$ is again an invariant ideal, and hence the structure of a Hopf algebroid descends to $(L_A/I,S_A/(S_A\cdot \eta_L(I)))$. The superscript $(-)^{\inv}$ denotes that we are considering the invariant elements of this Hopf algebroid, i.e., the subring of those $x\in L_A/I$ satisfying $\eta_L(x)=\eta_R(x)$. Given an inclusion $C_1\subseteq C_2$, we obtain an induced map $\InvA(C_2)\to \InvA(C_1)$ via the effect of the quotient map $L_A/I_2\to L_A/I_1$ on invariant elements.
\begin{remark} \label[remark]{rem:invHopf} For later reference we note that the construction of $\Inv(-)$ makes sense for all Hopf algebroids, and is functorial in morphisms of such. 
\end{remark}
\begin{remark}
While \cite{HausmannMeierInvariant} consider the Lazard rings $L_A$ as $\Z$-graded, we will need to work with an $\RU(A)$-graded version, corresponding to $\RU(A)$-graded self maps of compact $A$-spectra. The quickest way to obtain this extended grading is to make use of the equivariant Quillen theorem \cite{Hausmann} and set
\[ (L_A)_V=\pi^A_V \MU_A,\]
and similarly for the cooperations:
\[ (S_A)_V=\pi^A_V (\MU_A\otimes \MU_A).\]
Since $\MU_A$ is complex stable there are unit Thom classes in degrees $(L_A)_{V-\C^{\dim(V)}}$, which allow to reduce many statements to integer degrees. In particular, the list of invariant prime ideals for the extended grading is the same as for the $\Z$-grading discussed above. However, the Thom classes are not invariant elements, which implies that $(\InvA(C))_V$ and $(\InvA(C))_{\C^{\dim V}}$ are typically not isomorphic.
\end{remark}

We then define
\[ \mathcal{O}^{\inv}_A(C)\coloneqq (\InvA(C))^{\sharp}.\]
We now show that the $p$-perfections $\mathcal{O}^{\inv}_A(C)$ are better behaved than $\InvA(C)$ in two ways:
\begin{enumerate}
    \item They encode the information about invariant elements in all quotients of $L_A$ by invariant ideals, not only those that can be written as intersections of invariant prime ideals, and
    \item they form a sheaf.
\end{enumerate}
We start with the first point:

\begin{lemma} \label[lemma]{lem:perfsupport} Let $I$ be a homogeneous invariant ideal of $L_A$. Then $((L_A/I)^{\inv})^{\sharp}$ only depends on the support of $L_A/I$ in $\Spec^{\inv}(L_A)$. In other words, the map
\[ ((L_A/I)^{\inv})^{\sharp} \to ((L_A/(\bigcap_{I\subseteq I^A_{B,m}} I^A_{B,m}))^{\inv})^{\sharp}\]
is an isomorphism.
\end{lemma}
\begin{proof}
Let $J=\bigcap_{I\subseteq I^A_{B,m}} I^A_{B,m}$. We first argue that $J/I$ is $p$-power torsion. Recall that the map $L_A\otimes \Q\xrightarrow{\prod \Phi^B} \prod_{B\subseteq A} (\Phi^BL\otimes \Q)$ is an isomorphism of Hopf algebroids, see \cite[Section 8]{GreenleesFGL}. Moreover, the only homogeneous invariant ideals of each factor $\Phi^BL\otimes \Q$ are the $0$-ideal and $\Phi^BL\otimes \Q$ itself, which follows from the fact that any two $B$-equivariant formal group laws over a $\Q$-algebra sending all Euler classes to units are strictly isomorphic. Therefore every invariant ideal in $L_A\otimes \Q$ is uniquely determined by its support. This implies $(J/I)\otimes \Q=0$, yielding the claim.

Next we show that the comparison map is injective, i.e., that if $x,y\in (L_A/I)^{\inv}$ are equal modulo $J$, we have $x^{p^k}=y^{p^k}$ for sufficiently large $k$. We start by proving that some power of every invariant element in $J/I$ is trivial. In fact, we show that some power of \emph{any}  element $x\in J/I$, not necessarily invariant, is trivial. Let $x\in L_A/I$ be a non-nilpotent  element. Then the localization $(L_A/I)[x^{-1}]$ is non-trivial and allows a map $(L_A/I)[x^{-1}]\to k$ to a field $k$. The composite $L_A\to L_A/I\to (L_A/I)[x^{-1}]\to k$ represents a point in the space $|\mathcal{M}_{FG}^A|$, which by \cite[Thm. 4.7]{HausmannMeierInvariant} corresponds to an invariant prime ideal $\mathfrak{p}\in \Spec^{\inv}(L_A)$ in the sense that there exists a field extension $k\to k'$ so that the $A$-equivariant formal group law $F_1\colon L_A\to k\to k'$ is isomorphic to another one $F_2$ with kernel equal to $\mathfrak{p}$. Since $I$ is an invariant homogeneous ideal, it follows that the classifying map for $F_2$ also factors through $L_A/I$. Hence we conclude that $I$ is contained in $\mathfrak{p}$. By the same invariance argument, $\mathfrak{p}$ is contained in the kernel of $F_1$. Hence $x$ cannot be an element of $\mathfrak{p}/I$, and therefore not of $J/I$. This proves that some power of every invariant element in $J/I$ is trivial. More generally, if $x,y\in (L_A/I)^{\inv}$ agree modulo $J$, we hence know that their difference $x-y$ is nilpotent and also $p$-power torsion as shown above. Hence we have 
\[ x^{p^k}=(y+(x-y))^{p^k}=y^{p^k} \]
for sufficiently large $k$, as all terms ${p^k\choose i}y^{p^k-i}(x-y)^i$ with $i>0$ eventually become trivial, proving injectivity.

For surjectivity, we have to show that if $y\in L_A/I$ is invariant modulo $J$, then some power of $y$ is invariant in $L_A/I$. By assumption, the difference $\eta_L(y)-\eta_R(y)\in S_A/(\eta_L(I)\cdot S_A)$, with $S_A$ being the cooperations, lies in the ideal $\eta_L(J)\cdot S_A/\eta_L(I)\cdot S_A$. Hence there exist elements $j_1,\dots,j_k\in J/I$ and $s_1,\dots,s_k\in S_A/(\eta_L(I)\cdot S_A)$ such that $\eta_L(y)-\eta_R(y)=\sum \eta_L(j_i)s_i$. By the first part we know that each $j_i$ is nilpotent. It follows that $\eta_L(y)-\eta_R(y)$ is also nilpotent. Combined with $J/I$ being $p$-power torsion, we conclude in the same way as above that
\[ \eta_L(y)^{p^k}=((\eta_L(y)-\eta_R(y))+\eta_R(y))^{p^k} =\eta_R(y)^{p^k}\]
for sufficiently large $k$, and hence $y^{p^k}$ is invariant, as desired.
\end{proof}
\begin{example} The statement of \Cref{lem:perfsupport} is not true before passing to $p$-perfections. For example when $A=C_p$ and $I=(p)$, the element $[C_p/e]\in L_{C_p}/(p)$ is non-trivial, invariant and nilpotent, since $[C_p/e]\cdot [C_p/e]=p[C_p/e]$, which vanishes in $L_{C_p}/(p)$. On the other hand, the values $\Inv_A(C)$ are always reduced, since by definition they embed into the product over all quotients $L_A/\mathfrak{p}$ with $\mathfrak{p}\in C$, and these are integral domains.
\end{example}

\begin{lemma} \label[lemma]{lem:perfpsheaf} The functor $\mathcal{O}^{\inv}_A$ is a sheaf.
\end{lemma}
\begin{proof} Let $C_1,C_2$ be basic closed subsets of $\Spec^{\inv}(L_A)$, with corresponding invariant ideals $I_j=\bigcap_{I^A_{B,m}\in C_j} I^A_{B,m}$, for $j=1,2$. The short exact sequence of invariant ideals
\[ 0\to I_1\cap I_2\to I_1\oplus I_2\to I_1+I_2\to 0 \]
induces a pullback square of rings 
\[ \xymatrix{  L_A/(I_1\cap I_2) \ar[r] \ar[d] & L_A/I_1 \ar[d] \\
                L_A/I_2 \ar[r] & L_A/(I_1+ I_2).}\]
Moreover, this is part of a pullback square of Hopf algebroids, which follows from considering the analogous construction on the level of cooperations. Hence an element of $L_A/(I_1\cap I_2)$ is invariant if and only if its images in $L_A/I_1$ and $L_A/I_2$ are invariant, and therefore the square remains a pullback after passing to invariant elements.

Moreover, since filtered colimits commute with finite limits, we obtain a pullback square
\[ \xymatrix{  \mathcal{O}^{\inv}_A(C_1\cup C_2)=((L_A/(I_1\cap I_2))^{\inv})^{\sharp} \ar[r] \ar[d] & ((L_A/I_1)^{\inv})^{\sharp}=\mathcal{O}^{\inv}_A(C_1) \ar[d] \\
                \mathcal{O}^{\inv}_A(C_2)=((L_A/I_2)^{\inv})^{\sharp} \ar[r] & ((L_A/(I_1+ I_2))^{\inv})^{\sharp}=\mathcal{O}^{\inv}_A(C_1\cap C_2).}\]
The identification in the bottom right corner is a consequence of \Cref{lem:perfsupport}, using that the support of $L_A/(I_1+I_2)$ equals the intersection $C_1\cap C_2$. This finishes the proof.
\end{proof}

Later in the computation it will be convenient to consider the sheafification 
\[ \InvA\to \oInvA \]
of $\InvA$ directly, before passing to $p$-perfections. For this we note that $\Perfp(\oInvA)$ again forms a sheaf, since pullbacks commute with filtered colimits. Moreover, the induced map
\[ \mathcal{O}^{\inv}_A\to \Perfp(\oInvA)\]
is an isomorphism, since it is an isomorphism on irreducible subsets.

\subsection{The case of a general finite group}
For a general finite group $G$ we currently do not have a theory of $G$-equivariant formal groups and hence no $G$-equivariant Lazard ring $L_G$. Relatedly, our understanding of the coefficients of $\MU_G$ is insufficient to compute invariant elements in its quotients. Instead we follow \Cref{prop:sheafgeneralG} and define $\mathcal{O}^{\inv}_G$ via abelian subquotients.

Let $C$ be an open subset of $\Spac_{\otimes}(\Sp_G^{\omega})$, equivalently a Thomason subset of $\Spec^{\Delta}(\Sp_G^{\omega})$. For an abelian subquotient $A=K/H$, let $C_A$ be the inverse image of $C$ under the map
\[ \Spac_{\otimes}(\Sp_A^{\omega})\to \Spac_{\otimes}(\Sp_G^{\omega}) \]
induced by the geometric fixed point functor $\underline{\Phi}^{H \lhd K}$. Thus $C_A$ is open and corresponds to a Thomason subset of $\Spec^{\inv}(L_A)$.

Given an inclusion of abelian subquotients $H_1\lhd H_2 \lhd K_2\lhd K_1$ we obtain a restriction map
\[ \res^{A_1}_{A_2}\colon \Inv_{A_1}(C_{A_1})\to \Inv_{A_2}(C_{A_2})\]
defined similarly as in \Cref{sec:sheaf_abelian}. It arises by applying the invariant element construction $\Inv(-)$ (see \Cref{rem:invHopf}) to the composite of maps of Hopf algebroids
\[ L_{A_1}\to L_{K_2/H_1}\to L_{K_2/H_1}[e_V^{-1}\ |\  V\in (K_2/H_1)^*,\  \res^{K_2/H_1}_{H_2/H_1}V\neq \epsilon] \xleftarrow{\simeq} L_{A_2}.\]
The last map in the composite is the inflation Morita equivalence from \cite[Proposition 3.12]{HausmannMeierInvariant} which induces an isomorphism on $\Inv(-)$ and hence can be applied backwards to obtain our desired restriction map $\res^{A_1}_{A_2}$.

Similarly, for every $g\in G$ there is a conjugation map
\[ c_g\colon \Inv_A(C_A)\to \Inv_{A^g}(C_{A^g})\]
induced by the functoriality of equivariant Lazard rings in group homomorphisms and the functoriality of $\Inv(-)$. Inspired by \Cref{prop:sheafgeneralG}, 
we then define:

\begin{definition} \label[definition]{def:sheavesGeneralG} Let $G$ be a finite group and $C$ an open subset of $\Spac_{\otimes}(\Sp_G^{\omega})$. We define $\Inv_G(C)$, $\overline{\Inv_G}(C)$ and $\mathcal{O}^{\inv}_G(C)$ as the equalizers
\[ \Inv_G(C)\to \prod_{A}\InvA(C_A)\rightrightarrows \prod_{G\times \{ A_2\subseteq A_1\}} \Inv_{A^g_2}(C_{A_2^g}). \]
\[ \overline{\Inv_G}(C)\to \prod_{A}\oInvA(C_A)\rightrightarrows \prod_{G\times \{ A_2\subseteq A_1\}} \overline{\Inv_{A^g_2}}(C_{A_2^g}). \]
\[ \mathcal{O}_G^{\inv}(C)\to \prod_{A}\mathcal{O}^{\inv}_A(C_A)\rightrightarrows \prod_{G\times \{ A_2\subseteq A_1\}} \mathcal{O}^{\inv}_{A^g_2}(C_{A_2^g}). \]
\end{definition}
Here, the first products are indexed over all abelian $p$-subquotients, and the second products are indexed over pairs of an element of $G$ and an inclusion of abelian $p$-subquotients, in the sense discussed previously. We note that when $G=A$ is an abelian $p$-group this agrees with our previous definition, since in that case the poset of internal abelian $p$-groups has a terminal object, and all conjugation maps act as the identity.

\subsubsection{The topology on $\Spec^{\inv}(L_A)$} \label{sec:topology}

Let $A$ be an abelian $p$-group. We make a few comments on the topology on $\Spec^{\inv}(L_A)$ and how to describe the process of sheafification. Since every basic closed subset is the union of irreducible closed subsets, it follows that any sheaf $F$ is completely determined by its restriction to irreducible closed subsets (i.e., the closures of points), in the following way: Let $C$ be a basic closed subset, and let $\Sub_C(A)$ denote the subset of those $B\subseteq A$ such that $I^A_{B,n}\in C$ for some $n$. We note that $\Sub_C(A)$ is closed under subgroups. Given $B\in \Sub_C(A)$, let $c(B)$ denote the smallest number $n$ such that $I^A_{B,n}\in C$. Then
\[ C=\bigcup_{B\in \Sub_C(A)}\overline{I^A_{B,c(B)}}.\]
By \cite[Theorem 5.1]{HausmannMeierInvariant} we have $I^A_{B',n'}\in\overline{I^A_{B,c(B)}}$ if and only if $B'$ is a subgroup of $B$ and $n'\geq c(B)+\rank_p(B/B')$. In particular, the function $c$ satisfies
\[ c(B')\leq c(B)+ \rank_p(B/B')\]
for every inclusion $B'\subseteq B\in \Sub_C(A)$.

From now on we write $C(A,B,n)=\overline{I^A_{B,n}}$ for the closure of a point. Then, an element $x\in F(C)$ consists of a tuple of elements $x(B)\in F(C(A,B,c(B)))$, for all $B\in \Sub_C(A)$, such that for every pair of subgroups $B,B'$ we have
\[ \res^{C(A,B,c(B))}_{C(A,B'',m)}x(B) = \res^{C(A,B',c(B'))}_{C(A,B'',m)} x(B'),\]
for every subgroup $B''\subseteq B\cap B'$ and $m=\max(c(B)+\rank_p(B/B''),c(B')+\rank_p(B'/B''))$. In fact, since for any such $B''$ the restrictions of both $x(B)$ and $x(B')$ to $F(C(A,B'',m))$ must also agree with the restriction of $x(B'')$ , and by closedness of $C$ we must have $m\geq c(B'')$, we can restrict to the special case where $B'$ is a subgroup of $B$ and hence $B'\cap B=B'$. Hence it suffices to check that for every inclusion $B'\subseteq B$ we have
\[ \res^{C(A,B,c(B))}_{C(A,B',c(B)+\rank_p(B/B'))}x(B) = \res^{C(A,B',c(B'))}_{C(A,B',c(B)+\rank_p(B/B'))} x(B').\]
We can simplify one step further: It is enough to require that
\[ \res^{C(A,B,c(B))}_{C(A,B',c(B)+1)}x(B) = \res^{C(A,B',c(B'))}_{C(A,B',c(B)+1)} x(B'),\]
for all proper inclusions $B'\subseteq B$ with cyclic quotient, i.e., $\rank_p(B/B')=1$. This follows from filtering a general inclusion by a chain of inclusions of length the rank of the quotient, with each subquotient cyclic.

In summary we obtain:
\begin{cor} \label[corollary]{cor:sheafviasubgroups} Let $A$ be an abelian $p$-group, and $F$ a sheaf on the basic closed subsets of $\Spec^{\Delta}(Sp_A^{\omega})\cong \Spec^{\inv}(L_A)$. Let $C$ be such a basic closed subset. Then an element $x\in F(C)$ consists of a tuple of elements $x(B)\in F(C(A,B,c(B)))$, for all $B\in \Sub_C(A)$, such that for every proper inclusion $B'\subseteq B$  with $B/B'$ cyclic, we have
\[ \res^{C(A,B,c(B))}_{C(A,B',c(B)+1)}x(B) = \res^{C(A,B',c(B'))}_{C(A,B',c(B)+1)} x(B').\]
In other words, there is an equalizer diagram of the form
\[ F(C)\to \prod_{B\in \Sub_C(A)} F(C(A,B,c(B))) \rightrightarrows  \prod_{B'\subseteq B\in \Sub_C(A), \rank_p(B/B')\leq 1} F(C(A,B',c(B)+1)).\]
\end{cor}

Applied to $F=\oInvA$ we obtain the following description of $\oInvA(C)$. This uses that $\InvA$ and $\oInvA$ agree on irreducibles, and that $\InvA(C(A,B,c(B)))=(L_A/I^A_{B,c(B)})^{\inv}$ since all elements of $C(A,B,c(B))$ contain $I^A_{B,c(B)}$, by definition.

\begin{cor}\label[corollary]{cor:equalizerabelian} Let $A$ be an abelian $p$-group, $C$ a Thomason subset of $\Spec^{\inv}(L_A)$ and $V\in \RU(A)$. Then there is an equalizer diagram
\[ \oInvA(C)_V\to \prod_{B\in \Sub_C(A)} (L_A/I^A_{B,c(B)})_V^{\inv} \rightrightarrows  \prod_{B'\subseteq B\in \Sub_C(A), \rank_p(B/B')\leq 1} (L_A/I^A_{B',c(B)+1})_V^{\inv} .\]
\end{cor}
For a general finite group $G$, we can combine the equalizer diagrams of \Cref{def:sheavesGeneralG} and \Cref{cor:sheafviasubgroups} to obtain a single equalizer diagram. For a basic closed subset $C$ of $\Spec^{\Delta}(Sp_G^{\omega})$ we again define $\Sub_C(G)\subseteq \Sub(G)$ to be the collection of subgroups $H$ such that $P^G_{H,n}\in C$ for some $n$, and obtain a height function $c$ on $\Sub_C(G)$ by setting $c(H)$ to be the minimal such $n$. We note that given $V\in \RU(G)$ and an abelian subquotient $A=K/H$, the $H$-fixed points $V^H$ form an element of $\RU(A)$. 

\begin{cor}\label[corollary]{cor:equalizergeneralG} For every finite group $G$, basic closed subset $C\subseteq \Spec^{\Delta}(Sp_G^{\omega})$ with height function $c$, and $V\in \RU(G)$, there is an equalizer diagram:
\[ \overline{\Inv_G}(C)_V\to \prod_{\substack{A=K/H \\ K\in \Sub_C(G)}}(L_A/I^A_{A,c(K)})^{\inv}_{V^H}\rightrightarrows \prod_{G\times \{\substack{H\lhd H'\lhd K'\lhd K \\ K/K' \text{cyclic}}\}} (L_{(K'/H')^g}/I^{(K'/H')^g}_{(K'/H')^g,c(K)+\epsilon_{K,K'}})^{\inv}_{V^{(H')^g}}, \]
where $\epsilon_{K,K'}=0$ if $K=K'$ and $\epsilon_{K,K'}=1$ otherwise. The first product runs over all internal abelian $p$-subgroups with $K\in \Sub_C(G)$, the second over all pairs of elements of $G$ and internal inclusions of such. We note that if $K$ lies in $\Sub_C(G)$, then so does every normal subgroup of $K$ with quotient a $p$-group.
\end{cor}

\begin{proof} By \Cref{def:sheavesGeneralG}, an element $x\in \overline{\Inv_G}(C)_V$ corresponds to a collection of elements $x_A\in \oInvA(C_A)_{V^H}$ for every internal abelian group $A=K/H$, compatible under subquotients and conjugation. \Cref{cor:equalizerabelian} shows that the elements $x_A$ in turn are determined by elements 
\[x_A(K'/H)\in (L_{K/H}/I^{K/H}_{(K'/H),c(K')})^{\inv}_{V^H}\cong (L_{K'/H}/I^{K'/H}_{(K'/H),c(K')})^{\inv}_{V^H} , \]
for every subgroup $H\leq K'\leq K$, and that these need to be compatible under restriction to subgroups $H\leq K''\leq K'\leq K$ with $K'/K''$ cyclic. The compatibility of the $x_A$ under passage to sub-internal abelian groups is then equivalent to the condition that $x_{A_1}(K/H_1)$ restricts to $x_{A_2}(K/H_2)$ for any subgroup $H_1\lhd H_2\lhd K\lhd K_2\lhd K_1$ (again writing $A_1=K_1/H_1$ and $A_2=K_2/H_2$). In particular we must have $x_A(K'/H)=x_{K'/H}(K'/H)$ for any subgroup $K'/H$ of $A=K/H$. This shows that $x$ is determined by the collection of elements $x_A(A)\in (L_{A}/I^{A}_{A,c(K)})^{\inv}_{V^H}$ for all internal abelian $p$-groups $A=K/H$, and that this collection must be compatible under restriction to sub-internal abelian groups with cyclic upper quotient and conjugation. This is the data expressed in the equalizer.
\end{proof}
Since $p$-perfections commute with finite limits, there exists an analogous equalizer diagram for the sheaf $\mathcal{O}^{\inv}_G$.

\subsection{The comparison map $\mathcal{O}^{\inv}_G\to \mathcal{O}_\star^\sharp$} \label{sec:hurewicz}

Let $A$ be an abelian $p$-group, and let $R$ be an $E_1$-ring in $Sp_A^\omega$. We consider the Hurewicz map
\[ L_A \cong \pi_{\star}^A \MU_A\to \pi_{\star}^A(\MU_A\otimes R)\]
with kernel $I\subseteq L_A$. The Hurewicz map is a map of $(L_A,S_A)$-comodules, since it is induced by a map of $A$-spectra. In particular, $I$ is an invariant ideal.

\begin{lemma} The Zariski support of $L_A/I$ agrees with the Balmer support of $R$, under the identification
\[ \Spec^{\inv}(L_A)\cong \Spec^{\Delta}(Sp_A^{\omega}).\]
\end{lemma}
\begin{proof} Since $\pi_{\star}^A(\MU_A\otimes R)$ is an $L_A$-algebra, its support is given by all invariant prime ideals containing the annihilator of $1$. Hence the support of $L_A/I$ agrees with that of $\pi_{\star}^A(\MU_A\otimes R)$, and it suffices to show that it corresponds to the Balmer support of $R$. An analog of this statement for all $X\in Sp_A^\omega$ was shown in \cite[Prop. 8.4]{HausmannMeierInvariant}, where the support of $\pi_{\star}^B(\MU_B\otimes \res^A_B X)$, viewed as an $L_A$-module via the restriction map $L_A\to L_B$, was taken into account for all subgroups $B$ of $A$. More precisely:
\begin{enumerate}
    \item An ideal $I^A_{B,n}$ lies in the support of $\pi_{\star}^B(\MU_B\otimes \res^A_B X)$ if and only if $\Phi^B X$ is of type $< n+1$. The latter is equivalent to $P^A_{B,n}$ (i.e., the element of $\Spec^{\Delta}(Sp_A^{\omega})$ corresponding to $I^A_{B,n}$), being in the Balmer support of $X$.
    \item If $I^A_{B,n}$ lies in the support of $\pi_{\star}^A(\MU_A\otimes X)$, then it also lies in the support of $\pi_{\star}^B(\MU_B\otimes \res^A_B X)$.
\end{enumerate}
For $E_1$-rings $R$, the opposite of 2 is also true: The support of $\pi_{\star}^B(\MU_B\otimes \res^A_B R)$, viewed as an $L_A$-module, is contained in the support of $\pi_{\star}^A(\MU_A\otimes R)$ since restriction is a ring map. This finishes the proof.
\end{proof}

Now we let $C$ be a basic closed subset of $\Spec^{\inv}(L_A)$, and let $R$ be a compact $E_2$-ring whose support equals $C$. Write $I_R$ for the kernel of the Hurewicz map $L_A\to \pi_{\star}^A(\MU_A\otimes R)$. Taking invariant elements and forming the pro-object over all such $R$, we obtain the comparison Hurewicz map
\[
 h\colon \mathcal{O}^{\inv}_A(C)
 \cong \bigl\{((L_A/I_R)^{\inv})^{\sharp}\bigr\}_R
 \to \bigl\{(\pi_{\star}^A(\MU_A\otimes R)^{\inv})^{\sharp}\bigr\}_R
 \cong \mathcal{O}_\star^\sharp(C).
\]
The first isomorphism follows from \Cref{lem:perfsupport} at each stage, and the second from the abelian case of \Cref{prop:sheafgeneralG}. By \Cref{cor:compact-periodicity-higher-homotopy}, $\mathcal{O}_\star^\sharp(C)$ is discrete in each degree, so the comparison on components gives a map to $\mathcal{O}_\star^\sharp(C)$ itself. A straightforward check shows that $h$ is compatible with restrictions to basic closed subsets, hence it forms a map of sheaves. By using the equalizer diagrams from \Cref{prop:sheafgeneralG} and \Cref{def:sheavesGeneralG} and the fact that $h$ is compatible under conjugation and passing to subquotients, we can extend the definition of $h$ to all finite groups $G$, yielding a map
\[ h\colon\mathcal{O}^{\inv}_G\to \mathcal{O}_\star^\sharp. \]
 In \Cref{sec:iso} we will show that $h$ is an isomorphism on every basic closed subset $C$ of $\Spec^{\Delta}(Sp^{\omega}_G)$. We note that injectivity of $h(C)$ follows from the injectivity of the map 
 \[ L_A/I_R\to \pi_{\star}^A(\MU_A\otimes R) \]
 above and the exactness of filtered colimits. Surjectivity is trickier to see. The main issue is that we do not know whether $\pi_{\star}^A(\MU_A\otimes R)$ is finitely generated over $L_A$, which would allow us to use thick subcategory arguments in coherent sheaves over $\mathcal{M}_{FG}^A$, similarly to the periodicity sheaf on $\Spac_{\otimes}(Sp_A^\omega)$. Instead we first discuss the case where $I_R$ is irreducible, and then apply the sheaf property on both sides to obtain the statement for general $A$.

\section{Invariant elements in quotients by invariant prime ideals} \label{sec:invariant}

The goal of this subsection is to compute invariant elements in quotients of the form $L_A/I^A_{B,n}$, where $I^A_{B,n}$ is an invariant prime ideal. This computation forms the basis both for the proof that $\mathcal{O}^{\inv}_G\to \mathcal{O}_\star^\sharp$ is an isomorphism, as well as our explicit computation of these sheaves.

\subsection{Invariant elements of $L_A/I_{A,n}$}
We start with the case $B=A$, and abbreviate $I^A_{A,n}$ to $I_{A,n}$. By the definition of $I_{A,n}$ as the kernel of the composition of the geometric fixed point map $L_A\to \Phi^A L$ with reduction mod $I_n$, the map of $\RU(A)$-graded Hopf algebroids
\[ L_A/I_{A,n}\to \Phi^AL/I_n\]
is injective. Similarly, the analogous map on cooperations is injective. It follows that the subring of invariant elements of $L_A/I_{A,n}$ consists precisely of the preimage of the subring of invariant elements of $\Phi^AL/I_n$, which by Landweber's theorem is given by the ring $\Z_{(p)}[a_V^{\pm 1}]$ if $n=0$, and $\F_p[v_n,a_V^{\pm 1}]$ if $n>0$. In both cases, $V$ ranges through all non-trivial characters of $A$. Our task is hence to understand which elements of $(\Phi^AL/I_n)^{\inv}$ lift to elements of $L_A/I_{A,n}$.

We begin by constructing various elements in $(L_A/I_{A,n})^{\inv}$, all derived from the classes $\mv_n$ from \cite[Def. 5.21]{HausmannMeierInvariant}, the definition and properties of which we now recall. Let $\T$ denote the circle group, and $\tau$ the tautological $\T$-character, and let $n\in \N$. We recall that the element
\[ \mv_n \in (L_{C_p^n\times \T}/I_{C_p^n\times \T,0})_{(\rho_{C_p^n}\otimes \tau)-\tau^p} \]
is defined as the unique element satisfying
\[ \mv_n \cdot \prod_{V\in (C_p^n)^*} a_{V\otimes \tau}= a_{\tau^p}.\]
Note that this differs from \cite{HausmannMeierInvariant} by a ($\RU(C_p^n\times \T)$-graded) unit since we use the pre-Euler classes $a_V$ instead of the Euler classes $e_V$.
Since the pre-Euler classes are all invariant elements and the ring of cooperations 
\[ \pi_{\star}^{C_p^n\times \T}(\MU_{C_p^n\times \T}\wedge \MU_{C_p^n\times \T})/I_{C_p^n\times \T,0} \]
 is an integral domain, it follows that $\mv_n$ is also invariant. Moreover, for every $k=0,\dots,n$, the composite
\[  (L_{C_p^n\times \T}/I_{C_p^n\times \T,0})_{(\rho_{C_p^n}\otimes \tau)-\tau^p} \xrightarrow{\res^{C_p^n\times \T}_{C_p^k}} (L_{C_p^k}/I_{C_p^k,n-k})_{p^{n-k}\rho_{C_p^k}-\C} \to (\Phi^{C_p^k}L/I_{n-k})_{p^{n-k}\rho_{C_p^k}-\C} \]
takes $\mv_n$ to the element
\begin{equation} \label{eq:geom_vn} a_{\overline{\rho}_{C_p^k}}^{-p^{n-k}}\cdot v_{n-k}.\end{equation}
Here, $C_p^k$ is viewed as a subgroup of $C_p^n\times \T$ via the first $k$ coordinates. We also used that there is an inclusion
\[ I^{C_p^n\times \T}_{C_p^n\times \T,0}\subseteq I^{C_p^n\times \T}_{C_p^k,n-k}, \]
since the $p$-rank of $\pi_0(C_p^n\times \T/C_p^k)$ is $n-k$. By the definition of these ideals this is equivalent to the restriction map taking $I^{C_p^n\times \T}_{C_p^n\times \T,0}$ to $I^{C_p^k}_{C_p^k,n-k}$ and hence factoring through the quotients claimed above.

We use this to define elements $z_{A,n}, \alpha_{V,n}\in (L_A/I_{A,n})^{\inv}$, for every abelian $p$-group $A$, as follows:

\begin{definition} We set
\[ z_{A,n}= j^*\mv_{\rank_p(A)+n}\in (L_A/I_{A,n})_{q^*(p^n\rho_{A_p})-\C}^{\inv},\]
for
\[ j\colon A\xrightarrow{q} A_p\xrightarrow{i} C_p^{\rank_p(A)+n}\times \T\]
the composite of the projection to the maximal elementary abelian $p$-quotient $q\colon A\to A_p$ and an inclusion $i\colon A_p\to C_p^{\rank_p(A)+n}\times \T$ avoiding the last factor $\T$.
\end{definition}
The corank of the image of $j$ equals $n$, therefore the restriction map $j^*$ takes $I_{C_p^{\rank_p(A)+n}\times \T,0}$ into $I_{A,n}$ and the class $z_{A,n}$ is well-defined in $L_A/I_{A,n}$ (see \cite[Sec. 5]{HausmannMeierInvariant}). Moreover, $z_{A,n}$ is independent of the choice of embedding $A_p\to C_p^{\rank_p(A)+n}\times \T$ avoiding $\T$, since $\mv_{\rank_p(A)+n}$ is invariant under automorphisms of $C_p^{\rank_p(A)+n}$. 

Finally, the above discussion shows that
\[ z_{A,n}\cdot  (a_{q^*\overline{\rho}_{A_p}})^{p^n}=v_n.\]
In particular, $z_{A,n}$ is an element of $I_{A,n+1}/I_{A,n}$.

\begin{definition} For $V\in A^*-\{\epsilon\}$ we define 
\[ \alpha_{V,n}\in (L_A/I^A_{A,n})^{\inv} \]
as the unique element satisfying
\[ \alpha_{V,n}\cdot \prod_{W\in A^*, W^p=V} a_W^{p^n} =a_V \in L_A/I_{A,n}.\]
In other words, $\alpha_{V,n}$ is defined to be $a_V$ if $V$ is not a $p$th power, and otherwise it is the pullback of $\mv_{\rank_p(A)+n}\in L_{A_p\times C_p^n\times \T}/I_{A_p\times C_p^n\times \T,0}$ along the homomorphism
\[ A\xrightarrow{(q,1,W)} A_p \times C_p^n\times \T,\]
for some character $W$ with $W^p=V$. We note that the characterizing equation above shows that $\alpha_{V,n}$ does not depend on the choice of such a $W$. Moreover, since the corank of the image of $(q,1,W)$ in $A_p\times C_p^n\times \T$ is $n$, the element $\alpha_{V,n}$ indeed makes sense in $L_A/I^A_{A,n}$. 
\begin{remark} The pullback of $\mv_{\rank_p(A)+n}$ along $(q,1,\epsilon)$ yields the class $z_{A,n}$ defined above. Hence, in this sense $z_{A,n}$ could also be viewed as the element $\alpha_{\epsilon,n}$. Since $z_{A,n}$ plays a special role as a refinement of a unit multiple of $v_n$ under the geometric fixed point map, we have decided to distinguish it from the other $\alpha_{V,n}$ and use a separate name. On the other hand, the perspective as $\alpha_{\epsilon,n}$ is useful for determining the effect of restriction maps in later sections. 
\end{remark}
We note:

\begin{lemma} \label[lemma]{lem:alphaVn} The element $\alpha_{V,n}$ maps to $0$ under the restriction map
\[ \res^A_{\ker(V)}\colon L_A/I_{A,n}\to L_{\ker(V)}/I_{\ker(V),n+1}. \]
\end{lemma}
\begin{proof}We have
\[ \res^A_{\ker(V)}(\alpha_{V,n})\cdot \prod_{W\in A^*, W^p=V} \res^A_{\ker(V)}(a_W)^{p^n} =\res^A_{\ker(V)}(a_V)=0.\]
Each $W$ with $W^p=V$ restricts non-trivially to $\ker(V)^*$, and hence the corresponding Euler class $a_W$ restricts non-trivially to the integral domain $L_{\ker(V)}/I_{\ker(V),n+1}$ (since its geometric fixed points are non-trivial). It follows that $\res^A_{\ker(V)}(\alpha_{V,n})=0$, as claimed.
\end{proof}
Finally, we extend this construction multiplicatively to define $\alpha_{V,n}$ for any complex $A$-representation~$V$ with trivial $A$-fixed points.
\end{definition}

We need one additional family of invariant elements: If $V,V'\in A^*$ span the same subgroup, i.e., $V'=V^i$ for some $i$ coprime to $p$, there exists an invariant unit $a_{V'}/a_V\in L_A/I_{A,n}$ satisfying $a_V\cdot (a_{V'}/a_V)=a_{V'}$. This follows from the fact that $a_{V'}$ and $a_V$ both generate the kernel of the restriction map $L_A\to L_{\ker(V)}=L_{\ker(V')}$ and are hence multiples of one another inside $L_A$. This implies that they differ by a unit in the integral domain $L_A/I^A_{A,n}$. By combining these we obtain units of the form 
\[ \alpha_{V',n}/\alpha_{V,n}\in (L_A/I_{A,n})^{\inv} \]
satisfying $\alpha_{V,n}\cdot (\alpha_{V',n}/\alpha_{V,n})=\alpha_{V',n}$.

We now show that these classes generate the ring of invariant elements:
\begin{prop} \label[proposition]{prop:invgeneral} Let $A$ be an abelian $p$-group. Then the subring of invariant elements of $L_A/I_{A,n}$ is given by
\[ \Z_{(p)}[z_{A,0},\alpha_{V,n},\alpha_{V',n}/\alpha_{V,n}]/\sim\]
if $n=0$, and
\[ \F_p[z_{A,n},\alpha_{V,n},\alpha_{V',n}/\alpha_{V,n}]/\sim \]
for $n>0$. Here, $V$ ranges through all non-trivial characters and $\alpha_{V',n}/\alpha_{V,n}$ range through all pairs of characters spanning the same subgroup in $A^*$.

With this notation, the relations $\sim$ in the second case are generated by $\alpha_{V,n}\cdot (\alpha_{V',n}/\alpha_{V,n}) =\alpha_{V',n}, (\alpha_{V',n}/\alpha_{V,n})\cdot (\alpha_{V'',n}/\alpha_{V',n})=(\alpha_{V'',n}/\alpha_{V,n})$ and $(\alpha_{V,n}/\alpha_{V,n})=1$. In the first case, there is the additional relation that $z_{A,0}\cdot  q^*a_{\overline{\rho}_{A_p}}=p$, where we again write $q\colon A\to A_p$ for the projection to the maximal elementary abelian $p$-quotient and $\overline{\rho}_{A_p}$ denotes its reduced regular representation.
\end{prop}
Note that, since $a_W=\alpha_{W,n}$ if $W$ is not divisible by $p$,  we can inductively obtain the pre-Euler classes $a_V$ from the classes $\alpha_{V,n}$ via 
\[ a_V=\alpha_{V,n}\cdot \prod_{W\in A^*, W^p=V} a^{p^n}_W. \]

\begin{proof}
As explained above, the invariant elements $(L_A/I_{A,n})^{\inv}$ sit in a pullback square
\[ \xymatrix{(L_A/I_{A,n})^{\inv} \ar[r] \ar[d] & L_A/I_{A,n} \ar[d] \\
            (\Phi^AL/I_n)^{\inv} \ar[r] & \Phi^AL/I_n } \]
with all arrows injective. Moreover, $(\Phi^AL/I_n)^{\inv}\cong \mathbb{F}_p[v_n,a_V^{\pm 1}]$ for $n>0$, and $(\Phi^AL/I_0)^{\inv}\cong \mathbb{Z}_{(p)}[a_V^{\pm 1}]$, with $V$ ranging through all non-trivial characters of $A$.

We know that the elements $z_{A,n},\alpha_{V,n}$ and $(\alpha_{V',n}/\alpha_{V,n})^{\pm 1}$ are invariant elements in $L_A/I_{A,n}$ which satisfy the stated relations. Moreover, $z_{A,n}$ maps to the class $a_{p^nq^*\overline{\rho}_{A_p}}^{-1}\cdot v_n$, and $\alpha_{V,n}$ maps to the class $a_V\cdot (\prod_{W\in A^*, W^p=V} a_W^{p^n})^{-1}$. In particular we see that the induced maps
\begin{equation} \label{eq:inclusion} ( \F_p[z_{A,n},\alpha_{V,n},\alpha_{V',n}/\alpha_{V,n}]/\sim) \ \to \F_p[v_n,a_V^{\pm 1}] \subset \Phi^AL/I_n\end{equation}
for $n>0$, and
\begin{equation} \label{eq:inclusion2} (\Z_{(p)}[z_{A,0},\alpha_{V,n},\alpha_{V',n}/\alpha_{V,n}]/\sim) \ \to \Z_{(p)}[a_V^{\pm 1}] \subset \Phi^AL\end{equation}
are injective. Hence, it suffices to show that there are no further homogeneous invariant elements in the image of $L_A/I_{A,n}$.

When $n>0$, the relation $v_n=a_{p^nq^*\overline{\rho}_{A_p}}\cdot z_{A,n}$ as well as the defining properties of the $\alpha_{V,n}$ imply that we can alternatively write homogeneous invariant elements of $\Phi^AL/I_n$ in terms of $z_{A,n}$, the classes $\alpha_{V,n}$ and their inverses $\alpha_{V,n}^{-1}$. When $n=0$ we can do something similar: Any nonzero homogeneous invariant element of $\Phi^AL/I_n$ can be written as $x=\lambda \cdot x'$ for a $p$-local unit $\lambda$ and a monomial $x'$ in the classes $z_{A,n}, \alpha_{V,n}, \alpha_{V,n}^{-1}$. This is because if a degree $0$ element $\lambda$ is divisible by $p$ we can use the relation $z_{A,0}\cdot  a_{q^*\overline{\rho}_{A_p}}=p$ to rewrite $x=\lambda \cdot x'$ as $x=\lambda/p\cdot (z_{A,0}\cdot  a_{q^*\overline{\rho}_{A_p}}\cdot x')$. Iterating yields a $p$-local unit coefficient, as desired.

Now let $x\in \Phi^AL/I_n$ be a homogeneous invariant element in the image of $L_A/I_{A,n}\to \Phi^AL/I_n$. We want to show that $x$ lies in the subring generated by $z_{A,n}, \alpha_{V,n}$ and $\alpha_{V',n}/\alpha_{V,n}$. As explained in the last paragraph, we can write $ x=\lambda \cdot x'$ for a unit $\lambda$ and a monomial $x'$ in the classes $z_{A,n}, \alpha_{V,n}^{\pm 1}$. It suffices to consider the case where $\lambda=1$ and $x$ is itself a monomial. 

We can then write $x=z_{A,n}^k\cdot y$ with $y$ an element of the form 
\[ y=\tilde y \cdot (\alpha_{V'_1,n}/\alpha_{V_1,n})\cdot \hdots \cdot (\alpha_{V'_m,n}/\alpha_{V_m,n}), \]
such that $\tilde y=\alpha_{V,n}\cdot \alpha_{W,n}^{-1}$ does not split up a further unit factor, i.e., for every irreducible summand $W'$ of $W$ no $\alpha_{\tilde W,n}$ with $\tilde W$ generating the same subgroup as $W'$ appears as a factor in $\alpha_{V,n}$. Since the classes $\alpha_{V'_i,n}/\alpha_{V_i,n}$ are invertible in $L_A/I_{A,n}$, it suffices to show that $z_{A,n}^k\cdot \tilde y$ lies in the desired subring. We claim that $\tilde y$ is necessarily a polynomial in the classes $\alpha_{V,n}$, i.e., that $W=0$, proving the proposition. Assume for contradiction that $W\neq 0$. Let $\tilde W$ be an irreducible summand of $W$, and write $K=\ker(\tilde W)$. By the assumption that the factorization of $\tilde{y}$ is reduced we know that there exists no summand $\tilde V$ of $V$ such that $\ker(\tilde V)=K$.

Now let $\tilde x$ be a lift of $z_{A,n}^k\cdot \tilde y$ to $L_A/I_{A,n}$. Then 
\[ \tilde x\cdot \alpha_{W,n}=z_{A,n}^k\cdot \alpha_{V,n} \] 
restricts to $0$ in $L_K/I_{K,n+1}$, since $\alpha_{W,n}$ contains the factor $\alpha_{\tilde W,n}$, see \Cref{lem:alphaVn}. In particular, $z_{A,n}^k\cdot \alpha_{V,n}$ maps to $0$ under the composite
\[ \Phi^K\colon L_A/I_{A,n}\xrightarrow{\res^A_K} L_K/I_{K,n+1}\to \Phi^K L/I_{n+1}.\]
On the other hand, $\Phi^K(z_{A,n})$ is given by a unit multiple of $v_{n+1}$, and for every irreducible summand $\tilde V$ of $V$ one of the following holds: Either (1) $\res^A_K \tilde V\neq \epsilon$, in which case   
\[ \Phi^K(\alpha_{\tilde V,n}) = a_{\res^A_K\tilde V}\cdot (\prod_{W'\in A^*,(W')^p=\tilde V} a_{\res^A_K W'}^{p^n})^{-1} \]
is a quotient of Euler classes and hence a unit. Or (2) $\res^A_K W'=\epsilon$ for some $W'\in A^*$ with $(W')^p=\tilde{V}$, in which case
\[ \Phi^K(\alpha_{\tilde V,n}) = v_{n+1}\cdot (\prod_{W'\in A^*,(W')^p=\tilde V,\res_K^A(W')\neq \epsilon} a_{\res^A_K W'}^{p^n})^{-1},\]
by \Cref{eq:geom_vn}. Note that the case $\res^A_K \tilde V=\epsilon$ but $\res^A_K W'\neq \epsilon$ for all $W'\in A^*$ with $(W')^p=\tilde V$ cannot occur, as this would imply that $\ker(\tilde{V})=K$.

It follows that $\Phi^K (z_{A,n}^k\cdot \alpha_{V,n})\neq 0\in \Phi^K L/I_{n+1}$, a contradiction.
\end{proof}

\begin{remark} If $A$ is elementary abelian, then $\alpha_{V,n}=a_V$ for all non-trivial characters $V$. Hence in that case $(L_A/I_{A,n})^{\inv}$ is generated by the class $z_{A,n}$, the pre-Euler classes $a_V$ and the quotients of the form $a_{V^i}/a_V$ for $i=2,\hdots,p-1$. It will be a common theme in this paper that the elementary abelian case is less complex than the general abelian $p$-group one.
\end{remark}

\subsection{Degrees of invariant elements} \label{sec:degrees}

Next we want to explain how to directly read off the image of the injection
\[ (L_A/I^A_{A,n})^{\inv}_V\hookrightarrow (\Phi^AL/I_n)^{\inv}_V\]
for a fixed $V$. To this end, given $k\in \N$ and $V\in \RU(A)$ such that $\dim(V^A)=k(p^n-1)$,  we define integers $\kappa_{k,V,n}(B)$ and $l_{k,V,n}(B)$ for all subgroups $B\subseteq A$ with $A/B$ cyclic and non-trivial, inductively on the order of $A/B$ via
\[ \kappa_{k,V,n}(B)=k+\sum_{B\subsetneq \tilde{B}\subsetneq A}l_{k,V,n}(\tilde B) \]
and 
\[ l_{k,V,n}(B)=\kappa_{k,V,n}(B)\cdot (p^{n+1}-1)-\dim(V^B). \]
We note that, by definition, the numbers $\kappa_{k,V,n}(B)$ and  $l_{k,V,n}(B)$ only depend on the values of the dimension function of $V$ at subgroups containing $B$. Then we have:

\begin{prop} \label[proposition]{prop:degreesnontrivpgroup} Let $A$ be an abelian $p$-group, $k,n\in \mathbb{N}$, and $V\in \RU(A)$ such that $\dim(V^A)=k(p^n-1)$. Then the element $v_n^k\in (L/I_n)^{\inv}_{V^A}\cong (\Phi^AL/I_n)^{\inv}_V$ lies in the image of
\[ (L_A/I^A_{A,n})^{\inv}_V\hookrightarrow (\Phi^AL/I_n)^{\inv}_V\]
if and only if $l_{k,V,n}(B)\geq 0$ for all inclusions $B\subseteq A$ of corank $1$.
\end{prop}
\begin{proof}
We first note that if $V,V'\in \RU(A)$ have the same dimension function, there is a unit in $(L_A/I^A_{A,n})_{V-V'}$. Indeed, the dimension function of $V$ determines the sum over all coefficients of $V$ of characters $W$ sharing the same kernel. Hence $V$ and $V'$ having the same dimension function implies that one can get from one to the other by adding terms of the form $W'-W$, with $\ker(W)=\ker(W')$. Hence a suitable product of the elements $a_{W'}/a_W$ gives the desired unit in degree $V-V'$.

It follows that the answer to the question whether $v_n^k$ lifts to $(L_A/I^A_{A,n})_V^{\inv}$ only depends on the dimension function of $V$. By \Cref{prop:invgeneral}, we know that $(L_A/I^A_{A,n})^{\inv}$ is generated by the classes $z_{A,n},\alpha_{V,n}$ and $\alpha_{W,n}/\alpha_{V,n}$. Since the dimension function of $\alpha_{W,n}/\alpha_{V,n}$ is constant $0$, it suffices to understand the dimension functions of the submonoid of $\RU(A)$ generated by the degrees of the classes $z_{A,n}$ and $\alpha_{V',n}$, which are given by $q^* (p^n\rho_{A_p}-1)$ and $p^n(\sum_{W^p=V'} W)-V'$, respectively. In order to lift $v_n^k$, the power of $z_{A,n}$ in a monomial of these classes must be $k$.

Now, for $B\subseteq A$ of corank $1$ we have
\[ \dim (k(q^* (p^n\rho_{A_p}-1))^B)=k(p^{n+1}-1)\]
and
\[ \dim ((p^n(\sum_{W^p=V'} W)-V')^B)=\begin{cases} 0 & \text{if $B\not\subseteq \ker(V')$}.  \\
    -1 & \text{if $B=\ker(V')$} \\
    p^{n+1}-1 & \text{if $B\subsetneq \ker(V')$}
\end{cases} \]
Here, the last equality follows from the fact that if such a $W$ exists, the set of all $W'$ with $(W')^p=V'$ and $\res^A_B W'=\epsilon$ is a torsor over the $p$-torsion in $(A/B)^*$, which is isomorphic to $C_p$. This dimension function only depends on the kernel $\ker(V')$, which is a proper subgroup of corank $1$.
Given such a subgroup $B'$ of corank $1$, we write $f_{B'}$ for the dimension function of the degree of $\alpha_{V(B'),n}$ associated to a character $V(B')$ generating the image of $(A/B')^*\to A^*$.
We moreover write $f$ for the dimension function of $q^* (p^n\rho_{A_p}-1)$. It follows that any linear combination of the form
\[ g=kf + \sum_{B'}\beta_{B'}f_{B'},\]
with $\beta_{B'}\geq 0$, satisfies
\[ g(B)= k(p^{n+1}-1)-\beta_{B}+(\sum_{B\subsetneq B'\subsetneq A}\beta_{B'})(p^{n+1}-1) \]
for every $B\subseteq A$ of corank $1$, and hence
\[ \beta_B=(k+\sum_{B\subsetneq B'\subsetneq A}\beta_{B'})(p^{n+1}-1)-g(B).\]
By comparing with the defining equation for $l_{k,V,n}$ it follows inductively that $l_{k,V,n}(B)=\beta_{B}$ for all such $B$. Hence in particular $l_{k,V,n}(B)=\beta_B\geq 0$, as desired. This shows that if $v_n^k$ lifts to $(L_A/I^A_{A,n})^{\inv}$ , it satisfies the condition of the proposition.

Conversely, assume all $l_{k,V,n}(B)$ are non-negative. We set 
\[ x=z_{A,n}^k\cdot \prod_{B\subseteq A,\rank_p(A/B)=1} \alpha_{V(B),n}^{l_{k,V,n}(B)},
\]
where $V(B)$ is a choice of generator of the image of $(A/B)^*\to A^*$. The element $x$ is a lift of $v_n^k$ to a degree $V'$ whose dimension function agrees with that of $V$ on $A$ and all subgroups of corank $1$. Since all dimension functions of virtual representations are determined by their values on these subgroups, it follows that the two functions agree on all subgroups. Hence we can multiply $x$ with a suitable invariant unit, as discussed above, to obtain a lift of $v_n^k$ to $(L_A/I_{A,n})^{\inv}$. This finishes the proof.
\end{proof}
From the above proof we record the following relation between the numbers $l_{k,V,n}(B)$ and the monomial basis for $(L_A/I_{A,n})^{\inv}$ of \Cref{prop:invgeneral}.
\begin{cor} \label[corollary]{cor:exponents} Let $x\in (L_A/I_{A,n})^{\inv}_V$ be expressed as a monomial in the classes $z_{A,n}$, $\alpha_{W,n}$ and $\alpha_{W^i,n}/\alpha_{W,n}$. Let $k$ be the exponent of $z_{A,n}$ in this factorization. Then for every subgroup $B$ of corank $1$, the number $l_{k,V,n}(B)$ is the sum over all the exponents of $\alpha_{W,n}$ with $\ker(W)=B$.
\end{cor}
We now have two ways to think about elements of $(L_A/I_{A,n})^{\inv}$:
\begin{enumerate}
    \item in terms of monomials in the generators $z_{A,n}, \alpha_{W,n}$ and $\alpha_{W^i,n}/\alpha_{W,n}$, or
    \item in terms of their image in $(\Phi^AL/I_n)^{\inv}$, expressed as a monomial in the class $v_n$ and (possibly negative) powers of pre-Euler classes.
\end{enumerate}
These points of view are useful for different purposes: The second one often allows to state the theorems more conveniently, in particular \Cref{prop:restriction2} and \Cref{prop:sheafgeom2}, while decompositions into monomials of the first kind are needed to understand how the classes behave under restriction along group homomorphisms. In particular this is central to understand the effect of quotient maps $L_A/I^A_{B,n}\to L_A/I^A_{B',m}$ which encode the gluing needed to understand invariant elements at reducible basic closed subsets of $\Spec^{\inv}(L_A)$.

In order to navigate between the two points of view we introduce the following notation for invariant elements in terms of their image in the geometric fixed points:
\begin{notation} Let $A$ be an abelian $p$-group, $n,k\in \N$ and $V\in \RU(A)$ a virtual representation satisfying the conditions of \Cref{prop:degreesnontrivpgroup} with respect to $n$ and $k$. Then we write
\[ v_n^k\langle A,V\rangle\]
for the unique preimage of $v_n^k\in (L/I_n)^{\inv}_{V^A}$ under the injection
\[ (L_A/I_{A,n})^{\inv}_V\hookrightarrow (\Phi^AL/I_n)^{\inv}_V\cong (L/I_n)^{\inv}_{V^A}. \]
\end{notation}
\Cref{cor:exponents} shows how to extract the exponents of $z_{A,n}$ and $\alpha_{W,n}$ of $v_n^k\langle A,V\rangle$ from the dimension function of $V$: We can write
\begin{equation} \label{eq:vnz} v_n^k\langle A,V\rangle=z_{A,n}^k\cdot \prod_{B\subseteq A,\rank_p(A/B)=1} \alpha_{V(B),n}^{l_{k,V,n}(B)}\cdot \gamma_{k,V,n} \end{equation}
where $V(B)$ is a generator of the image of $(A/B)^*\to A^*$. The element $\gamma_{k,V,n}$ is a unit of the form $a_W/a_{W'}$ for $A$-representations $W,W'$ with the same dimension function. It is needed to correct that the degree of the class $z_{A,n}^k\cdot \prod_{B\subseteq A,\rank_p(A/B)=1} \alpha_{V(B),n}^{l_{k,V,n}(B)}$ is not necessarily equal to $V$ but only has the same dimension function.  As indicated in the notation, it depends on the given $V$ and $n$, and exists only if the dimension function associated to $V$ satisfies the conditions of \Cref{prop:degreesnontrivpgroup}. Furthermore, $\gamma_{k,V,n}$ depends on the choice of the generators $V(B)$ and is therefore not unique.

We now explain that if $l_{k,V,n}(B)=0$, one can associate a unit $u_{k,V,n}(B)\in \mathbb{F}_p^{\times}$ which is independent of the choices of $V(B)$ and which will capture the restriction of $\gamma_{k,V,n}$ to $L_A/I^A_{B,n+1}$ studied in \Cref{sec:restriction}.
Again, we choose a generator $V(B)$  of the image of $(A/B)^*$ in $A^*$, so that $\ker(V(B))=B$. We let $b_W$ denote the multiplicity of a character $W$ in $V$, and set
\[ u_{k,V,n}(B)=(-1)^k\cdot \prod_{j=ip^l\in (\mathbb{Z}/p^m)-{\epsilon}} i^{-b_{V(B)^j}}\in \mathbb{F}_p^{\times}\]
Here $j=ip^l$ is a factorization of $j$ into a unit $i$ and a power of $p$, and $|A/B|=p^m$. We note that any two choices of $i$ have the same image in $\mathbb{F}_p^{\times}$, hence the resulting unit is independent of this factorization. Moreover we have:
\begin{lemma} The unit $u_{k,V,n}(B)$ is independent of the choice of $V(B)$.
\end{lemma}
\begin{proof} Any other choice $V(B)'$ satisfies $V(B)^t=V(B)'$ for a unit $t\in (\mathbb{Z}/p^m)^{\times}$ (with $p^m$ the index of $B$ in $A$). Hence the resulting unit defined with respect to $V(B)'$ is given by
\[ (-1)^k\cdot \prod_{j=ip^l\in (\mathbb{Z}/p^m)-{\epsilon}} (i/t)^{-b_{V(B)^j}}= (-1)^k\cdot \prod_{j=ip^l\in (Z/p^m)-{\epsilon}} i^{-b_{V(B)^j}}\cdot t^{\sum_{W} b_W}, \]
where the sum is taken over all characters $W$ which are non-trivial but reduce trivially to $B$. In other words, this sum is given by the difference $\dim(V^B)-\dim(V^A)$. Since $\dim(V^A)=k(p^n-1)$ and $\dim(V^B)=\kappa_{k,V,n}(B)(p^{n+1}-1)$ (using that $l_{k,V,n}(B)=0$), we see that both terms are divisible by $p-1$ and hence so is their difference. It follows that $t^{\sum_{W}b_W}=1$ modulo $p$, proving the lemma.
\end{proof}
Hence we have defined $u_{k,V,n}(B)$ without any choices. We record the following properties:
\begin{lemma} \label[lemma]{lem:units}
\begin{enumerate}
    \item If $V$ is equal to the degree of one of the classes $z_{A,n}$ or $\alpha_{W,n}$ with $B\neq \ker(W)$, then $u_{k,V,n}(B)=1$.
    \item If $V$ is equal to the degree of a class of the form $\alpha_{W^i,n}/\alpha_{W,n}$ (and hence $k=0$), then 
    \[ u_{0,V,n}(B)=\begin{cases} 
                i & \text{if $B= \ker(W)$.} \\
                1 & \text{if $B\neq \ker(W)$}. \\
       \end{cases} \]
\end{enumerate}
\end{lemma}
\begin{proof} We start with $V_1=|z_{A,n}|$, in which case $k=1$. Then $b_W=p^n$ for all non-trivial $p$-torsion characters of $(A/B)^*$, and $b_W=0$ for all other $W\in (A/B)^*-0$. We compute
\[ u_{1,V_1,n}(B)=(-1)\cdot \prod_{i\in (\mathbb{Z}/p)^{\times}}i^{-p^n}=(-1)\cdot \prod_{i\in (\mathbb{Z}/p)^{\times}}i=(-1)\cdot (-1)=1.\]
Now let $V_2=|\alpha_{W,n}|$ with $B\neq \ker(W)$ (and $W\neq \epsilon$). Then $k=0$, and $b_{\tilde{W}}=p^n$ whenever $\tilde{W}^p=W$, $b_W=-1$ and all other multiplicities are zero. If $B\not\subseteq\ker(W)$, neither $W$ nor any of its $p$-th roots is trivial on $B$, so the defining product is $1$. Now suppose $B\subsetneq\ker(W)$. In the decomposition $j=ip^l$ with respect to some choice $V(B)$, $W$ and its $p$-th roots in $(A/B)^*$ correspond to the same number $i$ mod $p$. Hence we find that
\[u_{0,V_2,n}(B)=i^{1-p\cdot p^n}=1\in \mathbb{F}_p^{\times},\]
as claimed.

For the second item, we note that the case $B\neq \ker(W)$ follows from the statement about $\alpha_{W,n}$ we just proved, since the units are multiplicative in $V$. Finally, when $V_3=|\alpha_{W^i,n}/\alpha_{W,n}|$ with $B=\ker(W)$, we can choose $V(B)=W$ and obtain
\[ u_{0,V_3,n}(B)=1^{-1}\cdot i^{1}=i.\]
This finishes the proof.
\end{proof}


To end this subsection, we note that the computation of $(L_A/I_{A,n})^{\inv}$ can be extended to the more general case $(L_A/I^A_{B,n})^{\inv}$ in a straightforward manner, using that $L_A/I^A_{B,n}$ agrees with $L_B/I^B_{B,n}$, up to inflating the $\RU(B)$-grading of the latter to an $\RU(A)$-grading via the restriction map $\RU(A)\to \RU(B)$. In particular, we obtain:
\begin{cor} \label[corollary]{cor:degreesnontrivpgroupB} Let $B\subseteq A$ be a subgroup of an abelian $p$-group, $k,n\in \mathbb{N}$, and $V\in \RU(A)$. We write $V_B$ for the restriction of $V$ to $B$, and assume that $\dim(V^B)=k(p^n-1)$. Then the element $v_n^k$ lifts along the injection 
\[ (L_A/I^A_{B,n})_V^{\inv}\cong (L_B/I_{B,n})_{V_B}^{\inv}\hookrightarrow (\Phi^BL/I_n)^{\inv}_V\cong (L/I_n)_{V^B}^{\inv}\]
if and only if $l_{k,V_B,n}(B')\geq 0$ for all $B'\subseteq B$ of corank $1$.
\end{cor}

\section{The comparison map $\mathcal{O}^{\inv}_G\to \mathcal{O}_\star^\sharp$ is an isomorphism} \label{sec:iso}

Recall from \Cref{sec:hurewicz} that for every compact $\EE_2$-ring $A$-spectrum $R$ we have a Hurewicz map
\[ (L_A/I)^{\inv}\to \pi_{\star}^A(\MU_A\otimes R)^{\inv},\]
with $\supp(R)=\supp(L_A/I)$. Passing to $p$-perfections on both sides and forming the pro-object over all such $R'$ with $\supp(R')=\supp(R)$, we obtain the comparison Hurewicz map
\[ h_{\langle R\rangle}\colon \mathcal{O}^{\inv}_A(\langle R\rangle)\to \mathcal{O}_\star^\sharp(\langle R\rangle). \]
For $R\in\Alg_{\EE_2}(\Sp_G)$, define
\[
 (\pi_\star^G R)^{\inv'}=\operatorname{Eq}\bigl(\pi_\star^G R
 \mathrel{\substack{\xrightarrow{\eta_L}\\[-.4ex]\xrightarrow[\eta_R]{}}}
 \pi_\star^G(R\otimes R)\bigr).
\]

We note that for the purposes of computing the periodicity sheaf (such as via \Cref{prop:components-MG-descent}), one can replace $\pi_*$ with $\pi_*^{\inv'}$, because the pro towers obtained are the same because homotopy classes of the descent algebras $\lim\limits_{\Delta_{\mathrm{inj}}^{\leq k}} A^{\otimes \bullet+1}$ for $k\geq 1$ have image in $A$ on $\pi_*$ consisting of invariant elements.

\begin{lemma}\label[lemma]{lem:compact-ring-unit-invariants}
Let $R\in\Alg_{\EE_2}(\Sp^\omega)$. Evaluation at $R$ induces an isomorphism
\[
 \mathcal{O}_\star^\sharp(\langle R\rangle)\xrightarrow{\cong}
 \bigl((\pi_\star R)^{\inv'}\bigr)^\sharp.
\]
If $R$ has type $0$, then $\mathcal{O}_\star^\sharp(\langle R\rangle)\cong (\Z_{(p)})^\sharp$. If $R$ has type $n>0$, then $\mathcal{O}_\star^\sharp(\langle R\rangle)\cong (\F_p[v_n])^\sharp$.
\end{lemma}
\begin{proof}
For $n>0$, the result follows from \cite[(4.14) and Example 5.2(3)]{HopkinsSmith}.
For $n=0$, the unit induces
\[
 (\Z_{(p)})^\sharp \to \mathcal{O}_\star^\sharp(\langle R\rangle) \to \bigl((\pi_\star R)^{\inv'}\bigr)^\sharp.
\]
After rationalization, the composite is an isomorphism.
Now suppose $x\in(\pi_i R)^{\inv'}$ satisfies $x_{\Q}=n$ for some $n\in\Q$. Since $R$ is finite, we must have $n\in\Z_{(p)}$.
Subtracting $n$, we may therefore assume that $x$ is rationally trivial.

Since $R$ has type zero, it generates $\Sp^\omega$ as a thick tensor ideal by the thick subcategory theorem, so $R$ is descendable. The $R$-based descent spectral sequence for $\pi_{\star}\S$ therefore has a horizontal vanishing line at a finite page by \cite[Proposition 2.14]{MathewDescentNilpotence}. By invariance, $x$ lies in filtration zero on the $E_2$-page. Since $x$ is $p$-power torsion and the differentials are derivations, a sufficiently large $p$-power of $x$ survives each successive differential. The vanishing line thus gives a power $x^{p^k}$ which is a permanent cycle and hence lifts to some $z\in\pi_{ip^k}\S$. If $i=0$, then $z=0$, and if $i>0$, then $z$ is nilpotent by Nishida nilpotence \cite{NishidaNilpotency}. Hence $x$ is nilpotent. Thus the composite is an isomorphism. Taking the pro-system over all such rings with the same support as $R$ then shows that both maps are isomorphisms.
\end{proof}

We are now ready to show:
\begin{theorem} \label[theorem]{thm:hurewicz} The Hurewicz map 
\[ h\colon \mathcal{O}^{\inv}_G\to\mathcal{O}_\star^\sharp\]
is an isomorphism of sheaves for every finite group $G$.
\end{theorem}
\begin{proof} We have to show that $h\colon \mathcal{O}^{\inv}_G(C)\to \mathcal{O}_\star^\sharp(C)$ is an isomorphism for every finite group $G$ and basic closed subset $C$ of $\Spec^{\Delta}(Sp_G^{\omega})$. By construction, $h$ is injective (see \Cref{sec:hurewicz}), so it remains to prove surjectivity. 
    
    We start with the case $G=A$ an abelian $p$-group, and $C$ an irreducible subset. We induct on $|A|$. The case $A=1$ follows from \Cref{lem:compact-ring-unit-invariants}. Assume the result for all abelian $p$-groups of smaller order. 
    
    Since $C$ is irreducible, it is of the form $\overline{I^A_{B,n}}$ for some $I^A_{B,n}\in \Spec^{\inv}(L_A)$ with $n<\infty$ (here we again applied the homeomorphism $\Spec^{\Delta}(Sp_A^{\omega})\cong \Spec^{\inv}(L_A)$). Let $R$ be the pro-$\EE_2$-ring in $A$-spectra corresponding to $C$. At each stage, for $H\subseteq B$, the geometric fixed points $\Phi^H R$ have type $n+\rank_p(B/H)$, and for $H\nsubseteq B$, we have $\Phi^H R=0$.

\noindent \textbf{Claim:} The geometric fixed point map
\[
 \Phi^B\colon \bigl((\pi_\star^A(\MU_A\otimes R))^{\inv'}\bigr)^\sharp
 \to \bigl((\pi_\star(\Phi^B\MU_A\otimes\Phi^B R))^{\inv'}\bigr)^\sharp
\]
is injective at each stage. \\

To show the claim, assume $x,y\in (\pi_{\star}^A(\MU_A\otimes R)^{\inv'})^{\sharp}$ map to the same element. Then we can choose $V\in \RU(A)$ and $x',y'\in \pi_V^A(\MU_A\otimes R)^{\inv'}$ such that
\begin{enumerate}
    \item $\Phi^B x'=\Phi^B y'\in \pi_{V^B}(\Phi^B(\MU_A)\otimes \Phi^B(R))^{\inv'}$
    \item $\Phi^{B'} x',\Phi^{B'} y'\in \pi_{V^{B'}}(\Phi^{B'}(\MU_A)\otimes \Phi^{B'}(R))^{\inv'}$ each lie in the subring generated by the $a_W^{\pm 1}$ and $v_{n+\rank_p(B/B')}$, for all $B'\subseteq B$ (using \Cref{lem:compact-ring-unit-invariants} and \Cref{prop:components-MG-descent}).
    \item $x'$ and $y'$ are the Hurewicz images of classes $\tilde x,\tilde y\in\pi_V^A R$ by \Cref{prop:components-MG-descent}.
\end{enumerate}

By (1), $\tilde x-\tilde y$ has trivial Hurewicz image on $B$-geometric fixed points, so $\Phi^B C(\tilde x-\tilde y)$ has type $n$. For every $B'\subseteq B$, it follows that $\Phi^{B'} C(\tilde x-\tilde y)$ has type $n+\rank_p(B/B')$. If, for some $B'\subsetneq B$, $\tilde x-\tilde y$ maps to any non-trivial element in the subring generated by the $a_W^{\pm 1}$ and $v_{n+\rank_p(B/B')}$ under $\Phi^{B'}(MU_A\otimes -)$, it induces a unit or a $v_{n+\rank_p(B/B')}$-self map on $\Phi^{B'} R$ by \Cref{lem:compact-ring-unit-invariants}. The cofiber would then lift the type by at least $1$, contradicting the topology on the Balmer spectrum of compact $A$-spectra. It follows that we must have $\Phi^{B'} (\MU_A\otimes (\tilde x - \tilde y))=0$ for all $B'\subseteq B$. For $B'\nsubseteq B$ we have $\Phi^{B'}R=0$, and hence by the equivariant nilpotence theorem \cite[Section 3]{BarthelGreenleesHausmann} the difference $\tilde x - \tilde y$ is nilpotent. By (1) and the rational splitting of the unit, $\Phi^B(\tilde x-\tilde y)$ is rationally zero. Since $(\Phi^H R)_{\Q}=0$ for $H\neq B$, $\tilde x-\tilde y$ is rationally trivial. Thus $\tilde x-\tilde y$ is $p$-power torsion, so $\tilde x^{p^k}=\tilde y^{p^k}$ for large enough $k$, as desired.

For $B\subsetneq A$, the pro-ring $\res^A_B R$ corresponds to $\overline{I^B_{B,n}}$, since $\res^A_B$ is a morphism in $\CAlg(\Pr^L_{\mathrm{st}})$. The inductive hypothesis gives
\[
 ((L_B/I_{\res^A_B R})^{\inv})^\sharp
 \xrightarrow{\cong}
 (\pi_\star^B(\MU_B\otimes \res^A_B R)^{\inv'})^\sharp.
\]
Applying the morphism $\Phi^B\colon \Sp_B\to\Sp$ in $\CAlg(\Pr^L_{\mathrm{st}})$ inverts the Euler classes of the nontrivial characters of $B$ and gives
\[
 \Bigl((L/I_n)^{\inv}\bigl[a_V^{\pm1}\mid V\in B^*\setminus\{\epsilon\}\bigr]\Bigr)^\sharp
 \xrightarrow{\cong}
 \Bigl(\bigl(\pi_\star(\Phi^B\MU_A\otimes\Phi^B R)\bigr)^{\inv'}\Bigr)^\sharp .
\]
For $B=A$, the same identification follows by applying 
\Cref{prop:components-MG-descent} after inverting the $a_V$ for 
$V\in A^*\setminus\{\epsilon\}$ and then applying \Cref{lem:compact-ring-unit-invariants} to $\Phi^A R$ at each stage.

Let $x\in (\pi_{\star}^A(\MU_A\otimes R)^{\inv'})^{\sharp}$, and let 
\[ x_B=\Phi^B(x)\in ((L/I_n)^{\inv}[a_V^{\pm 1}\ | \ V\in B^*-\{\epsilon\}])^{\sharp}\cong (k[z_{B,n},\alpha_{V,n}^{\pm 1}\ | \ V\in B^*-\{\epsilon\}])^{\sharp}, \]
using the notation of \Cref{prop:invgeneral}. Here $k=\Z_{(p)}$ if $n=0$ and we must also add the relation $z_{B,0}\cdot q^*a_{\overline{\rho}_{B_p}}=p$ in this case. Otherwise $k=\F_p$. We can now mimic the proof of this proposition to show that $x_B$ must be a polynomial in the classes $z_{B,n},\alpha_{V,n}$ and $\alpha_{V^i,n}/\alpha_{V,n}$, up to a unit $u$ in degree $0$. As explained in that proof, we can reduce to the case
\[ x_B=z_{B,n}^l\cdot y,\]
such that $y=\alpha_{V,n}\cdot \alpha_{W,n}^{-1}$ does not split up a unit factor, i.e., for every irreducible summand $W'$ of $W$ no $\alpha_{\tilde W,n}$ with $\tilde W$ generating the same subgroup as $W'$ appears as a factor in $\alpha_{V,n}$. We want to show that $W=0$ and assume for contradiction that $W\neq 0$. Let $\tilde W$ be an irreducible summand of $W$, and write $K=\ker(\tilde W)\subseteq B$. By the assumption that the factorization of $y$ is reduced we know that there exists no summand $\tilde V$ of $V$ such that $\ker(\tilde V)=K$.

We obtain the equation
\[ (\res^A_B x)\cdot \alpha_{W,n}=z_{B,n}^l\cdot \alpha_{V,n} \in ((\pi_{\star}^B(\MU_B\otimes \res^A_B R)\otimes_{L_B} L_B/I^B_{B,n})^{\inv'})^{\sharp}, \]
since both sides have the same image in $(((\Phi^B\MU)_{\star}R)^{\inv'})^{\sharp}$, using the injectivity claim above and the proof of \Cref{lem:perfsupport} for the base change to $L_B/I^B_{B,n}$. It follows that $z_{B,n}^l\cdot \alpha_{V,n}$ maps to $0$ under the composite
\begin{eqnarray*} \Phi^K\colon ((\pi_{\star}^B(\MU_B\otimes \res^A_B R)\otimes_{L_B} L_B/I^B_{B,n})^{\inv'})^{\sharp} & \to & ((\pi_{\star}^B(\MU_B\otimes \res^A_B R)\otimes_{L_B} L_B/I^B_{K,n+1})^{\inv'})^{\sharp} \\
 & \to & (((\Phi^K \MU/I_{n+1})_{\star} R)^{\inv'})^{\sharp} \\
 & \xleftarrow{\cong} & ((L/I_{n+1})^{\inv}[a_{\tilde V}^{\pm 1}])^{\sharp} 
\end{eqnarray*}
because $\alpha_{W,n}$ contains the factor $\alpha_{\tilde W,n}$ whose restriction to $L_K/I^K_{K,n+1}$ is trivial. 
On the other hand, we saw in the proof of \Cref{prop:invgeneral} that $\Phi^K(z_{B,n}^l\cdot \alpha_{V,n})\neq 0$, yielding a contradiction. This concludes the proof of the isomorphism for $C=\overline{I^A_{B,n}}$.

It then follows from the sheaf properties on both sides that $h\colon \mathcal{O}^{\inv}_A(C)\to \mathcal{O}_\star^\sharp(C)$ is an isomorphism for every abelian $p$-group $A$ and basic closed subset $C$. For general $G$, both $\mathcal{O}^{\inv}_G(C)$ and $\mathcal{O}_\star^\sharp(C)$ are determined by the respective sheaves associated to its abelian $p$-subquotients via the same equalizer formula, the latter by \Cref{prop:sheafgeneralG}, and the former by definition. Hence $h\colon \mathcal{O}^{\inv}_G(C)\to \mathcal{O}_\star^\sharp(C)$ is an isomorphism for all $G$ and $C$, finishing the proof.
\end{proof}

\section{Computation of the sheaf of invariant elements}
\label{section:invariantelements}
Having computed $(L_A/I^A_{B,n})^{\inv}$, and hence the values of $\mathcal{O}^{\inv}_A$ and $\mathcal{O}_\star^\sharp$ on irreducible closed subsets, we now turn to studying the values of the sheaves $\oInvA$, $\mathcal{O}^{\inv}_A$ and $\mathcal{O}_\star^\sharp$ on general basic closed subsets. Via the sheaf property, this amounts to understanding the gluing along covers by irreducible closed subsets.

\subsection{Restriction maps on invariant elements} \label{sec:restriction}
We study this gluing on the algebraic side, and begin with the case of an abelian $p$-group. Let $I^A_{B',m}\subseteq I^A_{B,n}$ be an inclusion of invariant prime ideals. Our goal is to describe the effect of the quotient map
\[ L_A/I^A_{B',m} \to L_A/I^A_{B,n} \]
on invariant elements. Since $L_A/I^A_{B',m}$ agrees with $L_{B'}/I^{B'}_{B',m}$ with inflated grading, it suffices to consider the absolute case $B'=A$. 
Furthermore, it will suffice to understand the case where $B$ is of corank $1$ in $A$, since by \Cref{cor:sheafviasubgroups} the gluing is controlled by such inclusions.

We hence fix an inclusion $B\subseteq A$ of corank $1$. Then, by our understanding of the spectrum of invariant prime ideals, we have $I^A_{A,m}\subseteq I^A_{B,n}$ if and only if $n\geq m+1$. In this case the inclusion factors through two inclusions
\[ I^A_{A,m}\subseteq I^A_{B,m+1}\]
and
\[ I^A_{B,m+1} \subseteq I^A_{B,n}.\]
Hence we can factor $L_A/I^A_{A,m} \to L_A/I^A_{B,n}$ as
\[ L_A/I^A_{A,m} \to L_A/I^A_{B,m+1} \to L_A/I^A_{B,n}. \]

We first consider the first projection, which models the restriction to a subgroup and we therefore denote by
\[ \res^A_B\colon (L_A/I^A_{A,m})^{\inv} \to (L_A/I^A_{B,m+1})^{\inv}. \]
It is easiest to describe the effect of this map after postcomposition with the inclusion to geometric fixed points
\[ \Phi^B\colon (L_A/I^A_{B,m+1})^{\inv}_V\to (\Phi^B L/I_{m+1})^{\inv}_{V_B}\cong (L/I_{m+1})^{\inv}_{V^B}.\]
\begin{lemma} \label[lemma]{lem:restriction} Let $A$ be an abelian $p$-group and $B\subseteq A$ be a subgroup of corank $1$. Then we have:
\begin{eqnarray*}
 \Phi^B \res^A_B z_{A,m} & = &v_{m+1}. \\
\Phi^B \res^A_B \alpha_{V,m}& = & \begin{cases} 1 & \text{if $B\not\subseteq \ker(V)$} \\ 
                0 & \text{if $B= \ker(V)$}. \\
           v_{m+1} &\text{if $B\subsetneq \ker(V)\subsetneq A$}.
       \end{cases} \\
 \Phi^B \res^A_B (\alpha_{V^i,m}/\alpha_{V,m})&=&\begin{cases}
                 1 & \text{if $B\neq \ker(V)$}. \\
                i & \text{if $B= \ker(V)$}.
       \end{cases}
\end{eqnarray*}

\end{lemma}

\begin{proof} Let $q(B)\subseteq A_p$ be the image of $B$ under the projection to the maximal elementary abelian quotient $q_A\colon A\to A_p$. Essentially by definition, the restriction of $z_{A_p,m}$ to $L_{q(B)}/I_{q(B),m+1}$ is given by $z_{q(B),m+1}$. Hence we see that
\[\res^A_B(z_{A,m})= ((q_A)_{|B})^*z_{q(B),m+1}. \]
If $\rank_p(B)<\rank_p(A)$ the map $(q_A)_{|B}\colon B\to q(B)$ is a maximal elementary abelian $p$-quotient and hence we have $((q_A)_{|B})^*z_{q(B),m+1}=z_{B,m+1}$. This is not the case if $\rank_p(B)=\rank_p(A)$, and instead we have
    \[ \res^A_B z_{A,m}=((q_A)_{|B})^*z_{q(B),m+1}=z_{B,m+1}\cdot (a_{q_B^*{\overline{\rho}_{B_p}}-((q_A)_{|B})^*{\overline{\rho}_{q_A(B)}}})^{p^{m+1}}, \]
    i.e., $((q_A)_{|B})^*z_{q(B),m+1}$ differs from $z_{B,m+1}$ by the $p^{m+1}$st power of pre-Euler classes for the product of all $p$-torsion characters in $B^*$ not in the image of $(q_A)_{|B}^*\colon q_A(B)^*\to B^*$. Either way, the image of $\res^A_B z_{A,m}$ in the geometric fixed points is given by an Euler-multiple of $v_{m+1}$, as claimed.

We recall that if $V$ is a $p$th power, then $\alpha_{V,m}$ is defined as the pullback of 
\[ \mv_{\rank_p(A)+m}\in L_{A_p\times C_p^m\times \T}/I_{A_p\times C_p^m\times \T,0} \]
along the homomorphism
\[ A\xrightarrow{(q,1,W)} A_p \times C_p^m\times \T,\]
for some character $W$ with $W^p=V$, and otherwise $\alpha_{V,m}$ is defined as $a_V$. More explicitly, $\alpha_{V,m}$ is a quotient of pre-Euler classes 
\[ \alpha_{V,m} = a_V\cdot (\prod_{W,W^p=V}a_W^{p^m})^{- 1}. \]
It follows that $\res^A_B\alpha_{V,m}$ is the corresponding pullback of $\mv_{\rank_p(A)+m}$ for the composite
\begin{equation} \label{eq:comp} B\hookrightarrow A\xrightarrow{(q,1,W)} A_p \times C_p^m\times \T.\end{equation}
Now, if $B\not\subseteq \ker(V)$, then the restrictions $\res^A_B V$ and $\res^A_B W$ for $W^p=V$ remain non-trivial, and hence $\res^A_B \alpha_{V,m}$ is still a quotient of Euler classes and maps to $1$ in the geometric fixed points. If $B=\ker(V)$, we obtain the equation
\[ \res^A_B \alpha_{V,m}\cdot \prod_{W,W^p=V} a_{\res^A_B W}^{p^m} = a_V = 0,\]
and all of the characters $\res^A_B W$ are still non-trivial. Since the Euler classes for non-trivial characters act regularly on $L_B/I_{B,m+1}$, it follows that $\res^A_B \alpha_{V,m}=0$. Finally, if $B$ is a proper subgroup of the kernel of $V$, there exists a character $W\in A^*$ such that $W^p=V$ and $\res^A_BW=\epsilon$. The corresponding composite \Cref{eq:comp} is hence given by
\[ B\xrightarrow{(q_A)_{|B}} q_A(B)\xrightarrow{(i,1,1)} A_p\times C_p^m\times \T. \]
In other words we find that $\res^A_B\alpha_{V,m}$ is equal to $(q_A)_{|B}^*z_{q(B),m+1}$, as in the first case, and hence the image in the geometric fixed points equals $v_{m+1}$.

Finally, the unit $\alpha_{V^i,m}/\alpha_{V,m}$ is by definition another quotient of Euler classes
\[ (a_{V^i}/a_{V})\cdot \prod_{W,W^p=V} (a_{W}/a_{W^i})^{p^m}. \]
If $\res^A_B V$ is non-trivial (and hence the same is true for all $\res^A_B W$), the element $\res^A_B\alpha_{V^i,m}/\alpha_{V,m}$ is again given by a quotient of Euler classes and hence maps to $1$ in the geometric fixed points. If $\res^A_B V=\epsilon$, we claim that $\res^A_B(a_{V^i}/a_{V})=i$. This follows from the corresponding statement for Euler classes $e_{V^i}/e_V$, since Thom classes restrict to $1$ at the trivial group. (See, e.g., \cite[Section 5]{HausmannMeierInvariant} for the universal case at the circle, using that $e_{\tau^i}/e_{\tau}$ maps to $[i](e_\tau)/e_{\tau}$ under the completion map to $L[|e_\tau|]$, where $[i]$ is the $i$-series.)

Now, if $\ker(V)=B$, then $\res^A_B W$ remains non-trivial whenever $W^p=V$. Hence we find that $\res^A_B\alpha_{V^i,m}/\alpha_{V,m}$ equals the product of $i$ with a quotient of Euler classes, and hence the image under $\Phi^B$ is given by $i$, as claimed. If $B$ is a proper subgroup of $\ker(V)$, the subset of those $W$ satisfying $W^p=V$ and restricting to the trivial character at $B$ is a torsor over the $p$-torsion of $(A/B)^*$, which is isomorphic to $C_p$. Each of the associated quotients $a_W/a_{W^i}$ will restrict to $i^{-1}$, so altogether we find that in this case $\res^A_B\alpha_{V^i,m}/\alpha_{V,m}$ is equal to $i^{1-p\cdot p^m}=i^{1-p^{m+1}}$ times a quotient of Euler classes. Since $(1-p^{m+1})$ is a multiple of $(p-1)$, the element $i^{1-p^{m+1}}$ equals $1$ modulo $p$. Hence $\Phi^B \res^A_B \alpha_{V^i,m}/\alpha_{V,m}=1$, which finishes the proof.
\end{proof}

For the effect of the second inclusion it suffices to understand maps of the form
\[ (L_A/I^A_{B,n})^{\inv} \to (L_A/I^A_{B,n+1})^{\inv}.\]
The element $z_{B,n}$ is contained in $I_{B,n+1}$ (since its image in $\Phi^BL/I_n$ is given by $v_n$) and is hence sent to zero. The classes $\alpha_{V,n}$ are sent to the classes 
\[ \alpha_{V,n+1}\cdot \prod_{W\in A^*,W^p=V} a_{W}^{p^{n+1}-p^n}, \]
which follows from the defining equation. In other words, $\alpha_{V,n+1}$ is obtained from the reduction of $\alpha_{V,n}$ by dividing by each relevant pre-Euler class $p^{n+1}-p^n$ more times (which wasn't possible before the reduction). In summary, a homogeneous element of $(L_A/I^A_{B,n})^{\inv}$ is sent to $0$ in $(L_A/I^A_{B,n+1})^{\inv}$ if and only if its image in $(\Phi^B L/I_n)^{\inv}$ is not a unit. If it is a unit, the image of its restriction in $(\Phi^BL/I_{n+1})^{\inv}$ will be the same unit, reduced modulo $p$ if $n=0$.

Put together, we obtain the following description of the restriction of an invariant element expressed in terms of its image in the geometric fixed points and its $\RU(A)$-degree.
\begin{prop} \label[proposition]{prop:restriction2} Let $A$ be an abelian $p$-group, $B'\subseteq B\subseteq A$ be subgroups with $\rank_p(B/B')=1$, $m\in \N$ and $n\geq m+1$. The restriction map
\[ \res^B_{B'}\colon L_A/I^A_{B,m} \to L_A/I^A_{B',n}\]
sends an element of the form $v_m^k\langle B,V_B\rangle$ to $0$ if and only if one of the following two conditions is satisfied:
\begin{enumerate}
    \item $l_{k,V_B,m}(B')>0$.
    \item $\kappa_{k,V_B,m}(B')>0$ and $n> m + 1$.
\end{enumerate}
Otherwise, we have
\[ \res^B_{B'}(v_m^k\langle B,V_B\rangle)=u_{k,V_B,m}(B')\cdot v_n^{\kappa_{k,V_B,m}(B')}\langle B',V_{B'}\rangle.\]
\end{prop}
\begin{proof} It suffices to consider the case $A=B$, hence $B'\subseteq A$ is a subgroup of corank $1$.  We can factor $\res^A_{B'}$ via
\[ L_A/I^A_{A,m} \to L_A/I^A_{B',m+1}\to L_A/I^A_{B',n}. \]
As explained above, the behavior of the second map on a class $(L_A/I^A_{B',m+1})_{\tilde V}^{\inv}$ only depends on the image of the class in the geometric fixed points $(L/I_{m+1})_{\tilde V^{B'}}$. For this reason it is practical to compute the image of $v_m^k\langle A,V\rangle $ under the composite
\[ f\colon (L_A/I^A_{A,m})^{\inv}_{V}\to (L_A/I^A_{B',m+1})^{\inv}_V\to (L/I_{m+1})_{V^{B'}}^{\inv}=\F_p[v_{m+1}]_{V^{B'}}.\]
By \Cref{eq:vnz}, we can express an element of the form $v_m^k\langle A,V\rangle $ in terms of the $z$- and $\alpha$-classes as follows:
\begin{equation}  v_m^k\langle A,V\rangle=z_{A,m}^k\cdot \prod_{\tilde{B}\subseteq A,\rank_p(A/\tilde{B})=1} \alpha_{V(\tilde{B}),m}^{l_{k,V,m}(\tilde{B})}\cdot \gamma_{k,V,m} \end{equation}
Here, $\gamma_{k,V,m}$ is a unit given by a product of classes of the form $\alpha_{W^i,m}/\alpha_{W,m}$. By \Cref{lem:restriction}, we have
\[ \res^A_{B'}\alpha_{V(B'),m}=0. \]
Hence we obtain $f(v_m^k\langle A,V\rangle)=0$ if $l_{k,V,m}(B')>0$.

To prove the rest of the proposition it suffices to consider the case $n=m+1$, since we already know that for $n>m+1$ the further restriction map
\[ L_A/I^A_{B',m+1}\to L_A/I^A_{B',n}\]
sends any element whose geometric image contains a non-trivial factor of $v_{m+1}$ to $0$. We hence need to show that if $l_{k,V,m}(B')=0$, then 
\begin{equation} \label{eq:restriction}\Phi^{B'}\res^A_{B'}(v_m^k\langle A,V\rangle)=u_{k,V,m}(B')\cdot v_{m+1}^{\kappa_{k,V,m}(B')}.\end{equation}

Since both sides are multiplicative, it suffices to show this for the generators $z_{A,m}=v_m\langle A,|z_{A,m}|\rangle$, $\alpha_{W,m}=1\langle A,|\alpha_{W,m}|\rangle$ (with $\ker(W)\neq B'$) and $\alpha_{W^i,m}/\alpha_{W,m}=1\langle A,|\alpha_{W^i,m}/\alpha_{W,m}|\rangle$. The effect of restriction on these classes is given in \Cref{lem:restriction}, whereas a calculation of the corresponding units $u_{-,-,-}(B)$ necessary to understand the right hand side is given in \Cref{lem:units}. Since the two formulas agree in each case, this finishes the proof.
\end{proof}

\subsection{The formula for gluing}

In the previous section we computed the ring of invariant elements in all quotients of the form $L_A/I^A_{B,n}$, as well as the induced maps $(L_A/I^A_{B,n})^{\inv}\to (L_A/I^A_{B',m})^{\inv}$ for inclusions $I^A_{B,n}\subseteq I^A_{B',m}$. In other words, we computed $\InvA(C)$ for irreducible closed subsets $C$, as well as the restriction maps between them. By passing to $p$-perfections and applying the sheaf property, this determines the sheaf $\mathcal{O}_A^{\inv}$ completely. In this section we give a combinatorial formula for the gluing.

Recall from \Cref{sec:invsheaf} that we denoted by $\oInvA$ the sheafification of $\InvA$, and that the $p$-perfections of both $\InvA$ and $\oInvA$ yield $\mathcal{O}^{\inv}_A$. We will now study $\oInvA$, passing to $p$-perfections then yields formulae for $\mathcal{O}^{\inv}_A$. Let $C$ be a basic closed subset of $\Spec^{\inv}(L_A)$ with corresponding subset $\Sub_C(A)\subseteq \Sub(A)$ and height function $c\colon \Sub_C(A)\to \N$. The gluing is easiest to describe in terms of geometric fixed points: For every subgroup $B\in \Sub_C(A)$ and $V\in \RU(A)$ we have an induced map
\[ \Phi^B\colon \oInvA(C)_V\to \oInvA(\overline{I^A_{B,c(B)}})_V\cong (L_A/I^A_{B,c(B)})_V^{\inv}\hookrightarrow (\Phi^BL/I_{c(B)})^{\inv}_{V|_B}. \]
That is, to every element $y\in \oInvA(C)$ and $B\in \Sub_C(A)$ we can associate an element
\[ \Phi^By\in (L/I_{c(B)})^{\inv} = \begin{cases} \mathbb{Z}_{(p)} & \text{if } c(B)=0 \\
                                        \mathbb{F}_p[v_{c(B)}] & \text{if } 0<c(B)<\infty.
\end{cases}\]
\begin{lemma} The element $y\in \oInvA(C)_V$ is uniquely determined by the family $(\Phi^By)_{B\in \Sub_C(A)}$.
\end{lemma}
\begin{proof}
By the results of \Cref{sec:topology} any element $y\in \oInvA(C)_V$ is uniquely determined by the family of elements $y(B)\in (L_A/I^A_{B,c(B)})_{V}^{\inv}$. Since the map
\[ (L_A/I^A_{B,c(B)})_V\to (\Phi^BL/I_{c(B)})_{V|_B} \]
is injective, the claim follows.
\end{proof}
Conversely, we assume given a family of elements 
\[ (y_B\in (L/I_{c(B)})^{\inv}_{V^B})_{B\in \Sub_C(A)}, \]
and want to understand whether it comes from an element $y\in \oInvA(C)$.
The answer depends on the interplay of the height function $c$ and the fixed point dimension function of $V$, as follows: 
\begin{prop} \label[proposition]{prop:sheafgeom2} Let $A$ be an abelian $p$-group. Let $C$ be a basic closed subset of $\Spec^{\inv}L_A$ with height function $c(-)$, let $V\in \RU(A)$ and let 
\[ (y_B\in (L/I_{c(B)})^{\inv}_{V^B})_{B\in \Sub_C(A)} \]
be a family of invariant elements. Then there exists an element $y\in \oInvA(C)_V$ such that $\Phi^By=y_B$ for all $B\in \Sub_C(A)$ if and only if the following hold for every $B\in \Sub_C(A)$ with $y_B=u\cdot v_{c(B)}^{k}\neq 0$:
\begin{enumerate}
    \item For all subgroups $B'\subseteq B$ of corank $1$ we have $l_{k,V_B,c(B)}(B')\geq 0$. Moreover, if $l_{k,V_B,c(B)}(B')=0$, then:
    \begin{enumerate}
        \item If $\kappa_{k,V_B,c(B)}(B')=0$, then $y_{B'}$ is a unit which agrees with $u\cdot u_{k,V_B,c(B)}(B')$ (modulo $p$).
        \item If $\kappa_{k,V_B,c(B)}(B')>0$, then $c(B')=c(B)+1$ and $y_{B'}$ is of the form $u'\cdot v_{c(B')}^{\kappa_{k,V_B,c(B)}(B')}$ for $u'$ equal to (the mod $p$ reduction of) $u\cdot u_{k,V_B,c(B)}(B')$.
    \end{enumerate}
    \item For any supergroup $B\subseteq B''\in \Sub_C(A)$ of corank $1$ we have:
    \begin{enumerate}
        \item If $k=0$, then $\dim(V^{B''})=0$ and  $y_{B''}$ is a unit which agrees with $y_B\cdot (u_{k,V_{B''},c(B'')}(B))^{-1}$ (modulo $p$).
        \item If $k>0$ and $c(B)=c(B'')+1$, then $\dim(V^{B''})$ is of the form $k'(p^{c(B'')}-1)$ for some $k'\geq 0$ satisfying $\kappa_{k',V_{B''},c(B'')}(B)=k$, and
        \[ y_{B''}=u''\cdot v_{c(B'')}^{k'}, \]
        for a unit $u''$ which agrees with $u\cdot (u_{k',V_{B''},c(B'')}(B))^{-1}$ (modulo $p$).
    \end{enumerate}
\end{enumerate}
\end{prop}
\begin{remark} Condition 2(a) applied to all intermediate subgroups implies that $l_{0,V_{B''},c(B'')}(B)=0$, and hence $u_{0,V_{B''},c(B'')}(B)$ is indeed defined. Similarly for the unit in Condition 2(b).
\end{remark}
\begin{remark} \label[remark]{rem:uniquek} The functions $\kappa_{k,V,n}(B)$ are strictly increasing in $k$, therefore the $k'$ in Condition 2(b) is unique if it exists.    
\end{remark}
\begin{remark} Some of the formulas simplify in special cases:
\begin{itemize} \item For $p=2$ there is no need to keep track of the units for the gluing, since they are necessarily given by $1$ above height $0$.
    \item For elementary abelian $p$-groups $A$ all corank $1$ inclusions are of index $p$, where we have $\kappa_{k,V_B,c(B)}(B')=k$ and $l_{k,V_B,c(B)}(B')=k(p^{c(B)+1}-1)-\dim(V^{B'})$ always in Item 1, and similarly in Item 2.
\end{itemize}
\end{remark}
\begin{proof} We first show that Conditions 1. and 2. are necessary. Let $y\in \oInvA(C)_V$ be an element. Let $B\subseteq A$ such that $\Phi^By=u\cdot v_{c(B)}^k$ for a unit $u$ and $k\geq 0$, and $y(B)=u\cdot v_{c(B)}^k\langle B,V_B\rangle$. Hence \Cref{cor:degreesnontrivpgroupB} shows that $l_{k,V_B,c(B)}(B')\geq 0$ for all $B'\subseteq B$. Moreover, if $l_{k,V_B,c(B)}(B')=0$, then \Cref{prop:restriction2} implies that the restriction map
\[ (L_A/I^A_{B,c(B)})^{\inv}_V\to (L_A/I^A_{B',c(B)+1})^{\inv}_V\]
sends $y(B)=u\cdot v_{c(B)}^k\langle B,V_B\rangle$ to the non-trivial element 
\[ u\cdot u_{k,V_B,c(B)}(B')\cdot v_{c(B)+1}^{\kappa_{k,V_B,c(B)}(B')}\langle B',V_{B'}\rangle. \]
Since $C$ is a basic closed subset, we further know that $c(B)+1\geq c(B')$. Hence the sheaf property implies that $y(B)$ and $y(B')$ need to agree modulo $I_{B',c(B)+1}$. By \Cref{prop:restriction2}, this means that $y(B')$ must be of the form 
\[ u'\cdot v_{c(B')}^{\kappa_{k,V_B,c(B)}(B')}\langle B',V_{B'}\rangle \]
for a unit $u'$ congruent to $u\cdot u_{k,V_B,c(B)}(B')$ modulo $p$, and that $c(B')=c(B)+1$ if $\kappa_{k,V_B,c(B)}(B')>0$. This proves Condition 1. If $B\subseteq B''$ is a supergroup contained in $\Sub_C(A)$, $y(B)$ and $y(B'')$ must agree modulo $I^A_{B,c(B'')+1}$. If $k=0$, then  $y(B)$ restricts to $u\cdot v_{c(B)}^0\langle B,V_B\rangle$, hence \Cref{prop:restriction2} shows that $y(B'')$ must be of the form $u'\cdot v_{c(B'')}^0\langle B'',V_{B''}\rangle$ for a unit $u'$ which agrees with $u\cdot u_{0,V_{B''},c(B'')}(B)^{-1}$ modulo $p$, proving 2(a). If $k>0$ and $c(B)=c(B'')+1$, then the gluing condition says that $y(B'')$ must be a lift of $y(B)=u\cdot v_{c(B)}^k\langle B,V_B\rangle$ along
\[ (L_A/I^A_{B'',c(B'')})^{\inv}_V\to (L_A/I^A_{B,c(B'')+1})^{\inv}_V.\]
By \Cref{prop:restriction2} that means that $\dim V^{B''}$ must equal $k'(p^{c(B'')}-1)$ for some $k'\geq 0$, that $y(B'')=u''\cdot v_{c(B'')}^{k'}\langle B'',V_{B''}\rangle$ and that $\kappa_{k',V_{B''},c(B'')}(B)=k$ (which together with $\dim V^B = k(p^{c(B)}-1)$ automatically implies that $l_{k',V_{B''},c(B'')}(B)=0$). This shows that 2(b) is satisfied, finishing the proof that Conditions 1. and 2. are necessary.

We now show that if Conditions 1. and 2. hold, there exists an element $y\in \oInvA(C)$ such that $\Phi^By=y_B$ for all $B\in \Sub_C(A)$. By \Cref{prop:degreesnontrivpgroup}, Condition 1 implies that whenever $y_B=u\cdot v_{c(B)}^k\neq 0$, it lifts uniquely to an element $y(B)=u\cdot v_{c(B)}^k\langle B,V_B\rangle$ under the injection
\[ (L_A/I^A_{B,c(B)})^{\inv}_V \hookrightarrow (\Phi^BL/I_{c(B)})^{\inv}_{V|_B}.\]
It follows that there exists a unique family of elements 
\[ (y(B)\in (L_A/I^A_{B,c(B)})^{\inv}_V)_{B\in \Sub_C(A)} \]
refining the $y_B$. It remains to show that these elements are compatible in the sense that they agree on intersections, as in \Cref{cor:sheafviasubgroups}. Let $B'\subseteq B$ be a subgroup inclusion of corank $1$. If $y(B)$ and $y(B')$ both restrict to $0$ in $L_A/I^A_{B',c(B)+1}$, there is nothing to show. Otherwise, we start with the case where $y(B)=u\cdot v_{c(B)}^k\langle B,V_B\rangle\neq 0$ restricts non-trivially. By \Cref{prop:restriction2}, this implies that $l_{k,V_B,c(B)}(B')=0$ and $y(B)$ restricts to the class 
\[ u\cdot u_{k,V_B,c(B)}(B')\cdot v_{c(B)+1}^{\kappa_{k,V_B,c(B)}(B')}\langle B',V_{B'}\rangle. \]
In order for $y(B')$ to also restrict to this class, we must, again by \Cref{cor:sheafviasubgroups} either have that $\kappa_{k,V_B,c(B)}(B')=0$ and $y(B')=u'\cdot v_{c(B')}^0\langle B',V_{B'}\rangle$, or $\kappa_{k,V_B,c(B)}(B')>0$, $c(B)+1=c(B')$ and $y(B')$ is of the form $u'\cdot v_{c(B')}^{\kappa_{k,V_B,c(B)}(B')}\langle B',V_{B'}\rangle$, in both cases for a unit $u'$ agreeing with $u\cdot u_{k,V_B,c(B)}(B')$ modulo $p$. This is equivalent to the assumed condition on the element $y_{B'}$, and hence the elements $y(B)$ and $y(B')$ glue as desired.

For the second case where the restriction of the element at the subgroup is non-trivial, we switch roles and consider an inclusion $B\subseteq B''$ of corank $1$, and assume again that $y(B)=u\cdot v_{c(B)}^k\langle B,V_B\rangle$ restricts non-trivially in $(L_A/I^A_{B,c(B'')+1})$. By \Cref{cor:sheafviasubgroups} this means that either $k=0$, in which case any preimage under
\[ (L_A/I^A_{B'',c(B'')})^{\inv}\to (L_A/I^A_{B,c(B'')+1})^{\inv}
 \]
must be of the form $u''\cdot v_{c(B'')}^0\langle B'',V_{B''}\rangle$, or $k>0$ and $c(B)=c(B'')+1$, in which case any preimage must be of the form $u''\cdot v_{c(B'')}^{k'}\langle B'',V_{B''}\rangle$, where $k'$ must satisfy $\dim(V^{B''})=k'(p^{c(B'')}-1)$ and $\kappa_{k',V_{B''},c(B'')}(B)=k$. In both cases $u''$ must be a unit agreeing with $u\cdot (u_{k',V_{B''},c(B'')}(B))^{-1}$ modulo $p$. Again we see that the assumed properties of $y_{B''}$ imply precisely that $y(B'')$ is indeed such a refinement, and hence the elements $y(B)$ and $y(B'')$ glue also in this second case. This finishes the proof of the proposition.
\end{proof}

For a general finite group $G$, combining the equalizer diagram of \Cref{cor:equalizergeneralG} with \Cref{prop:sheafgeom2} applied to every cyclic internal abelian $p$-group $A$, we obtain a characterization of $\overline{\Inv_G}$ in terms of geometric fixed points.
\begin{cor} \label[corollary]{cor:gluefixedclasses} Let $G$ be a finite group, $V\in \RU(G)$ a virtual $G$-representation and $C\subseteq \Spec^{\Delta}(Sp_G^{\omega})$ basic closed. Then an element
\[ y\in \overline{\Inv_G}(C)_V\]
is uniquely determined by the elements
\[ \Phi^H y\in (L/I_{c(H)})^{\inv}_{V^H},\]
for all $H\in \Sub_C(G)$. Moreover, given a collection of elements 
\[ (y_H\in ((L/I_{c(H)})^{\inv})_{V^H})_{H\in \Sub_C(G)}, \]
there exists an element $y\in (\overline{\Inv_G}(C))_V$ such that $\Phi^H y = y_H$ if and only if
\begin{enumerate}
    \item For every subgroup $H$ with $y_H\neq 0$, every proper normal inclusion $H'\lhd  H \in \Sub_C(G)$ with $H/H'$ a cyclic $p$-group, the elements $y_H$ and $y_{H'}$ satisfy the conditions of Part 1 of \Cref{prop:sheafgeom2}.
    \item For every subgroup $H$ with $y_H\neq 0$,  every proper normal inclusion $H\lhd H'' \in \Sub_C(G)$ with $H''/H$ a cyclic $p$-group, the elements $y_H$ and $y_{H''}$ satisfy the conditions of Part 2 of \Cref{prop:sheafgeom2}.
    \item $c_g^* y_H = y_{H^g}$, for every $H\in \Sub_C(G)$ and $g\in G$.
\end{enumerate}
\end{cor}

\section{Periodic self maps of compact $G$-spectra}\label{sec:periodic-self-maps}

We now translate the results from the previous section to a more explicit statement on the existence of central periodic self maps of compact $G$-spectra. For simplicity, we phrase the theorem fully asymptotically, i.e., we allow to iterate an arbitrary number of times, not just by powers of $p$. This has the advantage that we don't have to keep track of the units, since they become asymptotically one modulo $p$, and hence the formulas in \Cref{prop:sheafgeom2} simplify.
%
%

Let $G$ be a finite group, $X$ a compact $G$-spectrum, and $V\in \RU(G)$. We let $\Sub_X(G)\subseteq \Sub(G)$ denote the collection of subgroups $H$ for which the geometric fixed points $\Phi^H X$ are non-trivial, and write $c$ for the type function of $X$, defined on $\Sub_X(G)$, i.e., $c(H)=\type(\Phi^H X)$. We are interested in self maps $f\colon S^V\otimes X\to X$ of degree $V$ with a specified behaviour at all geometric fixed points.

For this, we assume given a conjugation-invariant decomposition
\[ \Sub_X(G)=e\cup v\cup n,\]
which is compatible with the dimension function of $V$. This means that 
\begin{itemize}
    \item  $\dim V^H=0$ if $H\in e$ or $H\in v$ and $c(H)=0$, and
    \item  $\dim V^H$ is a positive multiple of $p^{c(H)}-1$ if $H\in v$ and $c(H)<0$.
\end{itemize}
Moreover, we assume given $p$-local integers $m(H)$ for all $H$ such that $\type(\Phi^HX)=0$ and $H\in e\cup v$, such that $m(H^g)=m(H)$ for all $g\in G$. We require $m(H)$ to be a unit if $H\in e$ and a nonzero multiple of $p$ if $H\in v$.

Given these data, we set $k_H$ to be the quotient $\dim(V^H)/(p^{c(H)}-1)$ if $c(H)>0$ and as the $p$-adic valuation of $m(H)$ if $c(H)=0$, for all $H\in v$. For $H\in e$, set $k_H=0$. We further define integers $\kappa_H(H')$ and $l_H(H')$ for all normal subgroups $H'\lhd H$ with $H/H'$ a cyclic $p$-group, inductively on the order of $H/H'$ via
\[ \kappa_{H}(H')=k_H+\sum_{H'\subsetneq \tilde{H}\subsetneq H}l_{H}(\tilde H) \]
and 
\[ l_H(H')=\kappa_H(H')\cdot (p^{c(H)+1}-1)-\dim(V^{H'}). \]
We stress that the numbers $\kappa_H(H')$ and $l_H(H')$ depend on the type of $\Phi^HX$, the exponent $k_H$ and the dimensions of $V^{\tilde H}$ for all $H'\lhd \tilde H\lhd H$, though this is not recorded in the notation (in contrast to the notation used in \Cref{sec:degrees}).

Then we have:
\begin{theorem}[Asymptotic existence of self maps] \label[theorem]{thm:selfmaps} Let $G$ be a finite group, $X$ a compact $G$-spectrum with type function $c$, $V\in \RU(G)$ and assume given a conjugation-invariant decomposition $\Sub_X(G)=e\cup v\cup n$ and integers $m(H)$ for all $H \in e \cup v$ with $c(H)=0$, as above.

Assume that the following conditions hold:
\begin{itemize}
    \item[(i)] For every $H\in e\cup v$ and every normal inclusion $H'\lhd  H$ with $H/H'$ a cyclic $p$-group we have $l_H(H')\geq 0$. Moreover:
    \begin{itemize}
        \item[(a)] If $l_H(H')=0$ and $\kappa_H(H')=0$, then $H'\in e$.
        \item[(b)] If $l_H(H')=0$ and $\kappa_H(H')>0$, then $c(H')=c(H)+1$, $H'\in v$ and $k_{H'}=\kappa_H(H')$. 
    \end{itemize}
    
    \item[(ii)] For every normal inclusion $H\lhd H''\in \Sub_X(G)$ with $H''/H$ a cyclic $p$-group we have:
  \begin{itemize}
        \item[(a)] If $H\in e$, then $H''\in e$.
        \item[(b)] If $H\in v$ and $c(H)=c(H'')+1$, then $H''\in e\cup v$ and $k_H=\kappa_{H''}(H)$.
    \end{itemize} 
\end{itemize}
Then there exist a natural number $k\geq 1$ and a central selfmap 
\[f\colon S^{kV}\otimes  X\to X \]
such that
\begin{itemize}
    \item $\Phi^Hf$  equals multiplication by $m(H)^k$ for all $H\in e$ with $c(H)=0$ and $\Phi^H f\simeq \id_{\Phi^HX}$ for all $H\in e$ with $c(H)>0$,
    \item $\Phi^H f$ is a $v_{c(H)}$-self map of exponent $k\cdot k_H$ for all $H\in v$, and
    \item $\Phi^Hf\simeq 0$ if $H\in n$.
\end{itemize}
The map $f$ is induced by a section of $\mathcal O_\star^\sharp(\langle X\rangle)$ of which a suitable power acts on each finite diagram in $\langle X\rangle$.
\end{theorem}
\begin{proof}
For $H\in n$, set $y_H=0$. For $H\in e\cup v$, take $y_H=m(H)^{p-1}$ if $c(H)=0$ and $y_H=v_{c(H)}^{(p-1)k_H}$ otherwise. The unit coefficients agree modulo $p$ since we took a $(p-1)$st power, so (i) and (ii) give the two gluing conditions of \Cref{cor:gluefixedclasses}. $y_H$ is also conjugation invariant, hence glues to an element of $\overline{\Inv_G}(\supp(X))$. By \Cref{thm:hurewicz} this gives a section of $\mathcal O_\star^\sharp(\langle X\rangle)$. By \Cref{dfn:d-space}(3), as explained after \Cref{dfn:f-center}, for each finite diagram in $\langle X\rangle$ a suitable power of this section acts on the diagram. Taking the diagram consisting of $X$ gives the central self map with the prescribed geometric fixed points.
\end{proof}

\begin{remark} \label[remark]{rem:centrality}
More precisely, Conditions (i) and (ii) characterize all self maps which arise asymptotically from the action of the periodicity sheaf, as the proof shows. See also \Cref{cor:gluefixedclasses} and \Cref{thm:hurewicz}.
In a future version of the paper we plan to include that every self map $f$ which satisfies a stronger centrality hypothesis arises asymptotically from the action of the periodicity sheaf.

We also note that Behrens and Carlisle show that, for $A$ a finite abelian $p$-group, any two self maps of $X$ as in \Cref{thm:selfmaps} in the same direction agree after taking suitable iterates provided both are $v_{\underline{n}}$-self maps for the same finite, nonzero height function $\underline{n}$ \cite[Proposition 6.35 and Corollary 6.36]{behrenscarlisle}.

\end{remark}

The formulas simplify in special cases:

\begin{example} \label[example]{exa:noequiv} If $e=\emptyset$, i.e., in the case where all geometric fixed points are either nilpotent or $v_n$-selfmaps of the corresponding height, the hypotheses of \Cref{thm:selfmaps} simplify to the following two conditions:
\begin{itemize}
    \item[(i)] For every $H\in v$ and every normal inclusion $H'\lhd  H$ with $H/H'$ a cyclic $p$-group we have $l_H(H')\geq 0$. Moreover: If $l_H(H')=0$, then $c(H')=c(H)+1$, $H'\in v$ and $k_{H'}=\kappa_H(H')$.    
    \item[(ii)] For every normal inclusion $H\lhd H''\in \Sub_X(G)$ with $H''/H$ a cyclic $p$-group: If $H\in v$ and $c(H)=c(H'')+1$, then $H''\in v$ and $k_H=\kappa_{H''}(H)$.
\end{itemize}
\end{example}

\begin{example} If $G=C_p^n$, (i) and (ii) in Theorem \ref{thm:selfmaps} simplify to: 
\begin{itemize}
    \item[(i)] For every $H\in e\cup v$ and every normal inclusion $H'\lhd  H$ with $H/H'$ a cyclic $p$-group we have $\dim V^{H'}\leq k_H(p^{c(H)+1}-1)$. Moreover (noting $H\in e$ iff $k_H =0$):
    \begin{itemize}
        \item[(a)] If  $H\in e$ and $\dim V^{H'}=0$, then $H'\in e$.
        \item[(b)] If $H\in v$ and $\dim V^{H'}= k_H(p^{c(H)+1}-1)$, then $c(H')=c(H)+1$, $H'\in v$ and $k_{H'}=k_H$. 
    \end{itemize}    
    \item[(ii)] For every normal inclusion $H\lhd H''\in \Sub_X(G)$ with $H''/H$ cyclic we have:
  \begin{itemize}
        \item[(a)] If $H\in e$, then $H''\in e$.
        \item[(b)] If $H\in v$ and $c(H)=c(H'')+1$, then $H''\in v$ and $k_H=k_{H''}$.
    \end{itemize} 
\end{itemize}
\end{example}

\begin{remark}[Self maps of the $G$-sphere] By definition, $\RU(G)$-graded self maps of $X=\mathbb{S}_G$ are given by stable maps between $G$-representation spheres $S^V\to S^W$. The problem  of computing these has a long history, going back perhaps to the Borsuk--Ulam theorem \cite{Borsuk} which can be formulated as saying that there does not exist a stable $C_2$-equivariant map of the form $S^{k\sigma}\to S^0$ with $k>0$ which induces an equivalence on geometric fixed points. Extending this, Landweber \cite{Landweber-equivariant}, building on work of Bredon \cite{Bredon-Equivariant}, computed the image of 
\[ [S^{k\sigma},S^0]^{C_2}\xrightarrow{\Phi^{C_2}} [S^0,S^0]=\Z, \]
which was generalized to odd primes by Iriye \cite{Iriye}. Recently and more generally, Balderrama--Hou--Zhang \cite{BalderramaHouZhang-Mahowaldinvariants} computed the possible values of the tuple
\[ (\Phi^{C_p}f,\Phi^{C_{p^2}}f,\dots,\Phi^{C_{p^n}}f)\in \Z^n,\]
for all $C_{p^n}$-maps $f\colon S^V\to S^0$ with $V$ a sum of faithful complex $C_{p^n}$-characters, for all $n\geq 1$.

\Cref{thm:selfmaps} provides an asymptotic answer to questions like these for all finite groups $G$.
\end{remark}

\subsection{Examples} \label{sec:examples}
 In this section we describe the asymptotic self maps explicitly in some examples. More precisely, we consider only those self maps which are sufficiently central in the sense that they arise from the action of the periodicity sheaf through \Cref{thm:selfmaps}, see also \Cref{rem:centrality}. For simplicity, we call these the \emph{periodic self maps} below.
 
 The $C_p\times C_p$ example displays an interesting phenomenon: Depending on $G$ and the type function of a compact $G$-spectrum $X$, there do not generally exist periodic self maps $f\colon S^V\otimes X\to X$ such that $\Phi^Hf$ is a $v_{\type{\Phi^H X}}$-self map of $\Phi^H X$ for all subgroups $H$.

 \begin{example}[$G=C_p$] \label[example]{exa:cp} We let $\tau\in C_p^*$ denote a generator, so that $C_p^*=\{\epsilon,\tau,\tau^2,\dots,\tau^{p-1}\}$. We note that every function $\Sub(C_p)\to \mathbb{Z}$ is realized by the dimension function of a virtual complex $C_p$-representation. 

 Now let $X$ be a compact $C_p$-spectrum. If $\Phi^{C_p}X\simeq 0$, the periodic self maps of $X$ reduce to the non-equivariant self maps of $\Phi^{\{1\}}X$. Hence we assume that $\Phi^{C_p}X\not\simeq 0$. Then $\type(\Phi^{C_p}X)=n$ for some $n<\infty$, and $\type(\Phi^{\{1\}}X)=m\leq n+1$. We further note that there are pre-Euler classes $a_{\tau^i}\colon S^0\to S^{\tau^i}$ and quotients $a_{\tau^i}/a_{\tau^j}\colon S^{\tau^j}\to S^{\tau^i}$ for $p\nmid i,j$, living over the $C_p$-sphere, which after tensoring with $X$ give rise to periodic self maps of $X$.

 \textbf{Case 1: $m=n+1$.} In other words, the Balmer-support $\supp(X)$ is irreducible, and equal to the closure of the point $I_{C_p,n}$. Then there is no gluing, and we can via \Cref{thm:hurewicz} read off the answer directly from \Cref{prop:invgeneral}: Every periodic self map of $X$ is asymptotically a product of the pre-Euler classes $a_{\tau^i}\otimes X$, the quotients $a_{\tau^j}/a_{\tau^i}\otimes X$, a unit in $\mathbb{Z}_{(p)}$ if $n=0$, and a self map of the form
 \[ f\colon S^{k(p^n\rho_{C_p}-\C)}\otimes X \to X,\]
 with 
 \begin{itemize}
     \item $\Phi^{C_p}f\colon S^{k(2p^n-2)}\otimes \Phi^{C_p}X\to \Phi^{C_p}X$ a $v_n$-self map of exponent $k$, and
     \item $\Phi^{\{1\}}f\colon S^{k(2p^{n+1}-2)}\otimes \Phi^{\{1\}}X\to \Phi^{\{1\}}X$ a $v_{n+1}$-self map of exponent $k$.
 \end{itemize}
In particular, there do not exist periodic self maps which are $v_n$ on $\Phi^{C_p}$ and $v_{n+1}$ on $\Phi^{\{1\}}$ with differing exponents.

 \smallskip

 \textbf{Case 2: $m\leq n$.} In this case the Balmer support is reducible. We first consider periodic self maps $S^V\otimes X\to X$ which are a $v_n$-self map on geometric fixed points $\Phi^{C_p}$. In particular, $\dim(V^{C_p})=k(p^n-1)$ for some $k>0$. In this case, Condition (i) applies with $k_{C_p}>0$ and since 
 \[ c(\{1\})=m\neq n+1=c(C_p)+1 \]
 we must have $\dim(V^{\{1\}})<k_{C_p}(p^{n+1}-1)$. Otherwise the only restriction arises from Condition (ii)(a), which implies that $\Phi^{\{1\}}f$ cannot be an equivalence. Hence the map $\Phi^{\{1\}}f$ must either be nilpotent or a $v_m$-self map.

In the first case, we find that all periodic self maps which are a $v_n$-self map on $\Phi^{C_p}$ and nilpotent on underlying are asymptotically generated by self maps of the form
 \[ f\colon S^{k(p^n\rho_{C_p}-\C)-\tau}\otimes X \to X,\]
 for all $k>0$, up to multiplication with the maps $a_{\tau^i}\otimes X$ and $a_{\tau^j}/a_{\tau^i}\otimes X$ and a $p$-local unit if $n=0$. Indeed, these products exhaust all possible $\RU(C_p)$-degrees of such self maps and in each degree we have an asymptotically unique such self map.

In the second case, i.e., periodic self maps which are a $v_n$-self map on $\Phi^{C_p}$ and a $v_m$-self map on underlying, we find that for every positive integer $\tilde{k}$ with $\tilde{k}(p^m-1)<k(p^{n+1}-1)$, and virtual representation $V$ with $\dim(V^{C_p})=k(p^n-1)$ and $\dim(V^{\{1\}})=\tilde{k}(p^m-1)$, there exists an asymptotically unique (up to a $p$-local unit in the Burnside ring if $m=0$) periodic self map  of the form
\[ f\colon S^{lV}\otimes X\to X\]
 such that 
 \begin{itemize}
     \item $\Phi^{C_p}f\colon S^{2lk(p^n-1)}\otimes \Phi^{C_p}X\to \Phi^{C_p}X$ is a $v_n$-self map of exponent $lk$, and
     \item $\Phi^{\{1\}}f\colon S^{2l\tilde{k}(p^m-1)}\otimes \Phi^{\{1\}}X\to \Phi^{\{1\}}X$ is a $v_m$-self map of exponent $l\tilde{k}$.
 \end{itemize}

\begin{subexample} For example, the previous statement shows that given a periodic self map $f$ of the mod $p$ sphere $\mathbb{S}_{C_p}/p$ which is a $v_1$-self map on underlying and a $v_1$-self map on $\Phi^{C_p}$, the ratio $\tilde{k}/k$ of the respective exponents is smaller than $\frac{p^2-1}{p-1}=p+1$. Conversely, for any positive rational number $<p+1$ there exists a periodic self map of $\mathbb{S}_{C_p}/p$ realizing it as the ratio of exponents.
\end{subexample}

It remains to determine the periodic self maps for which the effect on $\Phi^{C_p}$ is either an equivalence or nilpotent. If $\Phi^{C_p}f$ is an equivalence, Condition (i) of \Cref{thm:selfmaps} implies that we either must have $\dim(V^{\{1\}})<0$ and $f$ is nilpotent on underlying, or $\dim(V^{\{1\}})=0$ and $f$ is a unit on underlying. All such maps are asymptotically given by products of units in the Burnside ring of $C_p$ and the maps $a_{\tau^i}$ and $a_{\tau^i}/a_{\tau^j}$ (again, since these exhaust all possible $\RU(C_p)$-degrees).

If $\Phi^{C_p}f$ is nilpotent, then Condition (ii) of \Cref{thm:selfmaps} shows that $f$ cannot be an equivalence on underlying. This is the only restriction: For any $V\in \RU(C_p)$ such that $\dim(V^{\{1\}})=k(p^m-1)$, there exists an asymptotically unique (up to a $p$-local unit if $m=0$) self map of the form $S^{lV}\otimes X\to X$ which is nilpotent on $\Phi^{C_p}$ and a $v_m$-self map of exponent $lk$ on underlying.

\begin{remark} The above computation shows that, for reducible Balmer support, the periodic self maps of a compact $C_p$-spectrum are typically not asymptotically finitely generated.
\end{remark}
\end{example}

\begin{example}[$v_n^{\mathbb{R}}$-self maps] As a special case of the previous example, we obtain the following: If $X$ is a compact $C_2$-spectrum with constant type function 
\[ \type(\Phi^{\{1\}} X)=\type(\Phi^{C_2}X)=n\geq 1, \]
 there exists a periodic self map of the form
 \[ f\colon S^{l(2^n-1)\rho_{C_2}}\otimes X\to X \]
 which is a $v_n$-self map of exponent $2l$ on underlying and a $v_n$-self map of exponent $l$ on geometric fixed points. Indeed, the dimension function of $(2^n-1)\rho_{C_2}$ satisfies 
 \[ \dim(((2^n-1)\rho_{C_2})^{\{1\}})=2^{n+1}-2< 2^{n+1}-1, \]
 and $\dim(((2^n-1)\rho_{C_2})^{C_2})=2^n-1$ (and hence $k_{C_2} =1$).
 The cofiber of such an $f$ has constant type function $n+1$, and hence allows an analogous self map. In particular, this leads to a sequence of compact $C_2$-spectra
 \[ \mathbb{S}_{C_2}/2=V_1,V_2,\dots \]
 with $V_{n+1}=\mathrm{cofib}(f_n)$ for an equivariant refinement $f_n\in [V_n,V_n]_{*\rho_{C_2}}$ of a $v_n$-self map of some exponent $2l_n$. We can arrange that 
 \[ \underline{\pi}_{*\rho_{C_2}}(\MU_\R\otimes V_n)\cong (\underline{\pi}_{*\rho_{C_2}}\MU_\R)/(2,(v_1^{\R})^{2l_1},\dots,(v_{n-1}^{\R})^{2l_{n-1}}), \]
where $v^{\mathbb{R}}_n$ is the lift of $v_n$ under the restriction isomorphism
 \[ \pi^{C_2}_{(2^n-1)\rho_{\mathbb{R},C_2}}\MU_\R\xrightarrow{\cong} \pi_{2(2^n-1)}\MU\]
 and $\rho_{\mathbb{R},C_2}$ denotes the real regular $C_2$-representation. Indeed, assuming inductively this description, we can replace $f_{n}$ by a power so that it acts by $v_{n}^{2l_n}$ on 
\[\pi_{2*}(\MU \otimes \res_e^{C_2}V_n) \cong L_{2*}/(2,v_1^{2l_1},\dots,v_{n-1}^{2l_{n-1}})\]
(since this is asymptotically the only non-trivial invariant  element) and thus by $(v_{n}^{\R})^{2l_n}$ on $\pi^{C_2}_{*\rho_{\R, C_2}}(\MU_{\R}\otimes V_n)$. 
\end{example}

As an example of a higher exponent cyclic group we next discuss the case $G=C_4$:
\begin{example}[$G=C_4$] Again we only consider compact $C_4$-spectra $X$ with $\Phi^{C_4}X\not=0$, as otherwise the computation of the periodic self maps reduces to the $C_2$-case above. Then the geometric fixed points at all subgroups are non-trivial. We let $c\colon \Sub(C_4)\to \mathbb{N}$ denote the type function of $X$, and set $n=c(C_4)$. We only discuss a selection of two interesting $C_4$-types rather than go through all of them. For simplicity we will  assume $n=c(C_4)>0$, so that we do not have to keep track of $2$-local units. Again, all functions $\Sub(C_4)\to \mathbb{Z}$ can be realized as dimension functions of virtual $C_4$-representations. Let $\tau\in (C_4)^*$ denote a generator.

\smallskip

\textbf{Case 1: $c(\{1\})=c(C_2)=n+1$.} We start with the irreducible case. By \Cref{prop:invgeneral} the periodic self maps of $X$ are asymptotically generated by
\begin{itemize}
     \item the pre-Euler classes $a_{\tau}\otimes X\colon X\to S^{\tau}\otimes X$, $a_{\tau^3}\colon X\to S^{\tau^3}\otimes X$ and their quotients $(a_{\tau^3}/a_{\tau})^{\pm 1}$,
     \item a map of the form
 \[ \alpha_{\tau^2,n}^k\colon S^{k2^n(\tau+\tau^3)}\otimes X \to S^{k\tau^2}\otimes X,\]
     \item and a map of the form
     \[ z_{C_4,n}^l\colon S^{l(2^n\tau^2 + (2^n-1)\C)}\otimes X\to X.\]
 \end{itemize}
 Here,
 \begin{itemize}
     \item The map $\alpha_{\tau^2,n}^k$ is an equivalence on $\Phi^{C_4}$, nilpotent on $\Phi^{C_2}$, and a $v_{n+1}$-self map of exponent $k$ on $\Phi^{\{1\}}$. 
     \item The map $z_{C_4,n}^l$ is a $v_{n}$-self map of exponent $l$ on $\Phi^{C_4}$ and a $v_{n+1}$-self map of exponent $l$ on both $\Phi^{C_2}$ and $\Phi^{\{1\}}$.
 \end{itemize}
In particular, given a periodic self map $f\colon S^V\otimes X\to X$, if $\Phi^{C_4}f$ is a $v_n$-self map of exponent $l$, then $\Phi^{C_2}f$ is either nilpotent or a $v_{n+1}$-self map of the same exponent. In the former case, $\Phi^{\{1\}}f$ is either also nilpotent or a $v_{n+1}$-self map of exponent $>l$. In the latter case, $\Phi^{\{1\}}f$ is either nilpotent or a $v_{n+1}$-self map of the same exponent $l$. Moreover, all these combinations are realized by suitable periodic self maps.

\smallskip

\textbf{Case 2: $c(\{1\})=n+1, c(C_2)=n$.} We only consider periodic self maps $f\colon S^V\otimes X\to X$ which are $v_{n+1}$-self maps of some exponent $k$ on underlying. Then Condition (ii) of \Cref{thm:selfmaps} implies that $\Phi^{C_2}f$ and $\Phi^{C_4}f$ must be $v_n$-self maps ($\Phi^{C_4}f$ cannot be a unit by Condition (i)). To determine their exponents we first note that by Case 1 of \Cref{exa:cp} for $C_2$ the exponent of $\Phi^{C_2}f$ must equal $k$. To determine the exponent $k'$ of $\Phi^{C_4}f$, we consider $V\in \RU(C_4)$ with dimension function $\dim(V^{C_4})=k'(2^n-1), \dim(V^{C_2})=k(2^n-1)$ and $\dim(V^{\{1\}})=k(2^{n+1}-1)$. Then Condition (ii)(b) for the inclusion $\{1\}\subseteq C_4$ shows that
\[ k=\kappa_{C_4}(\{1\})=k'+l_{C_4}(C_2), \]
 where
 \[ l_{C_4}(C_2)=k'(2^{n+1}-1)-k(2^n-1).\]
 Hence we must have
 \[ k\cdot 2^n=k'\cdot 2^{n+1},\]
 and therefore $k=2k'$. Hence, the exponent at $C_4$ must necessarily be half the exponent at $C_2$ and $\{1\}$. On the other hand, a self map realizing the tuple $(v_{n+1}^{2k'},v_{n}^{2k'},v_n^{k'})$ on $(\Phi^{\{1\}},\Phi^{C_2},\Phi^{C_4})$ always exists asymptotically, for all choices of $k'>0$. To see this we compute: $l_{C_4}(C_2)=k'>0$,  $\kappa_{C_4}(\{1\})=2k'$ and $l_{C_4}(\{1\})=2k'(2^{n+1}-1)-2k'(2^{n+1}-1) = 0.$ Checking with \Cref{thm:selfmaps} this shows that all the gluing conditions for the inclusions $C_2\subseteq C_4$ and $\{1\}\subseteq C_4$ are satisfied. Since we already know that they are satisfied for the inclusion $\{1\}\subseteq C_2$ by our previous example, this shows that \Cref{thm:selfmaps} applies and hence such a periodic $f$ exists and is asymptotically unique.
 \end{example}

\begin{remark} We refer to \cite{BhattacharyaGuillouLi} and \cite[Section 8]{behrenscarlisle} ($G=C_2$), and \cite{BalderramaHouZhang-selfmaps} (general cyclic $p$-groups) for the construction of several explicit examples of self maps for the groups discussed above, mostly at underlying height $1$.
\end{remark}

Instead of fixing a virtual representation $V$ from the start, one can ask about more qualitative questions like: Given a finite $G$-spectrum $X$, does there exist a virtual $G$-representation $V$ and a periodic self map
\[ f\colon S^V\otimes X\to X\]
such that $\Phi^Hf$ is a $v_{\type_X(H)}$-self map of some exponent, for all subgroups $H$ of $G$?

\Cref{exa:cp} shows that the answer is always yes when $G=C_p$. We now explain that the answer is no in general for $C_p\times C_p$.

\begin{example}[$G=C_p\times C_p$] \label[example]{exa:cpxcp} We consider a compact $G$-spectrum $X$ with a type function of the form
 \begin{itemize}
     \item $\type(\Phi^GX)=n$
     \item $\type(\Phi^HX)=n+1$ if $|H|=p$
     \item $\type(\Phi^{\{1\}}X)\leq n+1$.
 \end{itemize}
 We claim that there does not exist a periodic self map of $X$ which induces a $v_{n+1}$-self map on $\Phi^H X$ for all $H$ of order $p$.

 We assume by contradiction that such a self map $f\colon S^V\otimes X\to X$ exists, for some $V\in \RU(G)$. We recall that the dimension function of $V$ satisfies the equality
 \begin{equation} \label{eq:dimensions} \dim(V^{\{1\}})=\left(\sum_{H\subseteq G, |H|=p} \dim(V^H)\right)- p\cdot \dim(V^G),\end{equation}
 which follows from a decomposition into characters. In fact, this formula holds generally for homotopy representations and hence all elements of the Picard group of $G$-spectra, see e.g. \cite[Theorem 10.1]{tomDieckPetrie}.

 Let $H$ be one of the subgroups of order $p$. Then $\dim(V^H)$ must be of the form $k_H(p^{n+1}-1)$ for some $k_H>0$. Applying Condition (ii)(b) of \Cref{thm:selfmaps} to the inclusion $H\subseteq G$ shows that $\dim(V^G)=k_H(p^n-1)$ and that $\Phi^G f$ must be a $v_n$-self map of exponent $k_H$. Since this argument applies to all choices of $H$, we find that in fact $k_H=k_{H'}$ for all $H,H'$ of order $p$. We can hence write $k=k_H$ independent of the choice of $H$. Then \Cref{eq:dimensions} shows that
 \begin{eqnarray*} \dim(V^{\{1\}}) & = & \sum_{H\subseteq G, |H|=p}k(p^{n+1}-1)-p\cdot k(p^n-1) \\
                                     & = & k(p^{n+2}-1), 
 \end{eqnarray*}
 since there are $p+1$ subgroups of order $p$. For any choice of order $p$ subgroup $H$ we obtain 
 \[ l_H(\{1\})=k(p^{n+2}-1)-\dim(V^{\{1\}})=0, \]
 and hence the assumptions for Condition (i)(b) of \Cref{thm:selfmaps} are satisfied for the inclusion $\{1\}\subseteq H$. However the conclusion cannot hold, since $\type_X(\{1\})\neq \type_X(H)+1=n+2$ by our assumptions. This contradicts the existence of $f$ and proves the claim.
 \end{example}

\section{The Balmer spectrum of compact $G$-spectra for finite $G$}
\label{sec:balmer}

Finally, we apply our computation of the periodicity sheaf to compute the topology on the Balmer spectrum $\Spec^{\Delta}(Sp_G^{\omega})$ for general finite groups $G$, again implicitly localized at a prime~$p$. We recall from \cite{BalmerSanders} that every union of closures of points is again closed, and hence it remains to determine the inclusions between Balmer primes. Our understanding of the abelian case \cite{BarthelHausmannNaumannNikolausNoelStapleton} implies that whenever there's a chain of subnormal inclusions
\[ H=H_0\lhd H_1 \lhd H_2 \lhd \dots \lhd H_n=K^g \]
for some $g\in G$ and with each $H_i/H_{i-1}$ a cyclic $p$-group, then we have inclusions of the form
\[ P_{H,m+n}\subseteq P_{K^g,m}=P_{K,m}.\]
We show that there are no further inclusions, or in other words that every function $\Sub(G)/G\to \mathbb{N}\cup \{\infty\}$ satisfying the constraints from abelian subquotients can be realized as the type function of a compact $G$-spectrum.

\begin{thm} \label[theorem]{thm:balmer} Let $G$ be a finite group, and $f\colon \Sub(G)/G\to \mathbb{N}\cup \{\infty\}$ a function. Then there exists a compact $G$-spectrum $X$ with
\[ \type(\Phi^HX)=f([H]) \]
for all subgroups $H$ if and only if for every normal inclusion $H\lhd K$ with $K/H$ a cyclic $p$-group we have
\[ f(H)\leq f(K)+1.\]
\end{thm}

The proof strategy is to realize sufficiently many type functions by iteratively coning off periodicity elements, using the following construction:

\begin{prop} \label[proposition]{prop:wK} Let $G$ be a finite group, and $X$ a compact $G$-spectrum with type function $c(-)\colon \Sub_X(G)\to \mathbb{N}$. We assume given a  non-empty collection $\mathcal{X}$ of subgroups in $\Sub_X(G)$, closed under conjugation, with the following two properties:
\begin{enumerate}
    \item The restriction of $c$ to $\mathcal{X}$ is constant, i.e., the height at all elements of $\mathcal{X}$ is the same number $n\in \N$.
    \item For all $H\in \mathcal{X}$, there does not exist a supergroup $H\lhd H''\in \Sub_X(G)$ such that $H''/H$ is a cyclic $p$-group and $c(H'')=n-1$.
\end{enumerate}
Then there exist $k\geq 1$ and a selfmap of the form
\[ w_{c,\mathcal{X}}\colon S^{k(2p^n-2)} \otimes X\to X\]
such that
\begin{itemize}
    \item  $\Phi^H w_{c,\mathcal{X}}$ is a $v_n$-selfmap if $H\in \mathcal{X}$, and
    \item $\Phi^H w_{c,\mathcal{X}}=0$ if $H\notin \mathcal{X}$.
\end{itemize}
\end{prop}
\begin{proof}
We apply the special case of \Cref{thm:selfmaps} covered in  \Cref{exa:noequiv}, since none of the geometric fixed point maps are equivalences. That is, we set $v=\mathcal{X}$ and $V=\C^{p^n-1}$ with trivial action. If $n=0$ we set $m(H)=p$ for $H\in \mathcal{X}$. Hence $k_H=1$ for all $H\in \mathcal{X}$. For Condition (i), we fix $H\in \mathcal{X}$ and consider normal subgroups $H'\lhd H$ with cyclic $p$-quotient. We note that the inductive definition gives
\[ l_H(H')=\kappa_H(H')\cdot (p^{n+1}-1)-(p^n-1) \]
and
\[ \kappa_H(H')= 1+\sum_{H'\subsetneq \tilde{H}\subsetneq  H}l_H(\tilde H). \]
Since $p^{n+1}-1>p^n-1$, it follows directly by induction on the order of $H/H'$ that $\kappa_H(H')\geq 1$ and $l_H(H')>0$ for all such $H'$. Hence Condition (i) is satisfied.

For Condition (ii), we again assume that $H\in \mathcal{X}$ and consider $H\lhd H''$ with $H$ normal and $H''/H$ a cyclic $p$-group. Then by assumption, $c(H'')\neq n-1=c(H)-1$, and hence there is nothing to check. This finishes the proof.
\end{proof}

We use this to show the following strengthening of \Cref{thm:balmer} in the case where the height function is finite:
\begin{thm} \label[theorem]{thm:cells} Let $G$ be a finite group, and $f\colon \Sub(G)/G\to \mathbb{N}$ be a function such that 
\[ f(H)\leq f(K)+1\]
for every normal inclusion $H\lhd K$ with $K/H$ a cyclic $p$-group. Let $m$ be the maximal value attained by $f$.  Then there exists a sequence of compact spectra
\[ \mathbb{S}_G=X_0\to X_1\to X_2\to \hdots \to X_{m-1}\to X_m=X\]
such that:
\begin{enumerate}
    \item Each $X_n$ is the mapping cone of a self map of $X_{n-1}$ of integer degree. In particular, $X_n$ has $2^n$ trivial cells.
    \item $\type(\Phi^HX_n)=\min(n,f([H]))$, for all $H$ and $n$.
\end{enumerate}
In particular, $\type(\Phi^HX)=f([H])$ for all subgroups $H$ and the type function of $X$ realizes $f$.
\end{thm}
\begin{proof} We let $0\leq n<m$ and assume that $X_n$ has already been constructed. We now apply \Cref{prop:wK} to obtain a self map of $X_n$ with the desired properties. For this let $\mathcal{X}_{f>n}$ denote the collection of subgroups $H$ with $f(H)>n$. Then the type function of $X_n$ is constant with value $n$ on $\mathcal{X}_{f>n}$, yielding Condition 1 of \Cref{prop:wK}. Moreover, if $H\lhd H''$ is a normal inclusion with $H''/H$ a cyclic $p$-group and $H\in \mathcal{X}_{f>n}$, then by our assumption on $f$ we have $f(H'')\geq f(H)-1\geq n+1-1=n$. It follows that the type of $\Phi^{H''}X_n$ equals $n$, and hence Condition 2 of  \Cref{prop:wK} is satisfied as well for the type function $c$ of $X_n$. We hence obtain a self map of the form
\[ \gamma_n\colon S^{k(2p^n-2)}\otimes X_n \to X_n,\]
which  has the property that $\Phi^H\gamma_n$ is a $v_n$-self map for all $H\in \mathcal{X}_{f>n}$, and nilpotent otherwise. It follows that the type function of $X_{n+1}=\Cone(\gamma_n)$ is given by the minimum of $n+1$ and $f$, which finishes the proof.
\end{proof}
\begin{proof}[Proof of \Cref{thm:balmer}] In light of \Cref{thm:cells} we are left to deal with the case of  functions $f$ that take on the value $\infty$. However, the reduction to finite height was already established in \cite{BalmerSanders}.

In fact, by \cite[Proposition 6.11]{BalmerSanders}, to prove \Cref{thm:balmer} it suffices to show that for every subgroup $H$ of a $p$-group $G$ and $n\in \N$ there exists a compact $G$-spectrum $X$ such that $\type(\Phi^G X)=n$ and $\type(\Phi^H X)=n+l(H,G)$, where $l(H,G)$ is the minimal length of a subnormal chain starting in $H$ and ending in $G$, with each subquotient a cyclic $p$-group. Such a compact $G$-spectrum is easily constructed via \Cref{thm:cells}, for example by considering the function $f\colon \Sub(G)/G\to \mathbb{N}$ which sends each $[K]$ to $n+l(K,G)$.
\end{proof}

\bibliographystyle{alpha}
\bibliography{bibliography}
\end{document}